\documentclass[11pt,a4paper]{article}
\usepackage{fontspec}
\IfFontExistsTF{Noto Serif CJK SC}{%
  \setmainfont{Noto Serif CJK SC}[AutoFakeSlant=0.15]
}{%
  \IfFontExistsTF{Songti SC}{%
    \setmainfont{Songti SC}[AutoFakeSlant=0.15]
  }{%
    \setmainfont{FandolSong-Regular.otf}[BoldFont=FandolSong-Bold.otf,AutoFakeSlant=0.15]
  }
}
\newfontfamily\latinfont{lmroman10-regular.otf}[
  Ligatures=TeX,
  BoldFont=lmroman10-bold.otf,
  ItalicFont=lmroman10-italic.otf,
  BoldItalicFont=lmroman10-bolditalic.otf,
  SmallCapsFont=lmromancaps10-regular.otf
]
\usepackage{amsmath,amssymb,amsthm,mathtools}
\usepackage{geometry,enumitem,fancyhdr,xurl}
\usepackage[numbers,sort]{natbib}
\bibpunct{[}{]}{], [}{n}{}{,}
\makeatletter
\renewcommand*\NAT@def@citea{\def\@citea{\NAT@separator}}
\makeatother
\usepackage[unicode,hidelinks]{hyperref}
\newtheoremstyle{cnplain}{7pt}{7pt}{\normalfont}{0pt}{\bfseries}{.}{0.6em}{}
\theoremstyle{cnplain}
\newtheorem{theorem}{Theorem}[section]
\newtheorem{lemma}[theorem]{Lemma}
\newtheorem{remark}[theorem]{Remark}
\newtheorem{proposition}[theorem]{Proposition}
\newtheorem{definition}[theorem]{Definition}
\numberwithin{equation}{section}
\newcommand{\norm}[2]{\left\lVert #1\right\rVert_{#2}}
\newcommand{\pair}[2]{\langle #1,#2\rangle_{X^*,X}}
\DeclareMathOperator{\Lip}{Lip}
\DeclareMathOperator{\supp}{supp}
\newcommand{\step}[1]{\par\smallskip\noindent\textbf{Step #1.}\ }
\newcommand{\doi}[1]{\href{https://doi.org/#1}{\nolinkurl{https://doi.org/#1}}}
\setlist[enumerate]{label=\textup{(\roman*)},leftmargin=2.7em,itemsep=3pt,topsep=5pt}
\hypersetup{pdftitle={Second-Order Differentiability of Convex Functions in Infinite Dimensions},pdfauthor={Zhouzhe Wang}}
\title{\bfseries Second-Order Differentiability of Convex Functions in Infinite Dimensions}
\author{Zhouzhe Wang\\[3pt]
  \small Beijing International Center for Mathematical Research,\\
  \small Peking University, Beijing 100871, China\\
  \small \texttt{wangzhouzhe@pku.edu.cn}}
\date{}
\begin{document}
\maketitle

\begin{abstract}
	A fundamental problem in infinite-dimensional analysis is to
	understand how classical finite-dimensional differentiability
	theorems extend to Banach spaces and how these extensions
	depend on their geometry.
	We obtain a complete characterization of the separable real
	Banach spaces in which the following analogue of Alexandrov's
	classical theorem holds: every continuous convex function on
	any nonempty open convex subset has a dense set of points of
	second-order G\^ateaux differentiability.
	These are precisely the spaces of martingale type $2$.
	This resolves the long-standing problem of extending Alexandrov's
	theorem to separable Hilbert spaces in the sense of second-order
	G\^ateaux differentiability.
	Our characterization establishes a connection between the
	second-order differentiability of convex functions and the
	Ribe program.	Contrary to a previous assertion in the literature, we establish
	dense second-order differentiability on
	$\ell^{p}$ for $2<p<\infty$,
	even in the Fr\'echet sense, whereas second-order Fr\'echet
	differentiability may fail everywhere in infinite-dimensional
	Hilbert spaces.	As an application, we show that martingale type $2$ characterizes
	the real Banach spaces in which every
	continuous concave function on any nonempty open convex subset
	admits a proximal subgradient.	A key ingredient in our proofs is a variational construction
	that reduces the existence of points of second-order
	differentiability to a minimization problem on a suitable
	complete metric space.
\end{abstract}

\begingroup
\small
\linespread{1.0}\selectfont
\tableofcontents
\endgroup
\medskip

\section{Introduction}
\label{sec:introduction}

As M.~Atiyah \cite[p.~14]{Atiyah2002} observed,
\textquotedbl{}the 21st century might be the era of quantum mathematics
or, if you like, of infinite-dimensional mathematics\textquotedbl{}.
However, in comparison with the finite-dimensional theory, fundamental tools of infinite-dimensional analysis remain to be developed.
Our series of works aims to address these foundational questions
and to develop the corresponding analytic tools in infinite-dimensional spaces.
The main purpose of this paper is to study the second-order differentiability of continuous convex functions on infinite-dimensional Banach spaces.

Convex functions form a fundamental class of functions in analysis.
In finite-dimensional spaces, they enjoy many useful properties
and have broad applications in convex geometry, the calculus of variations, optimization, and partial differential equations.
The classical theorem of Alexandrov \cite{Alexandrov1939} asserts that
every continuous convex function on a finite-dimensional open convex set is second-order Fréchet differentiable almost everywhere with respect to Lebesgue measure.
For related proofs and discussions, see also \cite{Mignot1976,ACH2023}.
The situation changes fundamentally in infinite dimensions.
Borwein--Noll \cite[\S4, Example~1, p.~53]{BN1994} showed that,
on any separable infinite-dimensional Banach space $X$,
for every finite Borel measure $\mu$, there exists a continuous convex function
$f:X\to\mathbb R$ whose set of points of second-order Gâteaux differentiability is $\mu$-null.
For further discussion of second-order differentiability in the measure-theoretic setting and related null sets, see
\cite{BN1994,MZ1998,MM1999,BG2006}.

These negative measure-theoretic results do not rule out the existence of a dense set of points of second-order Gâteaux differentiability for every continuous convex function.
However, to the best of our knowledge, prior to the present work,
no infinite-dimensional Banach space was known on which
every continuous convex function has a dense set of points of second-order Gâteaux differentiability,
let alone a dense set of points of second-order Fréchet differentiability.
On the other hand, Borwein--Noll
\cite[\S3, Example~2, pp.~50--51]{BN1994}
constructed a continuous convex function on a nonseparable Hilbert space that is nowhere second-order Gâteaux differentiable.
Even on the separable Hilbert space $\ell^{2} \left( \mathbb{N} \right)$,
Deville--El Haddad \cite[Proposition~4.4(1), p.~247]{DEH1995}
constructed a $C^{1,1}$ convex function with no point of second-order Fréchet differentiability.
Thus, it appears that one cannot expect points of second-order Fréchet differentiability to exist in general, and it is natural to ask the weaker question of whether every continuous convex function on a separable Hilbert space has at least one point of second-order Gâteaux differentiability,
and whether such points are dense.

This question can be traced back to Vesel\'y--Zaj\'i\v{c}ek
\cite[Problem~9, p.~45]{VZ1989}. Subsequently, Deville--Godefroy--Zizler
\cite[Problem~IV.3, pp.~176--177]{DGZ1993Book}
explicitly posed, in their 1993 monograph, the question of the existence of points of second-order Gâteaux differentiability
for continuous convex functions on $\ell^{2} \left( \mathbb{N} \right)$.
The problem was subsequently discussed in
\cite[\S3.3, Problem~3, p.~412]{DG2001},
\cite[\S5.1, p.~103]{Borwein2010}, and
\cite[\S2, p.~665]{Zag2018}.

The problem has long been recognized as a fundamental and difficult
question in infinite-dimensional convex analysis.
In the setting of separable Hilbert spaces,
Borwein--Noll \cite[pp.~43--44]{BN1994} expressed cautious optimism:
\textquotedbl{}Here in fact, a positive solution seems possible.\textquotedbl{}
They also related the problem to a Sard-type theorem for monotone
operators on Hilbert spaces, describing the two as
\textquotedbl{}equally difficult to establish in infinite dimensions\textquotedbl{}.
Matou\v{s}kov\'a--Zaj\'i\v{c}ek \cite[p.~618]{MZ1998}
described the dense second-order differentiability of arbitrary continuous
convex functions on $\ell^{2} \left( \mathbb{N} \right)$ as
\textquotedbl{}the most interesting open problem in this area\textquotedbl{},
and Deville--Ghoussoub \cite[\S3.3, p.~412]{DG2001}
likewise singled it out as an important open problem.

Borwein \cite[\S5.1, p.~103]{Borwein2010} referred to it as
\textquotedbl{}the most intriguing open question about convex functions\textquotedbl{}.
In contrast to the earlier optimism, however, after discussing the
relevant counterexamples, he suggested looking for a counterexample.
In \cite[\S5.7, p.~106]{Borwein2010}, he remarked that
\textquotedbl{}Counterexamples or complete positive solutions would be spectacular\textquotedbl{}.
The problem was revisited by Zagrodny \cite[pp.~662, 665]{Zag2018}
and was still listed as open in the 2022 monograph of
Guirao--Montesinos--Zizler
\cite[discussion following Theorem~362\textup{(iii)}, p.~278;
\S52.6, Problem~12, p.~502]{GMZ2022}.

In contrast to the second-order case, the first-order differentiability of continuous convex functions in infinite dimensions
has a well-developed theory.
Mazur\textquotesingle{}s theorem \cite{Mazur1933} states that
every continuous convex function on a nonempty open convex subset of a separable Banach space
is Gâteaux differentiable on a dense $G_\delta$ set.
For Fréchet differentiability, the theory of Asplund spaces provides a precise characterization:
every continuous convex function on every nonempty open convex subset of a Banach space $X$
is Fréchet differentiable on a dense $G_\delta$ set
if and only if every separable closed linear subspace of $X$ has a separable dual; see
\cite[Theorems~1 and~2, p.~408]{Stegall1978}.
For related earlier results, see \cite{Asplund1968,NP1975}.
In particular, this conclusion applies to all reflexive Banach spaces and all Banach spaces with separable duals.
For further discussion of first-order differentiability and sets of nondifferentiability, see
\cite{Aronszajn1976,EL1976,Zajicek1979,Giles1982,Fabian1985,
	BP1987,DGZ1993Book,LP2003,BV2010,Zag2020}.

Several partial results on second-order differentiability have been obtained.
By Borwein--Noll \cite[Corollary~4.2, p.~57]{BN1994},
every $C^{1,1}$ convex function on a separable Banach space
has a dense set of points of second-order Gâteaux differentiability.
For continuous convex functions with additional structure,
corresponding second-order differentiability results were also established in \cite{BN1994,MZ1998}.
Furthermore, Kato \cite[\S3, Theorem, p.~699]{Kato1989} proved a generalized second-order differentiability result on separable Hilbert spaces,
formulated in terms of the Mosco convergence of second-order difference quotients.
For further related results, see
\cite{BF1993,Do1992,Noll1993,NT1995,MS1999,
	FWZ1983,MPVZ1993,MV1995,V1993,FZ1999,GJT2007}.

Our first main result is as follows.

\begin{theorem}\label{thm:main-G}
Let $X$ be a separable real Banach space. The following conditions are equivalent.
\begin{enumerate}
\item For every nonempty open convex set $U\subset X$ and every continuous convex function $f:U\to\mathbb R$,
there exists $\mathbf{x}\in U$ such that $f$ is second-order Gâteaux differentiable at $\mathbf{x}$.
\item For every nonempty open convex set $U\subset X$ and every continuous convex function $f:U\to\mathbb R$,
the points of second-order Gâteaux differentiability of $f$ are dense in $U$.
\item  $X$ has martingale type $2$.
\end{enumerate}
\end{theorem}
\begin{remark}\label{1}
For an equivalent formulation of martingale type $2$ in terms of martingale inequalities, see \cite[Remark~3.3, p.~346]{Pisier1975};
for the definitions of the modulus of smoothness and smoothness of power type, see
\cite[pp.~327, 336--337]{Pisier1975}.
By \cite[Proposition 2.4(b), p.~336; Theorem 3.1(b), p.~337]{Pisier1975},
$X$ has martingale type $2$ if and only if $X$ admits an equivalent uniformly smooth norm of power type 2.
By \cite[Lemma 2.1(1), pp.~691--693]{NZ2011},
an equivalent norm $N_X$ is uniformly smooth of power type 2 if and only if
\begin{eqnarray}\label{prop:square-smoothness}
N_X^2\in C^1(X),\qquad
D(N_X^2):X\longrightarrow X^*\text{ is Lipschitz}.
\end{eqnarray}
Only the properties in \eqref{prop:square-smoothness} will be used below.
\end{remark}
\begin{remark}
It is asserted in \cite[\S5.1, p.~103]{Borwein2010} that, for every
$p\in[1,2)\cup(2,\infty)$, there exists a continuous convex function on $\ell^{p} \left( \mathbb{N} \right)$ with no point of second-order Gâteaux differentiability.
By \cite[Exercise~5.5.6, p.~274]{BV2010}, for $2\leqslant p<\infty$,
the usual norm on $\ell^{p} \left( \mathbb{N} \right)$ is uniformly smooth of power type 2;
together with the equivalent characterization in Remark \ref{1}, this shows that $\ell^{p} \left( \mathbb{N} \right)$ has martingale type $2$.
Thus, Theorem \ref{thm:main-G} shows that
the above assertion is false for $p>2$. Moreover, the relevant counterexamples in
\cite[Propositions 2.2 and 3.3 and the subsequent remarks, pp.~47, 52]{BN1994}
concern only $1\leqslant p<2$.
\end{remark}

Surprisingly, for $\ell^{p} \left( \mathbb{N} \right)$ with $2<p<\infty$, the following stronger conclusion holds.
\begin{theorem}\label{thm:main-F}
Let $2<p<\infty$, and let $U\subset\ell^{p} \left( \mathbb{N} \right)$ be a nonempty open convex set.
Every continuous convex function $f:U\to\mathbb R$ is second-order Fréchet differentiable on a dense subset of $U$.
Moreover, at each such point, the second derivative operator
$
 A:\ell^{p} \left( \mathbb{N} \right)\longrightarrow\ell^{\frac{p}{p-1}} \left( \mathbb{N} \right)
$
is compact.
\end{theorem}
\begin{remark}
	Consequently, for $1\leqslant p<\infty$,
	every continuous convex function on every nonempty open convex subset of $\ell^{p} \left( \mathbb{N} \right)$
	has a dense set of points of second-order G\^ateaux differentiability if and only if $p\geqslant2$,
	and a dense set of points of second-order Fr\'echet differentiability if and only if $p>2$.
\end{remark}
The main ideas of the proofs are as follows:
\begin{itemize}
\item[$(1)$:]
Our central idea is to construct a suitable complete metric space and a functional on it,
thereby reducing the existence of points of second-order Gâteaux differentiability of a continuous convex function to the attainment of a minimum by a suitable perturbation of this functional.
More precisely, for a Lipschitz convex function $F:X\to\mathbb R$ in a suitable class,
we construct a complete metric space of triples $\mathbf{s}=(\mathbf{x},Q,g)$, denoted by $(\mathcal S,D)$,
where $Q$ is a suitable upper support function and $g=(g_j)_{j\geqslant1}$ is a sequence of convex functions.
 Let $H_u$ denote the second derivative operator of a function $u$, and set
$$
A_N^{\mathbf{s}}\triangleq
H_Q(\mathbf{x})-\sum\limits_{j=1}^{N}H_{g_j}(\mathbf{x}),\qquad
\pair{A^{\mathbf{s}}\mathbf{h}}{\mathbf{k}}
\triangleq
\lim\limits_{N\to\infty}
\pair{A_N^{\mathbf{s}}\mathbf{h}}{\mathbf{k}}.
$$
In the unit sphere of $X$, choose a dense sequence $(\mathbf{u}_n)_{n\geqslant1}$,
and define the functional
$
J(\mathbf{s})\triangleq
\sum\limits_{n=1}^{\infty}
2^{-n}\pair{A^{\mathbf{s}}\mathbf{u}_n}{\mathbf{u}_n}.
$ The functional $J$ converts the ordering of operators by their quadratic forms into an ordering of real numbers, allowing second-order information to be studied by minimizing a real-valued functional.
Using the variational principle in \cite[Theorem 2.4, p.~389]{LPT2010},
we construct suitable functions $\varphi$ and $P_*$ to obtain the following implication:
$$
\begin{gathered}
	(J+\varphi+P_*)(\mathbf{s})
	=\min\limits_{\mathbf{v}\in\mathcal S}
	(J+\varphi+P_*)(\mathbf{v})
	\\[6pt]
	\Downarrow
	\\[6pt]
	\lim\limits_{t\to0}
	\frac{F(\mathbf{x}+t\mathbf{h})-F(\mathbf{x})
		-tDF(\mathbf{x})\mathbf{h}}{t^2}
	=\frac{1}{2}\pair{A^{\mathbf{s}}\mathbf{h}}{\mathbf{h}},
	\quad\forall\,\mathbf{h}\in X.
\end{gathered}
$$
\item[$(2)$:] Martingale type $2$ provides the precise geometric characterization of second-order Gâteaux differentiability
because an equivalent norm satisfying \eqref{prop:square-smoothness} supplies, in the construction of the upper support functions and the triples,
the required uniform bounds on the second derivative operators.
Conversely, using the Lipschitz smoothness implied by second-order Gâteaux differentiability,
we obtain, through a suitable recursive construction, an equivalent norm on $X$ satisfying \eqref{prop:square-smoothness}.
	\item[$(3)$:]
	For $2<p<\infty$, the usual norm on $\ell^{p} \left( \mathbb{N} \right)$ is
	$C^2$ smooth away from the origin; we use this to construct upper support functions admitting second-order Fréchet expansions.
	By \cite[Theorem~\textup{(Pitt)}, p.~3693]{FZ2003},
	every bounded linear operator from $\ell^{p} \left( \mathbb{N} \right)$ to $\ell^{\frac{p}{p-1}} \left( \mathbb{N} \right)$ is compact.
	Using the compactness of the second derivative operators of the upper support functions and the convexity of the original function,
	we reduce second-order asymptotic estimates in infinitely many directions to estimates in finitely many directions.
	This allows us to strengthen the second-order asymptotic formula holding in each direction to one holding uniformly on the closed unit ball,
	and hence to obtain points of second-order Fréchet differentiability.
\end{itemize}

As a simple application of Theorem \ref{thm:main-G}, we obtain the following characterization.
\begin{theorem}\label{thm:main-P}
Let $X$ be a real Banach space. The following conditions are equivalent.
\begin{enumerate}
\item Every $1$-Lipschitz concave function $g:X\to\mathbb R$
admits a proximal subgradient at some point.
\item For every nonempty open convex set $U\subset X$ and every continuous concave function $g:U\to\mathbb R$,
the points at which $g$ admits a proximal subgradient are dense in $U$.
\item For every nonempty open convex set $U\subset X$ and every continuous convex function $f:U\to\mathbb R$,
the Lipschitz smooth points of $f$ are dense in $U$.
\item $X$ has martingale type $2$.
\end{enumerate}
\end{theorem}
\begin{remark}
	Theorem \ref{thm:main-P} resolves the questions concerning the existence of Lipschitz smooth points in
	\cite[\S VII, p.~22]{Godefroy2001} and
	\cite[\S8.7(b), p.~117]{FMZ2006},
	as well as the proximal subgradient problem in \cite[\S3.3, Problem 2, p.~412]{DG2001}.
	It also gives a complete characterization of the Banach spaces on which the above properties hold for all continuous convex or concave functions.
	In particular, since $c_0$ admits a $C^\infty$ smooth bump function but does not have martingale type $2$,
	these conclusions show that the existence of a smooth bump function does not suffice to ensure that every continuous concave function has a point admitting a proximal subgradient.
	For subsequent discussion of the above questions concerning Lipschitz smooth points and of LD (Lipschitz Asplund) spaces,
	see also \cite[Chapter~36, pp.~377--378; \S52.9.3, p.~504]{GMZ2022}.
\end{remark}
\begin{remark}
Theorems~\ref{thm:main-G} and~\ref{thm:main-P} connect
the second-order differentiability of convex functions with
the local geometry of Banach spaces, in the spirit of the
Ribe program. We refer the reader to Naor~\cite{Naor2012}
for a comprehensive introduction to the Ribe program.
\end{remark}
The rest of the paper is organized as follows. Section \ref{sec:preliminaries} contains the definitions and preliminary results used in the proofs.
Section \ref{sec:proofs} proves Theorems \ref{thm:main-G} and \ref{thm:main-F} and their consequences.
Section \ref{sec:proximal} proves Theorem \ref{thm:main-P}.

\section{Preliminaries}\label{sec:preliminaries}
\subsection{Basic notation}

We write $\mathbb N\triangleq\{1,2,\ldots\}$ and $\mathbb{N}_{0}\triangleq\{0,1,2,\ldots\}$. Throughout this paper, $X,Y$ are real Banach spaces, with norms denoted by
$\norm{\cdot}{X}$ and $\norm{\cdot}{Y}$, respectively.
We denote by $X^*$ the continuous dual of $X$, equipped with the usual dual norm.
For $\mathbf{p}\in X^*$ and $\mathbf{x}\in X$, we write
$
\pair{\mathbf{p}}{\mathbf{x}}
\triangleq\mathbf{p}(\mathbf{x}).
$ We denote by $\mathcal L(X,Y)$ the space of bounded linear operators from $X$ to $Y$,
equipped with the operator norm
$
\norm{T}{\mathcal L(X,Y)}
\triangleq
\sup\limits_{\norm{\mathbf{h}}{X}\leqslant1}
\norm{T\mathbf{h}}{Y}.
$
We write $\mathcal L(X)\triangleq\mathcal L(X,X)$.
For $T\in\mathcal L(X,Y)$, we denote its adjoint by
$T^*\in\mathcal L(Y^*,X^*)$. For an open set $U\subset X$ and a nonnegative integer $k$,
we denote by $C^k(U,Y)$ the space of maps from $U$ to $Y$ that are
$k$ times continuously Fréchet differentiable, and abbreviate
$C^0(U,Y)$ to $C(U,Y)$ and
$C^k(U,\mathbb R)$ to $C^k(U)$.
We denote by $C^\infty(U,Y)$ the space of maps that are continuously Fréchet differentiable of every order,
and by $C_c^\infty(U)$ the space of compactly supported smooth real-valued functions.
For a Fréchet differentiable map $u:U\to Y$,
we denote its Fréchet derivative by $Du(\mathbf{x})\in\mathcal L(X,Y)$. When $u\in C^2(U)$, we regard
$D^2u(\mathbf{x})$ as an operator in $\mathcal L(X,X^*)$ and write
$$
D^2u(\mathbf{x})[\mathbf{h},\mathbf{k}]
\triangleq
\pair{D^2u(\mathbf{x})\mathbf{h}}{\mathbf{k}}.
$$For a nonempty set $E\subset X$ and a map $u:E\to Y$, we write
$$
\Lip(u)\triangleq
\sup\limits_{\substack{\mathbf{x},\mathbf{y}\in E\\
		\mathbf{x}\ne\mathbf{y}}}
\frac{\norm{u(\mathbf{x})-u(\mathbf{y})}{Y}}
{\norm{\mathbf{x}-\mathbf{y}}{X}},
$$
and, for a set $E\subset X$ and a bounded real-valued function $u$ on this set, we write
$$
\norm{u}{\infty}\triangleq
\sup\limits_{\mathbf{x}\in E}|u(\mathbf{x})|.
$$
We denote by $\mathbf{1}_E$ the indicator function of a set $E$.

For $\mathbf{x}\in X$ and $r>0$, we write
$
  B_X(\mathbf{x},r)\triangleq\{\mathbf{y}\in X:\norm{\mathbf{y}-\mathbf{x}}{X}<r\}.
$
The corresponding closed ball is denoted by
$
\overline B_X(\mathbf{x},r)
\triangleq\{\mathbf{y}\in X:\norm{\mathbf{y}-\mathbf{x}}{X}\leqslant r\}.
$

Let $U\subset X$ be a nonempty open convex set, and let $f:U\to\mathbb R$ be continuous and convex.
For $\mathbf{x}\in U$, we define the subdifferential by
$$
 \partial f(\mathbf{x})\triangleq\left\{\mathbf{p}\in X^*:
 f(\mathbf{y})\geqslant f(\mathbf{x})+\mathbf{p}(\mathbf{y}-\mathbf{x})\ \text{for every }\mathbf{y}\in U\text{}\right\}.
$$
A bounded linear operator $A:X\to X^*$ is called symmetric if, for every $\mathbf{h},\mathbf{k}\in X$,
$$
 \pair{A\mathbf{h}}{\mathbf{k}}=\pair{A\mathbf{k}}{\mathbf{h}}.
$$
We call $A$ nonnegative if, for every $\mathbf{h}\in X$,
$$
\pair{A\mathbf{h}}{\mathbf{h}}\geqslant0.
$$
For bounded symmetric operators $A,B:X\to X^*$, we write $A\leqslant B$ if, for every $\mathbf{h}\in X$,
$$
 \pair{A\mathbf{h}}{\mathbf{h}}\leqslant\pair{B\mathbf{h}}{\mathbf{h}}.
$$
For $\mathbf{l}\in X^*$, we define $\mathbf{l}\otimes\mathbf{l}\in\mathcal L(X,X^*)$ by
$$
(\mathbf{l}\otimes\mathbf{l})\mathbf{h}\triangleq\mathbf{l}(\mathbf{h})\mathbf{l}
\quad\text{for every }\mathbf{h}\in X\text{}.
$$

For second-order Gâteaux differentiability, we use the definition in \cite[Definition 2.1 and Remark \textup{(1)}, p.~45]{BN1994},
and also give the corresponding definition of second-order Fréchet differentiability.
\begin{definition}\label{def:second-expansion}
Let $U\subset X$ be a nonempty open convex set, and let $f:U\to\mathbb R$ be continuous and convex.
We say that $f$ is second-order Gâteaux differentiable at $\mathbf{x}\in U$ if there exist $\mathbf{p}\in X^*$ and a bounded symmetric nonnegative operator
$A\in\mathcal L(X,X^*)$ such that, for every fixed $\mathbf{h}\in X$,
\begin{eqnarray}\label{eq:gateaux}
 f(\mathbf{x}+t\mathbf{h})=f(\mathbf{x})+t\mathbf{p}(\mathbf{h})+\frac{t^2}{2}\pair{A\mathbf{h}}{\mathbf{h}}+o_{\mathbf{h}}(t^2),
 \qquad t\to0.
\end{eqnarray}
We say that $f$ is second-order Fréchet differentiable at $\mathbf{x}\in U$ if there exist $\mathbf{p}\in X^*$
and a bounded symmetric nonnegative operator $A\in\mathcal L(X,X^*)$ such that
\begin{eqnarray}\label{eq:frechet}
 f(\mathbf{x}+\mathbf{h})=f(\mathbf{x})+\mathbf{p}(\mathbf{h})+\frac{1}{2}\pair{A\mathbf{h}}{\mathbf{h}}+o(\norm{\mathbf{h}}{X}^2),
 \qquad \mathbf{h}\to\mathbf{0}.
\end{eqnarray}
\end{definition}
\begin{remark}
Throughout this paper, second-order Gâteaux differentiability and second-order Fréchet differentiability
are understood in terms of the Peano-type asymptotic expansions of function values in Definition \ref{def:second-expansion}.
In contrast to second-order Peano differentiability in \cite[Problem 9, p.~45]{VZ1989},
Definition \ref{def:second-expansion} requires the second-order terms in all directions to be represented by a single bounded quadratic form
$\mathbf{h}\mapsto\pair{A\mathbf{h}}{\mathbf{h}}$. The theory of second-order differentiability of convex functions developed in
\cite[Definition 2.1 and Remark (1), p.~45]{BN1994}
and the open problems posed in
\cite[\S5.1, p.~103]{Borwein2010} and
\cite[\S2, p.~665]{Zag2018}
concerning the existence and density of second-order Gâteaux differentiability points
of continuous convex functions on separable Hilbert spaces all use the definition given here.
\end{remark}

\subsection{Basic results}
\begin{lemma}\label{lem:compact-lift}
Let $X$ be a real Banach space, let $U\subset X$ be an open convex set containing the origin, and let
$F:U\to\mathbb R$ be continuous and convex, with $F(\mathbf{0})=0$ and $DF(\mathbf{0})=\mathbf{0}$.
Let $A,B\in\mathcal L(X,X^*)$ be bounded symmetric operators, with $B$ nonnegative and compact.
If
\begin{eqnarray}\label{eq:compact-directional}
\lim\limits_{t\to0}\frac{F(t\mathbf{h})}{t^2}
 =\frac{1}{2}\pair{A\mathbf{h}}{\mathbf{h}}
\quad\text{for every }\mathbf{h}\in X\text{},
\end{eqnarray}
and
\begin{eqnarray}\label{eq:compact-upper}
0\leqslant F(\mathbf{v})
 \leqslant\frac{1}{2}\pair{B\mathbf{v}}{\mathbf{v}}+o\bigl(\norm{\mathbf{v}}{X}^2\bigr),
\qquad \mathbf{v}\to\mathbf{0},
\end{eqnarray}
then $A$ is nonnegative and compact, and
$$
F(\mathbf{v})=\frac{1}{2}\pair{A\mathbf{v}}{\mathbf{v}}+o\bigl(\norm{\mathbf{v}}{X}^2\bigr),
\qquad \mathbf{v}\to\mathbf{0}.
$$
\end{lemma}

\begin{proof}
\step{1}
For $\mathbf{h}\in X$, letting $t\to0$ in \eqref{eq:compact-directional}, we obtain
$$
0\leqslant\frac{1}{2}\pair{A\mathbf{h}}{\mathbf{h}}
 =\lim\limits_{t\to0}\frac{F(t\mathbf{h})}{t^2}
 \leqslant\frac{1}{2}\pair{B\mathbf{h}}{\mathbf{h}}.
$$
Thus $0\leqslant A\leqslant B$. Set
$$
p_B(\mathbf{h})\triangleq\sqrt{\pair{B\mathbf{h}}{\mathbf{h}}},
\qquad
q_A(\mathbf{h})\triangleq\frac{1}{2}\pair{A\mathbf{h}}{\mathbf{h}}.
$$
Clearly, $p_B$ is a seminorm, and
$p_B(\mathbf{h})\leqslant\sqrt{\norm{B}{\mathcal L(X,X^*)}}\norm{\mathbf{h}}{X}$.
Since $B$ is compact, $B(\overline B_X(\mathbf{0},1))$ is totally bounded.
Given $\delta>0$, we may choose
$\mathbf{h}_1,\ldots,\mathbf{h}_m\in\overline B_X(\mathbf{0},1)$ such that, for every $\mathbf{h}\in\overline B_X(\mathbf{0},1)$,
$$
\min\limits_{1\leqslant i\leqslant m}
\norm{B\mathbf{h}-B\mathbf{h}_i}{X^*}
<\frac{\delta^2}{2}.
$$

For any $\mathbf{h}\in\overline B_X(\mathbf{0},1)$, choose $i\in \left\{ 1,2,\cdots ,m \right\}$ such that $\norm{B\mathbf{h}-B\mathbf{h}_i}{X^*}
<\frac{\delta^2}{2}$. Then
$$
\begin{aligned}
p_B^2(\mathbf{h}-\mathbf{h}_i)
&=\pair{B\mathbf{h}-B\mathbf{h}_i}{\mathbf{h}-\mathbf{h}_i}
\leqslant\norm{B\mathbf{h}-B\mathbf{h}_i}{X^*}\norm{\mathbf{h}-\mathbf{h}_i}{X}\\
&\leqslant\norm{B\mathbf{h}-B\mathbf{h}_i}{X^*}
           \bigl(\norm{\mathbf{h}}{X}+\norm{\mathbf{h}_i}{X}\bigr)\\
&\leqslant2\norm{B\mathbf{h}-B\mathbf{h}_i}{X^*}
<\delta^2.
\end{aligned}
$$
Hence, for every $\mathbf{h}\in\overline B_X(\mathbf{0},1)$,
\begin{eqnarray}\label{eq:compact-finite-net}
\min\limits_{1\leqslant i\leqslant m}
p_B(\mathbf{h}-\mathbf{h}_i)<\delta.
\end{eqnarray}
If $p_B(\mathbf{h}-\mathbf{h}_i)<\delta$, then
\begin{eqnarray}\label{eq:compact-quadratic-net}
	\begin{aligned}
		|q_A(\mathbf{h})-q_A(\mathbf{h}_i)|
		&=\frac{1}{2}
		\bigl|\pair{A(\mathbf{h}-\mathbf{h}_i)}{\mathbf{h}+\mathbf{h}_i}\bigr|\\
		&\leqslant\frac{1}{2}
		\sqrt{\pair{A(\mathbf{h}-\mathbf{h}_i)}{\mathbf{h}-\mathbf{h}_i}}
		\sqrt{\pair{A(\mathbf{h}+\mathbf{h}_i)}{\mathbf{h}+\mathbf{h}_i}}\\
		&\leqslant\frac{1}{2}
		p_B(\mathbf{h}-\mathbf{h}_i)p_B(\mathbf{h}+\mathbf{h}_i)
		\leqslant\frac{1}{2}
		p_B(\mathbf{h}-\mathbf{h}_i)
		\bigl(p_B(\mathbf{h})+p_B(\mathbf{h}_i)\bigr)\\
		&\leqslant\frac{1}{2}\delta\sqrt{\norm{B}{\mathcal L(X,X^*)}}
		\bigl(\norm{\mathbf{h}}{X}+\norm{\mathbf{h}_i}{X}\bigr)
		\leqslant\delta\sqrt{\norm{B}{\mathcal L(X,X^*)}}.
	\end{aligned}
\end{eqnarray}

\step{2}
Fix $0<\delta<1$ and set $R\triangleq1+\frac{2}{\delta}$.
For all sufficiently small $|t|>0$, we have $t\overline B_X(\mathbf{0},R)\subset U$.
On $\{\mathbf{w}\in X:t\mathbf{w}\in U\}$, define
$$
F_t(\mathbf{w})\triangleq\frac{F(t\mathbf{w})}{t^2},
\qquad
e_t(R)\triangleq
\sup\limits_{\norm{\mathbf{w}}{X}\leqslant R}
\max\left\{F_t(\mathbf{w})-\frac{1}{2}p_B^2(\mathbf{w}),0\right\}.
$$
By \eqref{eq:compact-upper}, for every $\varepsilon>0$ there exists $r_\varepsilon>0$ such that
$$
\norm{\mathbf{v}}{X}<r_\varepsilon
\quad\Longrightarrow\quad
F(\mathbf{v})-\frac{1}{2}p_B^2(\mathbf{v})
\leqslant\varepsilon\norm{\mathbf{v}}{X}^2.
$$
Consequently,
$$
|t|R<r_\varepsilon
\quad\Longrightarrow\quad
0\leqslant e_t(R)\leqslant\varepsilon R^2.
$$
Thus $\lim\limits_{t\to0}e_t(R)=0$, and, subject to $\norm{\mathbf{w}}{X}\leqslant R$, each $\mathbf{w}\in X$ satisfies
\begin{eqnarray}\label{eq:compact-rescaled-upper}
0\leqslant F_t(\mathbf{w})
\leqslant\frac{1}{2}p_B^2(\mathbf{w})+e_t(R).
\end{eqnarray}
Take any $\mathbf{h}\in\overline B_X(\mathbf{0},1)$,
choose an index satisfying $p_B(\mathbf{h}-\mathbf{h}_i)<\delta$, denote it by $i$, and set
$$
\mathbf{k}_1\triangleq\mathbf{h}_i+\frac{\mathbf{h}-\mathbf{h}_i}{\delta},
\qquad
\mathbf{k}_2\triangleq\mathbf{h}+\frac{\mathbf{h}_i-\mathbf{h}}{\delta}.
$$
Then
$$
\begin{aligned}(1-\delta)\mathbf{h}_{i}+\delta\mathbf{k}_1 & =\mathbf{h},\begin{aligned}\qquad(1-\delta)\mathbf{h}+\delta\mathbf{k}_2 & =\mathbf{h}_{i}\end{aligned}.\end{aligned}
$$
Moreover,
$$
\begin{aligned}
\max\limits_{j\in\{1,2\}}\norm{\mathbf{k}_j}{X}
&\leqslant\max\{\norm{\mathbf{h}}{X},\norm{\mathbf{h}_i}{X}\}
       +\frac{\norm{\mathbf{h}-\mathbf{h}_i}{X}}{\delta}\\
&\leqslant1+\frac{\norm{\mathbf{h}}{X}+\norm{\mathbf{h}_i}{X}}{\delta}
\leqslant1+\frac{2}{\delta}=R,\\
\max\limits_{j\in\{1,2\}}p_B(\mathbf{k}_j)
&\leqslant\max\{p_B(\mathbf{h}),p_B(\mathbf{h}_i)\}
       +\frac{p_B(\mathbf{h}-\mathbf{h}_i)}{\delta}
<\sqrt{\norm{B}{\mathcal L(X,X^*)}}+1.
\end{aligned}
$$
By the convexity and nonnegativity of $F_t$,
$$
\begin{aligned}
&F_t(\mathbf{h})-F_t(\mathbf{h}_i)
\leqslant(1-\delta)F_t(\mathbf{h}_i)
       +\delta F_t(\mathbf{k}_1)-F_t(\mathbf{h}_i)\\
&\quad=\delta\bigl(F_t(\mathbf{k}_1)-F_t(\mathbf{h}_i)\bigr)
\leqslant\delta F_t(\mathbf{k}_1)\leqslant\delta\left[\frac{1}{2}p_B^2(\mathbf{k}_1)+e_t(R)\right]\\
&\quad\leqslant\delta\left[
 \frac{1}{2}\bigl(\sqrt{\norm{B}{\mathcal L(X,X^*)}}+1\bigr)^2+e_t(R)\right].
\end{aligned}
$$
Similarly,
$$
\begin{aligned}
F_t(\mathbf{h}_i)-F_t(\mathbf{h})
&\leqslant(1-\delta)F_t(\mathbf{h})
       +\delta F_t(\mathbf{k}_2)-F_t(\mathbf{h})\\
&=\delta\bigl(F_t(\mathbf{k}_2)-F_t(\mathbf{h})\bigr)
\leqslant\delta F_t(\mathbf{k}_2)\\
&\leqslant\delta\left[
 \frac{1}{2}\bigl(\sqrt{\norm{B}{\mathcal L(X,X^*)}}+1\bigr)^2+e_t(R)\right].
\end{aligned}
$$
Combining this with \eqref{eq:compact-quadratic-net}, we obtain
$$
\begin{aligned}
|F_t(\mathbf{h})-q_A(\mathbf{h})|
&\leqslant|F_t(\mathbf{h})-F_t(\mathbf{h}_i)|
       +|F_t(\mathbf{h}_i)-q_A(\mathbf{h}_i)|
+|q_A(\mathbf{h}_i)-q_A(\mathbf{h})|\\
&\leqslant\delta\left[
 \frac{1}{2}\bigl(\sqrt{\norm{B}{\mathcal L(X,X^*)}}+1\bigr)^2+e_t(R)\right]\\
&\quad+|F_t(\mathbf{h}_i)-q_A(\mathbf{h}_i)|
       +\delta\sqrt{\norm{B}{\mathcal L(X,X^*)}}.
\end{aligned}
$$
Taking the supremum over $\norm{\mathbf{h}}{X}\leqslant1$, we obtain
$$
\begin{aligned}
\sup\limits_{\norm{\mathbf{h}}{X}\leqslant1}
|F_t(\mathbf{h})-q_A(\mathbf{h})|
&\leqslant\max\limits_{1\leqslant i\leqslant m}
 |F_t(\mathbf{h}_i)-q_A(\mathbf{h}_i)|\\
&\quad+\delta\left[
 \frac{1}{2}\bigl(\sqrt{\norm{B}{\mathcal L(X,X^*)}}+1\bigr)^2
 +\sqrt{\norm{B}{\mathcal L(X,X^*)}}+e_t(R)\right].
\end{aligned}
$$
By \eqref{eq:compact-directional} and since $m<\infty$,
$$
\lim\limits_{t\to0}\max\limits_{1\leqslant i\leqslant m}
 |F_t(\mathbf{h}_i)-q_A(\mathbf{h}_i)|=0.
$$
Thus, for every $0<\delta<1$,
$$
\begin{aligned}
0&\leqslant\limsup\limits_{t\to0}
\sup\limits_{\norm{\mathbf{h}}{X}\leqslant1}
|F_t(\mathbf{h})-q_A(\mathbf{h})|\leqslant\delta\left[
 \frac{1}{2}\bigl(\sqrt{\norm{B}{\mathcal L(X,X^*)}}+1\bigr)^2
 +\sqrt{\norm{B}{\mathcal L(X,X^*)}}\right].
\end{aligned}
$$
Letting $\delta\downarrow0$, we obtain
$$
\lim\limits_{t\to0}
\sup\limits_{\norm{\mathbf{h}}{X}\leqslant1}
\left|\frac{F(t\mathbf{h})}{t^2}
      -\frac{1}{2}\pair{A\mathbf{h}}{\mathbf{h}}\right|=0.
$$
For $\mathbf{v}\ne\mathbf{0}$, take
$t=\norm{\mathbf{v}}{X}$ and $\mathbf{h}=\frac{\mathbf{v}}{\norm{\mathbf{v}}{X}}$. As $\mathbf{v}\to\mathbf{0}$, we have
$$
\begin{aligned}
\frac{\left|F(\mathbf{v})-\frac{1}{2}\pair{A\mathbf{v}}{\mathbf{v}}\right|}
     {\norm{\mathbf{v}}{X}^2}
&=\left|F_t(\mathbf{h})-q_A(\mathbf{h})\right|
\leqslant\sup\limits_{\norm{\mathbf{w}}{X}\leqslant1}
 |F_t(\mathbf{w})-q_A(\mathbf{w})|
\longrightarrow0.
\end{aligned}
$$

\step{3}
For every $\mathbf{h},\mathbf{k}\in\overline B_X(\mathbf{0},1)$,
$$
\begin{aligned}
\norm{A\mathbf{h}-A\mathbf{k}}{X^*}
&=\sup\limits_{\norm{\mathbf{v}}{X}\leqslant1}
 \bigl|\pair{A(\mathbf{h}-\mathbf{k})}{\mathbf{v}}\bigr|\\
&\leqslant\sup\limits_{\norm{\mathbf{v}}{X}\leqslant1}
 \sqrt{\pair{A(\mathbf{h}-\mathbf{k})}{\mathbf{h}-\mathbf{k}}}
 \sqrt{\pair{A\mathbf{v}}{\mathbf{v}}}\\
&\leqslant p_B(\mathbf{h}-\mathbf{k})
 \sup\limits_{\norm{\mathbf{v}}{X}\leqslant1}p_B(\mathbf{v})
\leqslant\sqrt{\norm{B}{\mathcal L(X,X^*)}}
          p_B(\mathbf{h}-\mathbf{k}).
\end{aligned}
$$
By \eqref{eq:compact-finite-net},
$$
\sup\limits_{\norm{\mathbf{h}}{X}\leqslant1}
\min\limits_{1\leqslant i\leqslant m}
\norm{A\mathbf{h}-A\mathbf{h}_i}{X^*}
\leqslant\sqrt{\norm{B}{\mathcal L(X,X^*)}}\delta.
$$
Since $\delta>0$ is arbitrary, $A(\overline B_X(\mathbf{0},1))$ is totally bounded.
Since $X^*$ is complete, $A(\overline B_X(\mathbf{0},1))$ is relatively compact; that is, $A$ is compact.
\end{proof}

\begin{definition}\label{def:A}
Let $X$ be a real Banach space. We denote by $\mathcal A(X)$ the class of all functions
$u\in C^1(X)$ for which the bound $\sup\limits_{\mathbf{x}\in X}\norm{H_u(\mathbf{x})}{\mathcal L(X,X^*)}<\infty$ holds for a map
$H_u:X\to\mathcal L(X,X^*)$ satisfying, for every $\mathbf{x},\mathbf{h}\in X$,
\begin{eqnarray}\label{eq:A-definition}
\lim\limits_{t\to0}
\norm{\frac{Du(\mathbf{x}+t\mathbf{h})-Du(\mathbf{x})}{t}-H_u(\mathbf{x})\mathbf{h}}{X^*}=0,
\qquad H_u(\cdot)\mathbf{h}\in C(X,X^*).
\end{eqnarray}
\end{definition}
\begin{remark}
	Clearly, $\mathcal A(X)$ is a real vector space
	containing every function in $C^2(X)$ with bounded second Fréchet derivative.
	For every $u\in\mathcal A(X)$, $T\in\mathcal L(X)$,
	and $\mathbf{z}\in X$, we have
	$u(T(\cdot)+\mathbf{z})\in\mathcal A(X)$.
	Moreover, if $\varphi\in C^2(\mathbb R)$ satisfies
	$$
	\sup\limits_{\mathbf{x}\in X}|\varphi'(u(\mathbf{x}))|<\infty,
	\qquad
	\sup\limits_{\mathbf{x}\in X}|\varphi''(u(\mathbf{x}))|
	\norm{Du(\mathbf{x})}{X^*}^2<\infty,
	$$
	then $\varphi\circ u\in\mathcal A(X)$.
\end{remark}
The following result is elementary; we include a proof for the reader\textquotesingle{}s convenience.
\begin{lemma}\label{lem:A-calculus}
	Let $u\in\mathcal A(X)$ and write
	$
	M\triangleq\sup\limits_{\mathbf{x}\in X}
	\norm{H_u(\mathbf{x})}{\mathcal L(X,X^*)}.
	$
	Then the following assertions hold.
	\begin{enumerate}
		\item For every $\mathbf{x}\in X$,
		$H_u(\mathbf{x})$ is symmetric; that is, for every
		$\mathbf{h},\mathbf{k}\in X$,
		$$
		\pair{H_u(\mathbf{x})\mathbf{h}}{\mathbf{k}}
		=\pair{H_u(\mathbf{x})\mathbf{k}}{\mathbf{h}}.
		$$

		\item For every $\mathbf{x},\mathbf{v}\in X$,
		\begin{eqnarray}\label{eq:gradient-integral}
		Du(\mathbf{x}+\mathbf{v})-Du(\mathbf{x})
		=\int_0^1H_u(\mathbf{x}+s\mathbf{v})\mathbf{v}\,\mathrm ds,
		\end{eqnarray}
		and
		\begin{eqnarray}\label{eq:A-estimates}
		\begin{aligned}
			\norm{Du(\mathbf{x}+\mathbf{v})-Du(\mathbf{x})}{X^*}
			\leqslant M\norm{\mathbf{v}}{X},\qquad
			\left|u(\mathbf{x}+\mathbf{v})-u(\mathbf{x})
			-Du(\mathbf{x})\mathbf{v}\right|
			\leqslant\frac{M}{2}\norm{\mathbf{v}}{X}^2.
		\end{aligned}
		\end{eqnarray}

		\item For every fixed $\mathbf{x},\mathbf{h}\in X$, as
		$t\to0$, we have
		\begin{eqnarray}\label{eq:A-taylor}
		u(\mathbf{x}+t\mathbf{h})
		=u(\mathbf{x})+tDu(\mathbf{x})\mathbf{h}
		+\frac{t^2}{2}\pair{H_u(\mathbf{x})\mathbf{h}}{\mathbf{h}}
		+o_{\mathbf{h}}(t^2).
		\end{eqnarray}

		\item $u$ is convex if and only if, for every $\mathbf{x}\in X$,
		we have
		$
		H_u(\mathbf{x})\geqslant0.
		$
	\end{enumerate}
\end{lemma}

\begin{proof}
Fix $\mathbf{x},\mathbf{h},\mathbf{k}\in X$. For $(s,t)\in\mathbb R^2$, define $\varphi(s,t)\triangleq u(\mathbf{x}+s\mathbf{h}+t\mathbf{k})$. By \eqref{eq:A-definition},
$$
\begin{aligned}
	\frac{\partial\varphi}{\partial s}(s,t)
	&=Du(\mathbf{x}+s\mathbf{h}+t\mathbf{k})\mathbf{h},\qquad
	\frac{\partial\varphi}{\partial t}(s,t)
	=Du(\mathbf{x}+s\mathbf{h}+t\mathbf{k})\mathbf{k},\\
	\frac{\partial}{\partial s}\frac{\partial\varphi}{\partial t}(s,t)
	&=\pair{H_u(\mathbf{x}+s\mathbf{h}+t\mathbf{k})\mathbf{h}}{\mathbf{k}},\qquad
	\frac{\partial}{\partial t}\frac{\partial\varphi}{\partial s}(s,t)
	=\pair{H_u(\mathbf{x}+s\mathbf{h}+t\mathbf{k})\mathbf{k}}{\mathbf{h}}.
\end{aligned}
$$
These partial derivatives are continuous, and hence
$$
\pair{H_u(\mathbf{x})\mathbf{h}}{\mathbf{k}}
=\frac{\partial}{\partial s}\frac{\partial\varphi}{\partial t}(0,0)
=\frac{\partial}{\partial t}\frac{\partial\varphi}{\partial s}(0,0)
=\pair{H_u(\mathbf{x})\mathbf{k}}{\mathbf{h}}.
$$

Fix $\mathbf{x},\mathbf{v}\in X$ and set $g(s)\triangleq Du(\mathbf{x}+s\mathbf{v})$.
By \eqref{eq:A-definition}, $g\in C^1(\mathbb R,X^*),\quad g'(s)=H_u(\mathbf{x}+s\mathbf{v})\mathbf{v}$. Therefore,
$$
\begin{aligned}
Du(\mathbf{x}+\mathbf{v})-Du(\mathbf{x})
&=g(1)-g(0)=\int_0^1g'(s)\,\mathrm ds=\int_0^1H_u(\mathbf{x}+s\mathbf{v})\mathbf{v}\,\mathrm ds.
\end{aligned}
$$
Thus
$$
\begin{aligned}
\norm{Du(\mathbf{x}+\mathbf{v})-Du(\mathbf{x})}{X^*}
&\leqslant\int_0^1\norm{H_u(\mathbf{x}+s\mathbf{v})\mathbf{v}}{X^*}\,\mathrm ds\leqslant M\norm{\mathbf{v}}{X}\int_0^1\mathrm ds=M\norm{\mathbf{v}}{X}.
\end{aligned}
$$

Set $f(s)\triangleq u(\mathbf{x}+s\mathbf{v})$. Then $f\in C^2(\mathbb R)$, and
$$
f'(s)=Du(\mathbf{x}+s\mathbf{v})\mathbf{v},\qquad
f''(s)=\pair{H_u(\mathbf{x}+s\mathbf{v})\mathbf{v}}{\mathbf{v}}.
$$
Thus $u$ is convex if and only if, for every $\mathbf{x}, \mathbf{v}\in X$, the function $f$ is convex. This is also equivalent to the following condition holding for every $\mathbf{x}\in X$:
$
H_u(\mathbf{x})\geqslant0.
$

Moreover, for $\mathbf{x},\mathbf{v}\in X$, we have
\begin{eqnarray}\label{wozhenshirengongxiede}
	\begin{aligned}
		u(\mathbf{x}+\mathbf{v})-u(\mathbf{x})-Du(\mathbf{x})\mathbf{v}
		&=f(1)-f(0)-f'(0)=\int_0^1(1-s)f''(s)\,\mathrm ds\\
		&=\int_0^1(1-s)\pair{H_u(\mathbf{x}+s\mathbf{v})\mathbf{v}}{\mathbf{v}}\,\mathrm ds.
	\end{aligned}
\end{eqnarray}
Hence
$$
\begin{aligned}
&\left|u(\mathbf{x}+\mathbf{v})-u(\mathbf{x})-Du(\mathbf{x})\mathbf{v}\right|\\
&\quad\leqslant\int_0^1(1-s)\norm{H_u(\mathbf{x}+s\mathbf{v})\mathbf{v}}{X^*}\norm{\mathbf{v}}{X}\,\mathrm ds
\leqslant M\norm{\mathbf{v}}{X}^2\int_0^1(1-s)\,\mathrm ds
=\frac{M}{2}\norm{\mathbf{v}}{X}^2.
\end{aligned}
$$
This proves \eqref{eq:A-estimates}.

Replacing $\mathbf{v}$ by $t\mathbf{h}$ in \eqref{wozhenshirengongxiede}, we obtain
$$
\begin{aligned}
&u(\mathbf{x}+t\mathbf{h})-u(\mathbf{x})-tDu(\mathbf{x})\mathbf{h}
-\frac{t^2}{2}\pair{H_u(\mathbf{x})\mathbf{h}}{\mathbf{h}}\\
&\quad=t^2\int_0^1(1-s)
\pair{\bigl(H_u(\mathbf{x}+st\mathbf{h})-H_u(\mathbf{x})\bigr)\mathbf{h}}
{\mathbf{h}}\,\mathrm ds.
\end{aligned}
$$
For $t\ne0$,
$$
\begin{aligned}
&\frac{1}{t^2}
\left|u(\mathbf{x}+t\mathbf{h})-u(\mathbf{x})-tDu(\mathbf{x})\mathbf{h}
-\frac{t^2}{2}\pair{H_u(\mathbf{x})\mathbf{h}}{\mathbf{h}}\right|\\
&\quad\leqslant\norm{\mathbf{h}}{X}
\int_0^1(1-s)
\norm{\bigl(H_u(\mathbf{x}+st\mathbf{h})-H_u(\mathbf{x})\bigr)\mathbf{h}}{X^*}
\,\mathrm ds\\
&\quad\leqslant\frac{\norm{\mathbf{h}}{X}}{2}
\sup\limits_{0\leqslant s\leqslant1}
\norm{\bigl(H_u(\mathbf{x}+st\mathbf{h})-H_u(\mathbf{x})\bigr)\mathbf{h}}{X^*}
\longrightarrow0.
\end{aligned}
$$
The last limit follows from the continuity of $H_u(\cdot)\mathbf{h}$ at $\mathbf{x}$,
which proves \eqref{eq:A-taylor}.
\end{proof}

For the remainder of this section, let $X$ be a separable infinite-dimensional real Banach space, and fix an equivalent norm $\norm{\mathbf{x}}{X}$ satisfying

\begin{eqnarray}
q(\mathbf{x})\triangleq\norm{\mathbf{x}}{X}^2 \in C^1(X),\qquad
\norm{Dq(\mathbf{x})-Dq(\mathbf{y})}{X^*}
\leqslant\kappa\norm{\mathbf{x}-\mathbf{y}}{X},
\qquad\mathbf{x},\mathbf{y}\in X,
\label{eq:q-lipschitz}
\end{eqnarray}
where $\kappa\geqslant2$.

\begin{lemma}\label{lem:regularized-square}
For every $\delta>0$, there exists an even convex function $r_\delta\in\mathcal A(X)$ such that
\begin{eqnarray}\label{eq:rdelta-bounds}
\begin{gathered}
r_\delta(\mathbf{0})=0,\qquad Dr_\delta(\mathbf{0})=\mathbf{0},\\
\norm{\mathbf{x}}{X}^2-\delta^2\leqslant r_\delta(\mathbf{x})
\leqslant\frac{\kappa}{2}\norm{\mathbf{x}}{X}^2,\\
0\leqslant H_{r_\delta}(\mathbf{x}),\qquad
\sup\limits_{\mathbf{x}\in X}
\norm{H_{r_\delta}(\mathbf{x})}{\mathcal L(X,X^*)}\leqslant\kappa.
\end{gathered}
\end{eqnarray}
These statements hold for every $\mathbf{x}\in X$.
\end{lemma}

\begin{proof}
We use the construction in \cite[proof of Lemma 2.6, pp.~617--618]{MPVZ1993}.
Choose a linearly independent sequence of unit vectors $(\mathbf{e}_j)_{j\in\mathbb N}$
and a sequence of positive numbers $(a_j)_{j\in\mathbb N}$ such that
$$
\overline{\operatorname{span}\{\mathbf{e}_j:j\in\mathbb N\}}=X,
\qquad\sum\limits_{j=1}^{\infty}a_j\leqslant\delta.
$$
Choose an even function $\theta\in C_c^\infty(-1,1)$ satisfying $\theta\geqslant0,\quad\int_{\mathbb R}\theta(s)\,\mathrm ds=1$. Let $(\xi_j)_{j\in\mathbb N}$ be independent real random variables, each with probability density $\theta$.
Since
$$
\mathbb P\left(\bigcup\limits_{j=1}^{\infty}\{|\xi_j|>1\}\right)
\leqslant\sum\limits_{j=1}^{\infty}\mathbb P\{|\xi_j|>1\}
=\sum\limits_{j=1}^{\infty}\int_{\mathbb R\setminus[-1,1]}\theta(s)\,\mathrm ds=0,
$$
we have, almost surely,
$$
\sum\limits_{j=1}^{\infty}\norm{a_j\xi_j\mathbf{e}_j}{X}
=\sum\limits_{j=1}^{\infty}a_j|\xi_j|
\leqslant\sum\limits_{j=1}^{\infty}a_j
\leqslant\delta.
$$
Thus, by the completeness of $X$, the series $\mathbf{Z}\triangleq\sum\limits_{j=1}^{\infty}a_j\xi_j\mathbf{e}_j$ converges absolutely almost surely. Moreover, almost surely,
$$
\norm{\mathbf{Z}}{X}\leqslant\delta,\qquad
\norm{\mathbf{Z}-\sum\limits_{j=1}^{m}a_j\xi_j\mathbf{e}_j}{X}
\leqslant\sum\limits_{j=m+1}^{\infty}a_j\longrightarrow0.
$$
Each finite partial sum is strongly measurable, so the almost sure limit $\mathbf{Z}$ is strongly measurable.
By the continuity of $q$ and $Dq$,
$q(\mathbf{x}+\mathbf{Z})$ and $Dq(\mathbf{x}+\mathbf{Z})$ are also strongly measurable.

We use $q(\mathbf{x})=\norm{\mathbf{x}}{X}^2$ and the estimate
$$
Dq(\mathbf{0})=\mathbf{0},\qquad
\norm{Dq(\mathbf{x})}{X^*}
=\norm{Dq(\mathbf{x})-Dq(\mathbf{0})}{X^*}
\leqslant\kappa\norm{\mathbf{x}}{X}.
$$
Consequently,
$$
\begin{aligned}
\mathbb E\bigl|q(\mathbf{x}+\mathbf{Z})-q(\mathbf{Z})\bigr|
&\leqslant\mathbb E\bigl(\norm{\mathbf{x}+\mathbf{Z}}{X}^2+\norm{\mathbf{Z}}{X}^2\bigr)
\leqslant(\norm{\mathbf{x}}{X}+\delta)^2+\delta^2<\infty,\\
\mathbb E\norm{Dq(\mathbf{x}+\mathbf{Z})}{X^*}
&\leqslant\kappa\mathbb E\norm{\mathbf{x}+\mathbf{Z}}{X}
\leqslant\kappa(\norm{\mathbf{x}}{X}+\delta)<\infty.
\end{aligned}
$$
All expectations below are Bochner integrals. Define
$$
r_\delta(\mathbf{x})\triangleq
\mathbb E\bigl[q(\mathbf{x}+\mathbf{Z})-q(\mathbf{Z})\bigr],
\qquad\mathbf{x}\in X.
$$

Since $\theta$ is even and $(\xi_j)_{j\in\mathbb N}$ are independent, $\sum\limits_{j=1}^{N}a_j\xi_j\mathbf{e}_j,-\sum\limits_{j=1}^{N}a_j\xi_j\mathbf{e}_j$ have the same distribution for every $N\in \mathbb{N}$. Their almost sure limits therefore also have the same distribution, so $\mathbf{Z}$ and $-\mathbf{Z}$ have the same distribution.
Hence
$$
\begin{aligned}
r_\delta(-\mathbf{x})
&=\mathbb E\bigl[q(-\mathbf{x}+\mathbf{Z})-q(\mathbf{Z})\bigr]
=\mathbb E\bigl[q(-\mathbf{x}-\mathbf{Z})-q(-\mathbf{Z})\bigr]\\
&=\mathbb E\bigl[q(\mathbf{x}+\mathbf{Z})-q(\mathbf{Z})\bigr]
=r_\delta(\mathbf{x}),\qquad r_\delta(\mathbf{0})=0.
\end{aligned}
$$
For every $0\leqslant\lambda\leqslant1$,
$$
\begin{aligned}
q\bigl((1-\lambda)\mathbf{x}+\lambda\mathbf{y}\bigr)
&=\norm{(1-\lambda)\mathbf{x}+\lambda\mathbf{y}}{X}^2
\leqslant\bigl((1-\lambda)\norm{\mathbf{x}}{X}+\lambda\norm{\mathbf{y}}{X}\bigr)^2\\
&\leqslant(1-\lambda)\norm{\mathbf{x}}{X}^2+\lambda\norm{\mathbf{y}}{X}^2
=(1-\lambda)q(\mathbf{x})+\lambda q(\mathbf{y}).
\end{aligned}
$$
Thus
$$
\begin{aligned}
r_\delta\bigl((1-\lambda)\mathbf{x}+\lambda\mathbf{y}\bigr)
&=\mathbb E q\bigl((1-\lambda)(\mathbf{x}+\mathbf{Z})
+\lambda(\mathbf{y}+\mathbf{Z})\bigr)-\mathbb E q(\mathbf{Z})\\
&\leqslant(1-\lambda)\mathbb E q(\mathbf{x}+\mathbf{Z})
+\lambda\mathbb E q(\mathbf{y}+\mathbf{Z})-\mathbb E q(\mathbf{Z})\\
&=(1-\lambda)r_\delta(\mathbf{x})+\lambda r_\delta(\mathbf{y}).
\end{aligned}
$$
Since $r_\delta$ is even and convex,
$$
0=r_\delta(\mathbf{0})
\leqslant\frac{r_\delta(\mathbf{x})+r_\delta(-\mathbf{x})}{2}
=r_\delta(\mathbf{x}).
$$

For every $\mathbf{x},\mathbf{h}\in X$,
$$
\begin{aligned}
&r_\delta(\mathbf{x}+\mathbf{h})-r_\delta(\mathbf{x})
-\bigl(\mathbb E Dq(\mathbf{x}+\mathbf{Z})\bigr)(\mathbf{h})\\
&\quad=\mathbb E\bigl[q(\mathbf{x}+\mathbf{Z}+\mathbf{h})
-q(\mathbf{x}+\mathbf{Z})-Dq(\mathbf{x}+\mathbf{Z})\mathbf{h}\bigr]\\
&\quad=\mathbb E\int_0^1
\bigl(Dq(\mathbf{x}+\mathbf{Z}+s\mathbf{h})
-Dq(\mathbf{x}+\mathbf{Z})\bigr)\mathbf{h}\,\mathrm ds.
\end{aligned}
$$
Combining this with \eqref{eq:q-lipschitz}, we obtain
$$
\begin{aligned}
&\left|r_\delta(\mathbf{x}+\mathbf{h})-r_\delta(\mathbf{x})
-\bigl(\mathbb E Dq(\mathbf{x}+\mathbf{Z})\bigr)(\mathbf{h})\right|\\
&\quad\leqslant\mathbb E\int_0^1
\norm{Dq(\mathbf{x}+\mathbf{Z}+s\mathbf{h})-Dq(\mathbf{x}+\mathbf{Z})}{X^*}
\norm{\mathbf{h}}{X}\,\mathrm ds\\
&\quad\leqslant\mathbb E\int_0^1\kappa s\norm{\mathbf{h}}{X}^2\,\mathrm ds
=\kappa\norm{\mathbf{h}}{X}^2\int_0^1s\,\mathrm ds
=\frac{\kappa}{2}\norm{\mathbf{h}}{X}^2.
\end{aligned}
$$
Thus $r_\delta$ is Fréchet differentiable, with $Dr_\delta(\mathbf{x})=\mathbb E Dq(\mathbf{x}+\mathbf{Z})$. Furthermore, since
$$
\begin{aligned}
\norm{Dr_\delta(\mathbf{x})-Dr_\delta(\mathbf{y})}{X^*}
&=\norm{\mathbb E\bigl[Dq(\mathbf{x}+\mathbf{Z})-Dq(\mathbf{y}+\mathbf{Z})\bigr]}{X^*}\\
&\leqslant\mathbb E\norm{Dq(\mathbf{x}+\mathbf{Z})-Dq(\mathbf{y}+\mathbf{Z})}{X^*}
\leqslant\kappa\norm{\mathbf{x}-\mathbf{y}}{X},
\end{aligned}
$$
we obtain $r_\delta\in C^1(X)$ and
$$
\Lip(Dr_\delta)
=\sup\limits_{\substack{\mathbf{x},\mathbf{y}\in X\\\mathbf{x}\ne\mathbf{y}}}
\frac{\norm{Dr_\delta(\mathbf{x})-Dr_\delta(\mathbf{y})}{X^*}}
{\norm{\mathbf{x}-\mathbf{y}}{X}}
\leqslant\kappa.
$$
Since $r_\delta$ is even, for every $\mathbf{h}\in X$,
$$
Dr_\delta(\mathbf{0})\mathbf{h}
=\lim\limits_{t\to0}\frac{r_\delta(t\mathbf{h})-r_\delta(\mathbf{0})}{t}
=\lim\limits_{t\to0}\frac{r_\delta(-t\mathbf{h})-r_\delta(\mathbf{0})}{t}
=-Dr_\delta(\mathbf{0})\mathbf{h}.
$$
Hence $Dr_\delta(\mathbf{0})=\mathbf{0}$.

Fix $j\in\mathbb N$. The random variables $\xi_j$ and
$\mathbf{Z}-a_j\xi_j\mathbf{e}_j$ are independent.
Integrating first with respect to $\xi_j$ and then making a translation in the one-dimensional integral, we obtain
$$
\begin{aligned}
Dr_\delta(\mathbf{x}+t\mathbf{e}_j)
&=\mathbb E\int_{\mathbb R}
Dq\bigl(\mathbf{x}+\mathbf{Z}+a_j(s-\xi_j)\mathbf{e}_j
+t\mathbf{e}_j\bigr)\theta(s)\,\mathrm ds\\
&=\mathbb E\int_{\mathbb R}
Dq\bigl(\mathbf{x}+\mathbf{Z}+a_j(s-\xi_j)\mathbf{e}_j\bigr)
\theta\left(s-\frac{t}{a_j}\right)\,\mathrm ds.
\end{aligned}
$$
Thus, for $t\ne0$,
\begin{eqnarray}\label{woaichina}
	\begin{aligned}
		&\frac{Dr_\delta(\mathbf{x}+t\mathbf{e}_j)-Dr_\delta(\mathbf{x})}{t}=\mathbb E\int_{\mathbb R}
		Dq\bigl(\mathbf{x}+\mathbf{Z}+a_j(s-\xi_j)\mathbf{e}_j\bigr)
		\frac{\theta\left(s-\frac{t}{a_j}\right)-\theta(s)}{t}\,\mathrm ds.
	\end{aligned}
\end{eqnarray}
When $0<|t|\leqslant a_j$, the inclusion $\supp\theta\subset[-1,1]$ and the mean value theorem give
$$
\left|\frac{\theta\left(s-\frac{t}{a_j}\right)-\theta(s)}{t}\right|
\leqslant\frac{\norm{\theta'}{\infty}}{a_j}\mathbf{1}_{[-2,2]}(s).
$$
For $|s|\leqslant2$, we have, almost surely,
$$
\begin{aligned}
\norm{\mathbf{Z}+a_j(s-\xi_j)\mathbf{e}_j}{X}
&=\norm{\sum\limits_{k\ne j}a_k\xi_k\mathbf{e}_k+a_js\mathbf{e}_j}{X}\leqslant\sum\limits_{k\ne j}a_k+a_j|s|\leqslant\delta+a_j.
\end{aligned}
$$
Hence the $X^*$-norm of the integrand in
\eqref{woaichina} is bounded by
$$
\frac{\kappa}{a_j}
\bigl(\norm{\mathbf{x}}{X}+\delta+a_j\bigr)
\norm{\theta'}{\infty}\mathbf{1}_{[-2,2]}(s).
$$
Letting $t\to0$ and applying the dominated convergence theorem, we obtain in $X^*$
\begin{eqnarray}\label{eq:convolution-derivative}
\begin{aligned}
\partial_{\mathbf{e}_j}Dr_\delta(\mathbf{x})
&\triangleq\lim\limits_{t\to0}
\frac{Dr_\delta(\mathbf{x}+t\mathbf{e}_j)-Dr_\delta(\mathbf{x})}{t}=-\frac{1}{a_j}\mathbb E\int_{\mathbb R}
Dq\bigl(\mathbf{x}+\mathbf{Z}+a_j(s-\xi_j)\mathbf{e}_j\bigr)
\theta'(s)\,\mathrm ds.
\end{aligned}
\end{eqnarray}
For every $\mathbf{x},\mathbf{y}\in X$,
$$
\begin{aligned}
\norm{\partial_{\mathbf{e}_j}Dr_\delta(\mathbf{x})-\partial_{\mathbf{e}_j}Dr_\delta(\mathbf{y})}{X^*}
&\leqslant\frac{\kappa}{a_j}\mathbb E\int_{\mathbb R}
\norm{\mathbf{x}-\mathbf{y}}{X}|\theta'(s)|\,\mathrm ds=\frac{\kappa}{a_j}\norm{\mathbf{x}-\mathbf{y}}{X}
\int_{\mathbb R}|\theta'(s)|\,\mathrm ds.
\end{aligned}
$$
Thus $\partial_{\mathbf{e}_j}Dr_\delta:X\to X^*$ is norm-continuous.

Fix $\mathbf{x}\in X$. For every $m\in\mathbb N$, the map
$$
(s_1,\ldots,s_m)\longmapsto
Dr_\delta\left(\mathbf{x}+\sum\limits_{j=1}^m s_j\mathbf{e}_j\right)
$$
has continuous first partial derivatives, and therefore belongs to $C^1(\mathbb R^m,X^*)$.
Consequently, for $\mathbf{h}=\sum\limits_{j=1}^m c_j\mathbf{e}_j$,
$$
\lim\limits_{t\to0}
\frac{Dr_\delta(\mathbf{x}+t\mathbf{h})-Dr_\delta(\mathbf{x})}{t}
=\sum\limits_{j=1}^m c_j\partial_{\mathbf{e}_j}Dr_\delta(\mathbf{x}).
$$
Moreover,
$$
\begin{aligned}
\norm{\sum\limits_{j=1}^m c_j\partial_{\mathbf{e}_j}Dr_\delta(\mathbf{x})}{X^*}
&=\lim\limits_{t\to0}
\frac{\norm{Dr_\delta(\mathbf{x}+t\mathbf{h})-Dr_\delta(\mathbf{x})}{X^*}}{|t|}\leqslant\limsup\limits_{t\to0}\frac{\kappa\norm{t\mathbf{h}}{X}}{|t|}
=\kappa\norm{\mathbf{h}}{X}.
\end{aligned}
$$
Thus, on the dense linear subspace $\operatorname{span}\{\mathbf{e}_j:j\in\mathbb N\}$,
$$
\sum\limits_{j=1}^m c_j\mathbf{e}_j
\longmapsto\sum\limits_{j=1}^m c_j\partial_{\mathbf{e}_j}Dr_\delta(\mathbf{x})
$$
defines a linear map with norm at most $\kappa$.
Denote its unique continuous linear extension by $H_{r_\delta}(\mathbf{x})\in\mathcal L(X,X^*)$; then $\norm{H_{r_\delta}(\mathbf{x})}{\mathcal L(X,X^*)}\leqslant\kappa$.

To verify Definition \ref{def:A}, fix $\mathbf{h}\in X$ and choose
$\mathbf{h}_m\in\operatorname{span}\{\mathbf{e}_j:j\in\mathbb N\}$
such that $\mathbf{h}_m\to\mathbf{h}$. For $t\ne0$,
$$
\begin{aligned}
&\norm{\frac{Dr_\delta(\mathbf{x}+t\mathbf{h})-Dr_\delta(\mathbf{x})}{t}
-H_{r_\delta}(\mathbf{x})\mathbf{h}}{X^*}\\
&\quad\leqslant
\frac{\norm{Dr_\delta(\mathbf{x}+t\mathbf{h})-Dr_\delta(\mathbf{x}+t\mathbf{h}_m)}{X^*}}{|t|}
+\norm{H_{r_\delta}(\mathbf{x})(\mathbf{h}-\mathbf{h}_m)}{X^*}\\
&\qquad+\norm{\frac{Dr_\delta(\mathbf{x}+t\mathbf{h}_m)-Dr_\delta(\mathbf{x})}{t}
-H_{r_\delta}(\mathbf{x})\mathbf{h}_m}{X^*}\\
&\quad\leqslant2\kappa\norm{\mathbf{h}-\mathbf{h}_m}{X}
+\norm{\frac{Dr_\delta(\mathbf{x}+t\mathbf{h}_m)-Dr_\delta(\mathbf{x})}{t}
-H_{r_\delta}(\mathbf{x})\mathbf{h}_m}{X^*}.
\end{aligned}
$$
Thus, for each $m$,
$$
\limsup\limits_{t\to0}
\norm{\frac{Dr_\delta(\mathbf{x}+t\mathbf{h})-Dr_\delta(\mathbf{x})}{t}
-H_{r_\delta}(\mathbf{x})\mathbf{h}}{X^*}
\leqslant2\kappa\norm{\mathbf{h}-\mathbf{h}_m}{X}.
$$
Letting $m\to\infty$, we obtain the limit in \eqref{eq:A-definition}.

For each $m$, $H_{r_\delta}(\cdot)\mathbf{h}_m$ is a linear combination of finitely many continuous maps.
Moreover,
$$
\begin{aligned}
\norm{H_{r_\delta}(\mathbf{x}')\mathbf{h}-H_{r_\delta}(\mathbf{x})\mathbf{h}}{X^*}
&\leqslant\norm{H_{r_\delta}(\mathbf{x}')(\mathbf{h}-\mathbf{h}_m)}{X^*}
+\norm{H_{r_\delta}(\mathbf{x})(\mathbf{h}-\mathbf{h}_m)}{X^*}\\
&\quad+\norm{H_{r_\delta}(\mathbf{x}')\mathbf{h}_m-H_{r_\delta}(\mathbf{x})\mathbf{h}_m}{X^*}\\
&\leqslant2\kappa\norm{\mathbf{h}-\mathbf{h}_m}{X}
+\norm{H_{r_\delta}(\mathbf{x}')\mathbf{h}_m-H_{r_\delta}(\mathbf{x})\mathbf{h}_m}{X^*}.
\end{aligned}
$$
Letting first $\mathbf{x}'\to\mathbf{x}$ and then $m\to\infty$, we obtain
$$
\lim\limits_{\mathbf{x}'\to\mathbf{x}}
\norm{H_{r_\delta}(\mathbf{x}')\mathbf{h}
-H_{r_\delta}(\mathbf{x})\mathbf{h}}{X^*}=0.
$$
Hence $r_\delta\in\mathcal A(X)$.

Since $\theta$ is even, $\mathbb E\xi_j=\int_{-1}^1s\theta(s)\,\mathrm ds=0$.
Since
$$\mathbb E\norm{\mathbf{Z}-\sum\limits_{j=1}^{m}
	a_j\xi_j\mathbf{e}_j}{X}
\leqslant\sum\limits_{j=m+1}^{\infty}a_j
\to0,$$we have
$$
\mathbb E\mathbf{Z}
=\lim\limits_{m\to\infty}\sum\limits_{j=1}^m a_j\mathbb E\xi_j\mathbf{e}_j
=\mathbf{0}.
$$
By the convexity of $q$,
$$
\begin{aligned}
\mathbb E q(\mathbf{x}+\mathbf{Z})
&\geqslant\mathbb E\bigl[q(\mathbf{x})+Dq(\mathbf{x})\mathbf{Z}\bigr]=q(\mathbf{x})+Dq(\mathbf{x})\mathbb E\mathbf{Z}=q(\mathbf{x}).
\end{aligned}
$$
Combining this with $0\leqslant\mathbb E q(\mathbf{Z})\leqslant\delta^2$, we obtain
$$
r_\delta(\mathbf{x})
=\mathbb E q(\mathbf{x}+\mathbf{Z})-\mathbb E q(\mathbf{Z})
\geqslant q(\mathbf{x})-\mathbb E q(\mathbf{Z})
\geqslant\norm{\mathbf{x}}{X}^2-\delta^2.
$$
On the other hand, \eqref{eq:A-estimates} gives
$$
\begin{aligned}
0\leqslant r_\delta(\mathbf{x})
&=\left|r_\delta(\mathbf{x})-r_\delta(\mathbf{0})-Dr_\delta(\mathbf{0})\mathbf{x}\right|\leqslant\frac{1}{2}\sup\limits_{\mathbf{z}\in X}
\norm{H_{r_\delta}(\mathbf{z})}{\mathcal L(X,X^*)}\norm{\mathbf{x}}{X}^2
\leqslant\frac{\kappa}{2}\norm{\mathbf{x}}{X}^2.
\end{aligned}
$$
Finally, by Lemma \ref{lem:A-calculus}, $H_{r_\delta}(\mathbf{x})$ is symmetric.
By the convexity of $r_\delta$ and \eqref{eq:A-taylor},
$$
\pair{H_{r_\delta}(\mathbf{x})\mathbf{h}}{\mathbf{h}}
=\lim\limits_{t\to0}
\frac{r_\delta(\mathbf{x}+t\mathbf{h})+r_\delta(\mathbf{x}-t\mathbf{h})-2r_\delta(\mathbf{x})}{t^2}
\geqslant0.
$$
This proves \eqref{eq:rdelta-bounds}.
\end{proof}

Set
$$
\begin{aligned}
\mathcal Y&\triangleq\{u\in\mathcal A(X):u\text{ and }Du\text{ are bounded}\},\\
\norm{u}{\mathcal Y}&\triangleq
\sup\limits_{\mathbf{x}\in X}|u(\mathbf{x})|
+\sup\limits_{\mathbf{x}\in X}\norm{Du(\mathbf{x})}{X^*}
+\sup\limits_{\mathbf{x}\in X}\norm{H_u(\mathbf{x})}{\mathcal L(X,X^*)}.
\end{aligned}
$$

\begin{lemma}\label{lem:small-perturbation}
$(\mathcal Y,\norm{\cdot}{\mathcal Y})$ is a Banach space.
For every continuous function $V:X\to\mathbb R$ bounded below and every $\varepsilon,\beta>0$,
there exists $P\in\mathcal A(X)$ such that
\begin{eqnarray}\label{eq:small-perturbation}
\begin{gathered}
0\leqslant P\leqslant\varepsilon,\qquad
\sup\limits_{\mathbf{x}\in X}
\norm{H_P(\mathbf{x})}{\mathcal L(X,X^*)}\leqslant\beta,\qquad
\operatorname*{argmin}\limits_{\mathbf{x}\in X}
\bigl(V(\mathbf{x})+P(\mathbf{x})\bigr)\ne\varnothing.
\end{gathered}
\end{eqnarray}
\end{lemma}

\begin{proof}
Let $(u_n)_{n\in \mathbb{N}}$ be a Cauchy sequence in $\mathcal Y$.
The completeness of $\mathbb{R},X^{\ast},\mathcal L\left( X,X^{\ast} \right)$ yields bounded maps
$u:X\to\mathbb R$, $G:X\to X^*$, and $H:X\to\mathcal L(X,X^*)$ such that
$$
\begin{gathered}
\lim\limits_{n\to\infty}\sup\limits_{\mathbf{x}\in X}|u_n(\mathbf{x})-u(\mathbf{x})|=0,
\qquad
\lim\limits_{n\to\infty}\sup\limits_{\mathbf{x}\in X}\norm{Du_n(\mathbf{x})-G(\mathbf{x})}{X^*}=0,\\
\lim\limits_{n\to\infty}\sup\limits_{\mathbf{x}\in X}
\norm{H_{u_n}(\mathbf{x})-H(\mathbf{x})}{\mathcal L(X,X^*)}=0.
\end{gathered}
$$
The uniform convergence of $Du_n\to G$ implies that $G\in C(X,X^*)$, and, for $\mathbf{x},\mathbf{v}\in X$,
$$
u(\mathbf{x}+\mathbf{v})-u(\mathbf{x})
=\lim\limits_{n\to\infty}\int_0^1Du_n(\mathbf{x}+s\mathbf{v})\mathbf{v}\,\mathrm ds
=\int_0^1G(\mathbf{x}+s\mathbf{v})\mathbf{v}\,\mathrm ds.
$$
Hence
$$
|u(\mathbf{x}+\mathbf{v})-u(\mathbf{x})-G(\mathbf{x})\mathbf{v}|
\leqslant\norm{\mathbf{v}}{X}\sup\limits_{0\leqslant s\leqslant1}
\norm{G(\mathbf{x}+s\mathbf{v})-G(\mathbf{x})}{X^*}=o(\norm{\mathbf{v}}{X}).
$$
Thus $u\in C^1(X)$ and $Du=G$.
For every fixed $\mathbf{h}\in X$,
$$
\sup\limits_{\mathbf{x}\in X}
\norm{H_{u_n}(\mathbf{x})\mathbf{h}-H(\mathbf{x})\mathbf{h}}{X^*}
\leqslant\norm{\mathbf{h}}{X}\sup\limits_{\mathbf{x}\in X}
\norm{H_{u_n}(\mathbf{x})-H(\mathbf{x})}{\mathcal L(X,X^*)}\longrightarrow0.
$$
Thus $H(\cdot)\mathbf{h}\in C(X,X^*)$.
By \eqref{eq:gradient-integral} and the uniform convergence above, for $\mathbf{x},\mathbf{v}\in X$,
$$
\begin{aligned}
Du(\mathbf{x}+\mathbf{v})-Du(\mathbf{x})
&=\lim\limits_{n\to\infty}\bigl(Du_n(\mathbf{x}+\mathbf{v})-Du_n(\mathbf{x})\bigr)\\
&=\lim\limits_{n\to\infty}\int_0^1H_{u_n}(\mathbf{x}+s\mathbf{v})\mathbf{v}\,\mathrm ds
=\int_0^1H(\mathbf{x}+s\mathbf{v})\mathbf{v}\,\mathrm ds.
\end{aligned}
$$
Thus, for $t\ne0$,
$$
\frac{Du(\mathbf{x}+t\mathbf{h})-Du(\mathbf{x})}{t}-H(\mathbf{x})\mathbf{h}
=\int_0^1\bigl(H(\mathbf{x}+st\mathbf{h})-H(\mathbf{x})\bigr)\mathbf{h}\,\mathrm ds,
$$
and
$$
\norm{\frac{Du(\mathbf{x}+t\mathbf{h})-Du(\mathbf{x})}{t}-H(\mathbf{x})\mathbf{h}}{X^*}
\leqslant\sup\limits_{0\leqslant s\leqslant1}
\norm{\bigl(H(\mathbf{x}+st\mathbf{h})-H(\mathbf{x})\bigr)\mathbf{h}}{X^*}\longrightarrow0.
$$
Hence $u\in\mathcal Y$, $H_u=H$, and
$$
\begin{aligned}
\norm{u_n-u}{\mathcal Y}
&=\sup\limits_{\mathbf{x}\in X}|u_n(\mathbf{x})-u(\mathbf{x})|
+\sup\limits_{\mathbf{x}\in X}\norm{Du_n(\mathbf{x})-G(\mathbf{x})}{X^*}\\
&\quad+\sup\limits_{\mathbf{x}\in X}
\norm{H_{u_n}(\mathbf{x})-H(\mathbf{x})}{\mathcal L(X,X^*)}\longrightarrow0.
\end{aligned}
$$
Thus $\mathcal Y$ is complete.

We now verify the hypotheses of the variational principle to be used. For every $u\in\mathcal Y$,
$$
\begin{aligned}
|u(\mathbf{x})-u(\mathbf{y})|
&=\left|\int_0^1Du\bigl(\mathbf{y}+s(\mathbf{x}-\mathbf{y})\bigr)
(\mathbf{x}-\mathbf{y})\,\mathrm ds\right|\leqslant\sup\limits_{\mathbf{z}\in X}\norm{Du(\mathbf{z})}{X^*}
\norm{\mathbf{x}-\mathbf{y}}{X}.
\end{aligned}
$$
Thus $\norm{u}{\infty}+\Lip(u)\leqslant\norm{u}{\mathcal Y}$. For every $\mathbf{z}\in X$ and $a\in\mathbb R$,
$$
\begin{gathered}
D\bigl(u(\cdot+\mathbf{z})\bigr)(\mathbf{x})=Du(\mathbf{x}+\mathbf{z}),
\qquad H_{u(\cdot+\mathbf{z})}(\mathbf{x})=H_u(\mathbf{x}+\mathbf{z}),\\
D\bigl(u(a\cdot)\bigr)(\mathbf{x})=aDu(a\mathbf{x}),
\qquad H_{u(a\cdot)}(\mathbf{x})=a^2H_u(a\mathbf{x}).
\end{gathered}
$$
Thus $u(\cdot+\mathbf{z})$ and $u(a\cdot)$ both belong to $\mathcal Y$, and
$$
\norm{u(\cdot+\mathbf{z})}{\mathcal Y}=\norm{u}{\mathcal Y},
\qquad\norm{u(a\cdot)}{\mathcal Y}
\leqslant\max\{1,|a|,a^2\}\norm{u}{\mathcal Y}.
$$

Choose $\chi\in C_c^\infty(\mathbb R)$ and $R>0$ such that $\chi(0)=1,\ \supp\chi\subset[-R,R]$, and set $b\triangleq\chi\circ r_1$.
Recall the function $r_1$ from Lemma \ref{lem:regularized-square} and its bounds \eqref{eq:rdelta-bounds}:
$$
\norm{\mathbf{x}}{X}>\sqrt{R+1}
\quad\Longrightarrow\quad r_1(\mathbf{x})\geqslant\norm{\mathbf{x}}{X}^2-1>R
\quad\Longrightarrow\quad b(\mathbf{x})=0.
$$
Thus $b(\mathbf{0})=1,\quad\supp b\subset\overline B_X(\mathbf{0},\sqrt{R+1})$. For every $\mathbf{x}\in X$,
\begin{eqnarray}\label{bbkemiao}
	\begin{aligned}
		Db(\mathbf{x})=\chi'(r_1(\mathbf{x}))Dr_1(\mathbf{x}),\qquad
		H_b(\mathbf{x})=\chi''(r_1(\mathbf{x}))Dr_1(\mathbf{x})\otimes Dr_1(\mathbf{x})
		+\chi'(r_1(\mathbf{x}))H_{r_1}(\mathbf{x}).
	\end{aligned}
\end{eqnarray}
By \eqref{eq:A-estimates} and $Dr_1(\mathbf{0})=\mathbf{0}$, we have $\norm{Dr_1(\mathbf{x})}{X^*}\leqslant\kappa\norm{\mathbf{x}}{X}$. When $\norm{\mathbf{x}}{X}>\sqrt{R+1}$,
$$\chi'(r_1(\mathbf{x}))=\chi''(r_1(\mathbf{x}))=0.$$
Hence
$$
\begin{gathered}
\sup\limits_{\mathbf{x}\in X}|b(\mathbf{x})|\leqslant\norm{\chi}{\infty},
\qquad\sup\limits_{\mathbf{x}\in X}\norm{Db(\mathbf{x})}{X^*}
\leqslant\kappa\sqrt{R+1}\norm{\chi'}{\infty},\\
\sup\limits_{\mathbf{x}\in X}\norm{H_b(\mathbf{x})}{\mathcal L(X,X^*)}
\leqslant\kappa^2(R+1)\norm{\chi''}{\infty}+\kappa\norm{\chi'}{\infty}.
\end{gathered}
$$
The formula for $H_b$ in \eqref{bbkemiao}
also shows that $H_b(\cdot)\mathbf{h}$ is norm-continuous
for each fixed $\mathbf{h}$.
Thus $b\in\mathcal Y$ is a nonzero function with bounded support.

By the variational principle in \cite[Theorem II.1, pp.~198--199]{DGZ1993}
(see also \cite[Theorem 2.5.4, pp.~33--34]{BZ2005}),
we obtain the following perturbation:
there exists $g\in\mathcal Y$ such that
$$
\norm{g}{\mathcal Y}<\min\left\{\frac{\varepsilon}{2},\beta\right\},
\qquad
\operatorname*{argmin}\limits_{\mathbf{x}\in X}
\bigl(V(\mathbf{x})+g(\mathbf{x})\bigr)\ne\varnothing.
$$
Set $P\triangleq g+\frac{\varepsilon}{2}$. Then
$$
\begin{gathered}
0<\frac{\varepsilon}{2}-\norm{g}{\infty}
\leqslant P(\mathbf{x})
\leqslant\frac{\varepsilon}{2}+\norm{g}{\infty}<\varepsilon,\\
\sup\limits_{\mathbf{x}\in X}\norm{H_P(\mathbf{x})}{\mathcal L(X,X^*)}
=\sup\limits_{\mathbf{x}\in X}\norm{H_g(\mathbf{x})}{\mathcal L(X,X^*)}
\leqslant\norm{g}{\mathcal Y}<\beta,\\
\operatorname*{argmin}\limits_X(V+P)
=\operatorname*{argmin}\limits_X(V+g)\ne\varnothing.
\end{gathered}
$$
This proves \eqref{eq:small-perturbation}.
\end{proof}

Define
\begin{eqnarray}\label{eq:E-definition}
\begin{gathered}
\mathcal E\triangleq\{Q\in\mathcal A(X):Q(\mathbf{0})=0,
\ DQ(\mathbf{0})=\mathbf{0}\},\qquad
\norm{Q}{\mathcal E}\triangleq
\sup\limits_{\mathbf{z}\in X}\norm{H_Q(\mathbf{z})}{\mathcal L(X,X^*)}.
\end{gathered}
\end{eqnarray}
We denote by $\mathcal E_+$ the cone of convex functions in $\mathcal E$.
For $u\in\mathcal A(X)$, define
$$
\mathcal N u(\mathbf{z})\triangleq
u(\mathbf{z})-u(\mathbf{0})-Du(\mathbf{0})\mathbf{z}.
$$

\begin{lemma}\label{lem:E-complete}
The following assertions hold.
\begin{enumerate}
\item $(\mathcal E,\norm{\cdot}{\mathcal E})$ is a Banach space.
\item $\mathcal E_+$ is a closed convex cone in $\mathcal E$;
that is, $\mathcal E_+$ is a nonempty closed subset of $\mathcal E$,
and, for every $Q,R\in\mathcal E_+$ and every
$a,b\geqslant 0$, we have $aQ+bR\in\mathcal E_+$.
\item For every $Q\in\mathcal E$ and $\mathbf{z}\in X$,
\begin{eqnarray}\label{eq:E-estimates}
|Q(\mathbf{z})|\leqslant\frac{1}{2}\norm{Q}{\mathcal E}\norm{\mathbf{z}}{X}^2,
\qquad
\norm{DQ(\mathbf{z})}{X^*}\leqslant\norm{Q}{\mathcal E}\norm{\mathbf{z}}{X}.
\end{eqnarray}
\item For every $u\in\mathcal A(X)$, we have $\mathcal N u\in\mathcal E$
and $H_{\mathcal N u}=H_u$.
\end{enumerate}
\end{lemma}

\begin{proof}
For $Q\in \mathcal E$,
the identities $Q(\mathbf{0})=0$ and $DQ(\mathbf{0})=\mathbf{0}$, together with Lemma \ref{lem:A-calculus} and its estimates \eqref{eq:A-estimates}, give
$$
\begin{aligned}
|Q(\mathbf{z})|
&=|Q(\mathbf{z})-Q(\mathbf{0})-DQ(\mathbf{0})\mathbf{z}|
\leqslant\frac{1}{2}\norm{Q}{\mathcal E}\norm{\mathbf{z}}{X}^2,\\
\norm{DQ(\mathbf{z})}{X^*}
&=\norm{DQ(\mathbf{z})-DQ(\mathbf{0})}{X^*}
\leqslant\norm{Q}{\mathcal E}\norm{\mathbf{z}}{X}.
\end{aligned}
$$
This proves \eqref{eq:E-estimates}. Moreover, $\norm{Q}{\mathcal E}=0\Longrightarrow Q\equiv0$. Together with $H_{aQ+bR}=aH_Q+bH_R$, this shows that $\norm{\cdot}{\mathcal E}$ is a norm.

Let $(Q_n)_{n\in \mathbb{N}}$ be a Cauchy sequence in $\mathcal E$. For every $R>0$, \eqref{eq:E-estimates} gives
$$
\begin{aligned}
\sup\limits_{\norm{\mathbf{z}}{X}\leqslant R}
|Q_n(\mathbf{z})-Q_m(\mathbf{z})|
&\leqslant\frac{R^2}{2}\norm{Q_n-Q_m}{\mathcal E},\\
\sup\limits_{\norm{\mathbf{z}}{X}\leqslant R}
\norm{DQ_n(\mathbf{z})-DQ_m(\mathbf{z})}{X^*}
&\leqslant R\norm{Q_n-Q_m}{\mathcal E},\\
\sup\limits_{\mathbf{z}\in X}
\norm{H_{Q_n}(\mathbf{z})-H_{Q_m}(\mathbf{z})}{\mathcal L(X,X^*)}
&=\norm{Q_n-Q_m}{\mathcal E}.
\end{aligned}
$$
Thus there exist maps $Q:X\to\mathbb R$, $G:X\to X^*$, and
$H:X\to\mathcal L(X,X^*)$ such that $Q_n\to Q$ and $DQ_n\to G$
uniformly on every bounded set, and $H_{Q_n}\to H$ uniformly in operator norm on the whole space.
This locally uniform convergence implies that $G\in C(X,X^*)$ and
$$
Q(\mathbf{x}+\mathbf{v})-Q(\mathbf{x})
=\lim\limits_{n\to\infty}\int_0^1DQ_n(\mathbf{x}+s\mathbf{v})\mathbf{v}\,\mathrm ds
=\int_0^1G(\mathbf{x}+s\mathbf{v})\mathbf{v}\,\mathrm ds.
$$
Hence
$$
|Q(\mathbf{x}+\mathbf{v})-Q(\mathbf{x})-G(\mathbf{x})\mathbf{v}|
\leqslant\norm{\mathbf{v}}{X}\sup\limits_{0\leqslant s\leqslant1}
\norm{G(\mathbf{x}+s\mathbf{v})-G(\mathbf{x})}{X^*}=o(\norm{\mathbf{v}}{X}),
$$
so $Q\in C^1(X),\ DQ=G,\ Q(\mathbf{0})=0,\ DQ(\mathbf{0})=\mathbf{0}$. For every fixed $\mathbf{h}\in X$, $H(\cdot)\mathbf{h}$ is
the uniform limit of $H_{Q_n}(\cdot)\mathbf{h}$ and is therefore norm-continuous.
By \eqref{eq:gradient-integral},
$$
\begin{aligned}
DQ(\mathbf{x}+\mathbf{v})-DQ(\mathbf{x})
&=\lim\limits_{n\to\infty}\int_0^1H_{Q_n}(\mathbf{x}+s\mathbf{v})\mathbf{v}\,\mathrm ds=\int_0^1H(\mathbf{x}+s\mathbf{v})\mathbf{v}\,\mathrm ds.
\end{aligned}
$$
Therefore,
$$
\begin{aligned}
&\norm{\frac{DQ(\mathbf{x}+t\mathbf{h})-DQ(\mathbf{x})}{t}
-H(\mathbf{x})\mathbf{h}}{X^*}\\
&\quad=\norm{\int_0^1
\bigl(H(\mathbf{x}+st\mathbf{h})-H(\mathbf{x})\bigr)\mathbf{h}\,\mathrm ds}{X^*}\\
&\quad\leqslant\sup\limits_{0\leqslant s\leqslant1}
\norm{\bigl(H(\mathbf{x}+st\mathbf{h})-H(\mathbf{x})\bigr)\mathbf{h}}{X^*}
\longrightarrow0.
\end{aligned}
$$
Hence $Q\in\mathcal E$, $H_Q=H$, and
$$
\norm{Q_n-Q}{\mathcal E}
=\sup\limits_{\mathbf{z}\in X}
\norm{H_{Q_n}(\mathbf{z})-H(\mathbf{z})}{\mathcal L(X,X^*)}
\longrightarrow0.
$$
This proves the completeness of $\mathcal E$.

If $Q_n\in\mathcal E_+$ and $Q_n\to Q$ in $\mathcal E$,
then, for $0\leqslant\lambda\leqslant1$ and $\mathbf{x},\mathbf{y}\in X$,
$$
\begin{aligned}
Q\bigl((1-\lambda)\mathbf{x}+\lambda\mathbf{y}\bigr)
&=\lim\limits_{n\to\infty}Q_n\bigl((1-\lambda)\mathbf{x}+\lambda\mathbf{y}\bigr)\\
&\leqslant\lim\limits_{n\to\infty}
\bigl((1-\lambda)Q_n(\mathbf{x})+\lambda Q_n(\mathbf{y})\bigr)
=(1-\lambda)Q(\mathbf{x})+\lambda Q(\mathbf{y}).
\end{aligned}
$$
Hence $Q\in\mathcal E_+$. Moreover, $$Q,R\in\mathcal E_+,\ a,b\geqslant0\Longrightarrow aQ+bR\in\mathcal E_+,$$so $\mathcal E_+$ is a closed convex cone.

Finally, recalling that $\mathcal N u=u-u(\mathbf{0})-Du(\mathbf{0})(\cdot)$, we obtain
$$
\begin{gathered}
\mathcal N u(\mathbf{0})=0,\qquad D(\mathcal N u)(\mathbf{0})=\mathbf{0},\\
D(\mathcal N u)(\mathbf{z})=Du(\mathbf{z})-Du(\mathbf{0}),
\qquad H_{\mathcal N u}(\mathbf{z})=H_u(\mathbf{z}).
\end{gathered}
$$
Hence $\mathcal N u\in\mathcal E$.
\end{proof}

\begin{lemma}\label{lem:localization}
Let $U\subset X$ be a nonempty open convex set.
Suppose that every function satisfying $F(\mathbf{0})=0$ and $\Lip(F)\leqslant\frac{1}{4\kappa}$,
 where $F:X\to\mathbb R$ is Lipschitz and convex,
has a point of second-order Gâteaux differentiability in $B_X(\mathbf{0},3)$.
Then the points of second-order Gâteaux differentiability of every continuous convex function $f:U\to\mathbb R$ are dense in $U$.
The assertion remains valid if Gâteaux is replaced by Fréchet in both occurrences.
\end{lemma}

\begin{proof}
Recall the constant $\kappa$ fixed in \eqref{eq:q-lipschitz}.
Fix $\mathbf{a}\in U$ and $\varepsilon>0$.
By \cite[Chapter I, Corollary 2.4, p.~12]{ET1999}, $f$ is locally Lipschitz.
Thus we may choose $r,L>0$ such that
$$
4r<\varepsilon,\qquad
W\triangleq B_X(\mathbf{a},4r)\subset U,
\qquad\Lip(f|_W)\leqslant L.
$$
The convex Lipschitz extension theorem in \cite[Theorem 1, p.~237]{CM1978}
(see also \cite[Theorem 2.1, p.~1626]{NK2021})
shows that the function
defined by
$$
\widetilde f(\mathbf{z})\triangleq
\inf\limits_{\mathbf{y}\in W}
\bigl\{f(\mathbf{y})+L\norm{\mathbf{z}-\mathbf{y}}{X}\bigr\},
\qquad\mathbf{z}\in X,
$$
is Lipschitz and convex, with $\Lip(\widetilde f)\leqslant L,\quad\widetilde f|_W=f|_W$. Set
$$
F(\mathbf{z})\triangleq
\frac{\widetilde f(\mathbf{a}+r\mathbf{z})-\widetilde f(\mathbf{a})}
{4\kappa Lr}.
$$
Then $F$ is convex, and, for every $\mathbf{z},\mathbf{w}\in X$,
$$
\begin{aligned}
|F(\mathbf{z})-F(\mathbf{w})|
&=\frac{\bigl|\widetilde f(\mathbf{a}+r\mathbf{z})-\widetilde f(\mathbf{a}+r\mathbf{w})\bigr|}{4\kappa Lr}\leqslant\frac{L\norm{r(\mathbf{z}-\mathbf{w})}{X}}{4\kappa Lr}
=\frac{1}{4\kappa}\norm{\mathbf{z}-\mathbf{w}}{X}.
\end{aligned}
$$
Thus
\begin{eqnarray}\label{eq:F-normalization}
F(\mathbf{0})=0,\qquad\Lip(F)\leqslant\frac{1}{4\kappa}.
\end{eqnarray}

By assumption, there exist $\mathbf{x}\in B_X(\mathbf{0},3)$,
$\mathbf{p}\in X^*$, and a bounded symmetric nonnegative operator
$A\in\mathcal L(X,X^*)$ such that
$$
F(\mathbf{x}+t\mathbf{h})
=F(\mathbf{x})+t\mathbf{p}(\mathbf{h})
+\frac{t^2}{2}\pair{A\mathbf{h}}{\mathbf{h}}+o_{\mathbf{h}}(t^2).
$$
Set $\mathbf{y}\triangleq\mathbf{a}+r\mathbf{x}$. Then $\norm{\mathbf{y}-\mathbf{a}}{X}=r\norm{\mathbf{x}}{X}<3r<\varepsilon,\quad\mathbf{y}\in W$. For each fixed $\mathbf{h}$ and all sufficiently small $|t|$, we have $\mathbf{y}+t\mathbf{h}\in W$.
Therefore,
$$
\begin{aligned}
f(\mathbf{y}+t\mathbf{h})-f(\mathbf{y})
&=4\kappa Lr\left[F\left(\mathbf{x}+\frac{t}{r}\mathbf{h}\right)-F(\mathbf{x})\right]\\
&=4\kappa Lr\left[\frac{t}{r}\mathbf{p}(\mathbf{h})
+\frac{t^2}{2r^2}\pair{A\mathbf{h}}{\mathbf{h}}
+o_{\mathbf{h}}\left(\frac{t^2}{r^2}\right)\right]\\
&=t(4\kappa L\mathbf{p})(\mathbf{h})
+\frac{t^2}{2}\pair{\frac{4\kappa L}{r}A\mathbf{h}}{\mathbf{h}}+o_{\mathbf{h}}(t^2).
\end{aligned}
$$
Thus $\mathbf{y}\in B_X(\mathbf{a},\varepsilon)$ is a point of second-order Gâteaux differentiability of $f$.
Since $\mathbf{a}$ and $\varepsilon$ are arbitrary, the points of second-order Gâteaux differentiability of $f$ are dense in $U$.

For the Fréchet case, we similarly use the corresponding expansion of $F$:$$
F(\mathbf{x}+\mathbf{h})
=F(\mathbf{x})+\mathbf{p}(\mathbf{h})
+\frac{1}{2}\pair{A\mathbf{h}}{\mathbf{h}}
+o(\norm{\mathbf{h}}{X}^2),
\qquad \mathbf{h}\to\mathbf{0}.
$$For all sufficiently small $\mathbf{h}$,
$$
\begin{aligned}
f(\mathbf{y}+\mathbf{h})-f(\mathbf{y})
&=4\kappa Lr
\left[F\left(\mathbf{x}+\frac{\mathbf{h}}{r}\right)-F(\mathbf{x})\right]\\
&=4\kappa Lr\left[
\frac{1}{r}\mathbf{p}(\mathbf{h})
+\frac{1}{2r^2}\pair{A\mathbf{h}}{\mathbf{h}}
+o\left(\frac{\norm{\mathbf{h}}{X}^2}{r^2}\right)\right]\\
&=(4\kappa L\mathbf{p})(\mathbf{h})
+\frac{1}{2}\pair{\frac{4\kappa L}{r}A\mathbf{h}}{\mathbf{h}}
+o(\norm{\mathbf{h}}{X}^2).
\end{aligned}
$$
This again yields the density of the points of second-order Fréchet differentiability.
\end{proof}

For $L\in\mathbb R$, define
\begin{eqnarray}
	\psi_L(r)\triangleq
	\begin{cases}
		e^{-L}\left(\frac{3}{2}(r-L)-\frac{1}{4}e^{2(r-L)}-\frac{3}{4}\right),
		&r\leqslant L,\\
		-e^{-r},&r\geqslant L.
	\end{cases}
	\label{def:psi}
\end{eqnarray}

\begin{lemma}\label{lem:psi-estimates}
We have $\psi_L\in C^2(\mathbb R)$, and, for every $r\in\mathbb R$,
\begin{eqnarray}\label{eq:psi-bounds}
\begin{gathered}
-e^{-r}\leqslant\psi_L(r)\leqslant0,\\
0\leqslant\psi_L'(r)
\leqslant\min\left\{\frac{3}{2}e^{-L},e^{-r}\right\},
\qquad-e^{-r}\leqslant\psi_L''(r)\leqslant0.
\end{gathered}
\end{eqnarray}
Let $\sigma\in\mathcal A(X)$ be nonnegative and convex, and suppose that
$$
\sup\limits_{\mathbf{z}\in X}
\norm{H_\sigma(\mathbf{z})}{\mathcal L(X,X^*)}\leqslant M,
\qquad M>0.
$$
Then $\psi_L\circ\sigma\in\mathcal A(X)$,
$\frac{3}{2}e^{-L}\sigma-\psi_L\circ\sigma$ is convex, and
\begin{eqnarray}\label{eq:psi-hessian}
\sup\limits_{\mathbf{z}\in X}
\norm{H_{\psi_L\circ\sigma}(\mathbf{z})}{\mathcal L(X,X^*)}
\leqslant M\left(\frac{3}{2}e^{-L}+\frac{2}{e}\right).
\end{eqnarray}
\end{lemma}

\begin{proof}
For $r<L$,
$$
\psi_L'(r)=e^{-L}\left(\frac{3}{2}-\frac{1}{2}e^{2(r-L)}\right),
\qquad\psi_L''(r)=-e^{-L}e^{2(r-L)}=-e^{2r-3L}.
$$
For $r>L$,
$$
\psi_L(r)=-e^{-r},\qquad
\psi_L'(r)=e^{-r},\qquad\psi_L''(r)=-e^{-r}.
$$
At $r=L$, the two expressions have the same value, first derivative, and second derivative, namely,
$-e^{-L}$, $e^{-L}$, and $-e^{-L}$, respectively. Hence $\psi_L\in C^2(\mathbb R)$.

For $r\leqslant L$, we have $0<e^{r-L}\leqslant1$, and hence
$$
0\leqslant\psi_L'(r)
=\frac{1}{2}e^{-L}\bigl(3-e^{2(r-L)}\bigr)
\leqslant\frac{3}{2}e^{-L}.
$$
Moreover,
$$
2e^r\bigl(e^{-r}-\psi_L'(r)\bigr)
=2-3e^{r-L}+e^{3(r-L)}
=(1-e^{r-L})^2(2+e^{r-L})\geqslant0.
$$
Thus $\psi_L'(r)\leqslant e^{-r}$. Consequently,
$$
\begin{aligned}
\psi_L(r)
&=\psi_L(L)-\int_r^L\psi_L'(s)\,\mathrm ds
\geqslant-e^{-L}-\int_r^Le^{-s}\,\mathrm ds\\
&=-e^{-L}-(e^{-r}-e^{-L})=-e^{-r}.
\end{aligned}
$$
We also have
$$
\psi_L(r)\leqslant\psi_L(L)=-e^{-L}<0,
\qquad
-e^{-r}\leqslant-e^{-r}e^{3(r-L)}=\psi_L''(r)\leqslant0.
$$
For $r\geqslant L$, we have $\psi_L'(r)=e^{-r}\leqslant e^{-L}\leqslant\frac{3}{2}e^{-L}$, and the remaining estimates follow directly from $\psi_L(r)=-e^{-r}$.
This proves \eqref{eq:psi-bounds}.

Recall Lemma \ref{lem:A-calculus} and its estimates \eqref{eq:A-estimates}.
Since $\sigma\geqslant0$ and $H_\sigma$ has the uniform bound $M$,
$$
0\leqslant\sigma(\mathbf{z}+\mathbf{w})
\leqslant\sigma(\mathbf{z})+D\sigma(\mathbf{z})\mathbf{w}
+\frac{M}{2}\norm{\mathbf{w}}{X}^2.
$$
Fix $\norm{\mathbf{v}}{X}=1$ and take
$\mathbf{w}=-\frac{D\sigma(\mathbf{z})\mathbf{v}}{M}\mathbf{v}$. Then
$$
\begin{aligned}
0\leqslant\sigma(\mathbf{z}+\mathbf{w})
&\leqslant\sigma(\mathbf{z})-\frac{(D\sigma(\mathbf{z})\mathbf{v})^2}{M}
+\frac{M}{2}\frac{(D\sigma(\mathbf{z})\mathbf{v})^2}{M^2}=\sigma(\mathbf{z})-\frac{(D\sigma(\mathbf{z})\mathbf{v})^2}{2M}.
\end{aligned}
$$
Thus
\begin{eqnarray}\label{eq:sigma-gradient}
\norm{D\sigma(\mathbf{z})}{X^*}^2
=\sup\limits_{\norm{\mathbf{v}}{X}=1}|D\sigma(\mathbf{z})\mathbf{v}|^2
\leqslant2M\sigma(\mathbf{z}).
\end{eqnarray}

A direct calculation gives
$$
\begin{aligned}
D(\psi_L\circ\sigma)=\psi_L'(\sigma)D\sigma,\qquad
H_{\psi_L\circ\sigma}
=\psi_L''(\sigma)D\sigma\otimes D\sigma+\psi_L'(\sigma)H_\sigma.
\end{aligned}
$$
For each fixed $\mathbf{h}$, the operator above, applied to $\mathbf{h}$, depends continuously on $\mathbf{z}$.
By \eqref{eq:psi-bounds} and \eqref{eq:sigma-gradient},
$$
\begin{aligned}
\norm{H_{\psi_L\circ\sigma}(\mathbf{z})}{\mathcal L(X,X^*)}
&\leqslant|\psi_L''(\sigma(\mathbf{z}))|\norm{D\sigma(\mathbf{z})}{X^*}^2
+|\psi_L'(\sigma(\mathbf{z}))|\norm{H_\sigma(\mathbf{z})}{\mathcal L(X,X^*)}\\
&\leqslant2M\sigma(\mathbf{z})e^{-\sigma(\mathbf{z})}+\frac{3M}{2}e^{-L}\\
&\leqslant\frac{2M}{e}+\frac{3M}{2}e^{-L}
=M\left(\frac{3}{2}e^{-L}+\frac{2}{e}\right).
\end{aligned}
$$
Here we have used $\sigma\geqslant0$ and
$\sup\limits_{r\geqslant0}re^{-r}=e^{-1}$.
Thus $\psi_L\circ\sigma\in\mathcal A(X)$, and \eqref{eq:psi-hessian} holds.

Since $\sigma$ is convex, $H_\sigma(\mathbf{z})\geqslant0$. Moreover, by \eqref{eq:psi-bounds}, for every $\mathbf{h}\in X$,
$$
\begin{aligned}
	&\pair{H_{\frac{3}{2}e^{-L}\sigma-\psi_L\circ\sigma}(\mathbf{z})
		\mathbf{h}}{\mathbf{h}}\\
	&\quad=\left(\frac{3}{2}e^{-L}-\psi_L'(\sigma(\mathbf{z}))\right)
	\pair{H_\sigma(\mathbf{z})\mathbf{h}}{\mathbf{h}}
	-\psi_L''(\sigma(\mathbf{z}))
	\bigl(D\sigma(\mathbf{z})\mathbf{h}\bigr)^2
	\geqslant 0.
\end{aligned}
$$
Together with Lemma \ref{lem:A-calculus}, this shows that
$\frac{3}{2}e^{-L}\sigma-\psi_L\circ\sigma$ is convex.
\end{proof}

\section{Proofs of the second-order differentiability theorems}\label{sec:proofs}

\subsection{Proof of Theorem \ref{thm:main-G}}\label{subsec:gateaux}

\begin{proposition}\label{prop:necessary}
Let $X$ be a real Banach space. Suppose that, for every nonempty open convex set $U\subset X$
and every continuous convex function $f:U\to\mathbb R$, there is a dense set $D\subset U$ such that, for each $\mathbf{x}\in D$,
there exist $\mathbf{p}\in X^*$ and $C,r>0$ satisfying $B_X(\mathbf{x},r)\subset U$ and, for every $\mathbf{h}\in B_X(\mathbf{0},r)$,
$$
0\leqslant f(\mathbf{x}+\mathbf{h})-f(\mathbf{x})-\mathbf{p}(\mathbf{h})\leqslant C\norm{\mathbf{h}}{X}^2.
$$
Then $X$ admits an equivalent norm $N_X$ such that
$$
N_X^2\in C^1(X),\qquad \Lip\bigl(D(N_X^2)\bigr)<\infty.
$$
\end{proposition}

\begin{proof}
\step{1}
We first prove that there is a constant $K>0$ such that, for every $1$-Lipschitz convex function
$f:X\to\mathbb R$, there exists $\mathbf{x}\in B_X(\mathbf{0},1)$ for which, for every $\mathbf{h}\in X$,
\begin{eqnarray}\label{eq:uniform-central-bound}
0\leqslant
\frac{f(\mathbf{x}+\mathbf{h})+f(\mathbf{x}-\mathbf{h})}{2}-f(\mathbf{x})
\leqslant K\norm{\mathbf{h}}{X}^2.
\end{eqnarray}
Fix such a function $f$. By assumption, there exist $\mathbf{x}\in B_X(\mathbf{0},1)$,
$\mathbf{p}\in X^*$ and $C,r>0$ such that, for every $\mathbf{h}\in X$ with $\norm{\mathbf{h}}{X}<r$,
$$
0\leqslant f(\mathbf{x}\pm\mathbf{h})-f(\mathbf{x})\mp\mathbf{p}(\mathbf{h})
\leqslant C\norm{\mathbf{h}}{X}^2.
$$
Adding the two inequalities and dividing by $2$, we obtain, for every $\mathbf{h}\in X$ with $\norm{\mathbf{h}}{X}<r$,
$$
0\leqslant
\frac{f(\mathbf{x}+\mathbf{h})+f(\mathbf{x}-\mathbf{h})}{2}-f(\mathbf{x})
\leqslant C\norm{\mathbf{h}}{X}^2.
$$
If $\norm{\mathbf{h}}{X}\geqslant r$, then
$$
\begin{aligned}
0&\leqslant\frac{f(\mathbf{x}+\mathbf{h})+f(\mathbf{x}-\mathbf{h})}{2}-f(\mathbf{x})\\
&\leqslant\frac{|f(\mathbf{x}+\mathbf{h})-f(\mathbf{x})|
                  +|f(\mathbf{x}-\mathbf{h})-f(\mathbf{x})|}{2}
\leqslant\norm{\mathbf{h}}{X}\leqslant\frac{1}{r}\norm{\mathbf{h}}{X}^2.
\end{aligned}
$$
Thus, for each $f$, there exists $\mathbf{x}\in B_X(\mathbf{0},1)$ such that
$$
0\leqslant
\frac{f(\mathbf{x}+\mathbf{h})+f(\mathbf{x}-\mathbf{h})}{2}
-f(\mathbf{x})
\leqslant\max\left\{C,\frac{1}{r}\right\}\norm{\mathbf{h}}{X}^{2}
$$
for every $\mathbf{h}\in X$.

If no constant $K$ independent of $f$ exists, then, for each $n\in\mathbb N$, there is a
$1$-Lipschitz convex function $f_n:X\to\mathbb R$ such that $f_n(\mathbf{0})=0$ and, for every $\mathbf{x}\in B_X(\mathbf{0},1)$, there exists $\mathbf{h}\in X\setminus\{\mathbf{0}\}$ satisfying
\begin{eqnarray}\label{eq:contradict-uniform}
\frac{f_n(\mathbf{x}+\mathbf{h})+f_n(\mathbf{x}-\mathbf{h})}{2}-f_n(\mathbf{x})
>4^n\norm{\mathbf{h}}{X}^2.
\end{eqnarray}
Set
$
F(\mathbf{z})\triangleq\sum\limits_{n=1}^{\infty}2^{-n}f_n(\mathbf{z}).
$
For every $R>0$ and $m\in\mathbb N$, we have
$$
\begin{aligned}
|f_n(\mathbf{z})|&=|f_n(\mathbf{z})-f_n(\mathbf{0})|
\leqslant\norm{\mathbf{z}}{X},\\
\sup\limits_{\norm{\mathbf{z}}{X}\leqslant R}
\sum\limits_{n=m+1}^{\infty}2^{-n}|f_n(\mathbf{z})|
&\leqslant R\sum\limits_{n=m+1}^{\infty}2^{-n}
=R2^{-m}\longrightarrow0.
\end{aligned}
$$
Since each term in the series is convex and Lipschitz, for every $\mathbf{y},\mathbf{z}\in X$ and $t\in[0,1]$, we have
$$
\begin{aligned}
F((1-t)\mathbf{y}+t\mathbf{z})
&\leqslant(1-t)F(\mathbf{y})+tF(\mathbf{z}),\\
|F(\mathbf{y})-F(\mathbf{z})|
&\leqslant\sum\limits_{n=1}^{\infty}2^{-n}|f_n(\mathbf{y})-f_n(\mathbf{z})|
\leqslant\norm{\mathbf{y}-\mathbf{z}}{X}.
\end{aligned}
$$
Applying the preceding conclusion to $F$, we obtain $\mathbf{x}\in B_X(\mathbf{0},1)$ and $A>0$ such that, for every $\mathbf{h}\in X$,
$$
0\leqslant
\frac{F(\mathbf{x}+\mathbf{h})+F(\mathbf{x}-\mathbf{h})}{2}-F(\mathbf{x})
\leqslant A\norm{\mathbf{h}}{X}^2.
$$
It follows that
$$
\begin{aligned}
&2^{-n}\left(\frac{f_n(\mathbf{x}+\mathbf{h})+f_n(\mathbf{x}-\mathbf{h})}{2}-f_n(\mathbf{x})\right)\leqslant\sum\limits_{j=1}^{\infty}2^{-j}
\left(\frac{f_j(\mathbf{x}+\mathbf{h})+f_j(\mathbf{x}-\mathbf{h})}{2}-f_j(\mathbf{x})\right)\\
&\quad=\frac{F(\mathbf{x}+\mathbf{h})+F(\mathbf{x}-\mathbf{h})}{2}-F(\mathbf{x})
\leqslant A\norm{\mathbf{h}}{X}^2.
\end{aligned}
$$
Choose $n$ such that $2^n>A$. Then, for every $\mathbf{h}\in X\setminus\{\mathbf{0}\}$,
$$
\frac{f_n(\mathbf{x}+\mathbf{h})+f_n(\mathbf{x}-\mathbf{h})}{2}-f_n(\mathbf{x})
\leqslant2^nA\norm{\mathbf{h}}{X}^2
<4^n\norm{\mathbf{h}}{X}^2,
$$
contradicting \eqref{eq:contradict-uniform}. Hence \eqref{eq:uniform-central-bound} holds.

\step{2}
Fix $c>K$. For $0<\lambda<1$, define
$v_{\lambda,0}(\mathbf{x})\triangleq\norm{\mathbf{x}}{X}$ and, for $n=0,1,2\cdots$, define
\begin{eqnarray}\label{eq:discount-recursion}
v_{\lambda,n+1}(\mathbf{x})\triangleq
\max\left\{\norm{\mathbf{x}}{X},\ 
\sup\limits_{\mathbf{h}\in X}\left[
\frac{\lambda}{2}\bigl(v_{\lambda,n}(\mathbf{x}+\mathbf{h})
+v_{\lambda,n}(\mathbf{x}-\mathbf{h})\bigr)-c\norm{\mathbf{h}}{X}^2\right]\right\}.
\end{eqnarray}
We prove by induction that, for every integer $n\geqslant0$, the function $v_{\lambda,n}$ is even and convex,
$\Lip(v_{\lambda,n})\leqslant1$, and
\begin{eqnarray}\label{eq:discount-bounds}
v_{\lambda,n}\leqslant v_{\lambda,n+1},\qquad
\norm{\mathbf{x}}{X}\leqslant v_{\lambda,n}(\mathbf{x})
\leqslant\norm{\mathbf{x}}{X}+\frac{\lambda^2(1-\lambda^n)}{4c(1-\lambda)}.
\end{eqnarray}
The assertion holds for $n=0$. If
$v_{\lambda,n}(\mathbf{x})\leqslant\norm{\mathbf{x}}{X}+b_n$, where $b_n\geqslant0$, then
$$
\begin{aligned}
	&\frac{\lambda}{2}
	\bigl(v_{\lambda,n}(\mathbf{x}+\mathbf{h})+v_{\lambda,n}(\mathbf{x}-\mathbf{h})\bigr)
	-c\norm{\mathbf{h}}{X}^2
	\leqslant\frac{\lambda}{2}
	\bigl(\norm{\mathbf{x}+\mathbf{h}}{X}+\norm{\mathbf{x}-\mathbf{h}}{X}+2b_n\bigr)
	-c\norm{\mathbf{h}}{X}^2\\
	&\quad\leqslant\lambda\norm{\mathbf{x}}{X}+\lambda b_n
	+\lambda\norm{\mathbf{h}}{X}-c\norm{\mathbf{h}}{X}^2
	\leqslant\norm{\mathbf{x}}{X}+\lambda b_n+\frac{\lambda^2}{4c},
\end{aligned}
$$
where the last step uses the following inequality, valid for every $s\geqslant0$:
$$
\lambda s-cs^2
=\frac{\lambda^2}{4c}-c\left(s-\frac{\lambda}{2c}\right)^2
\leqslant\frac{\lambda^2}{4c}.
$$
Taking
$$
b_0=0,\qquad
b_{n+1}=\lambda b_n+\frac{\lambda^2}{4c}
=\frac{\lambda^2}{4c}\sum\limits_{j=0}^{n}\lambda^j
=\frac{\lambda^2(1-\lambda^{n+1})}{4c(1-\lambda)},
$$
we obtain the upper and lower bounds in \eqref{eq:discount-bounds}.

For each fixed $\mathbf{h}$, the function inside the square brackets in the recursive definition is convex in $\mathbf{x}$.
Moreover, from
$$
v_{\lambda,n}(\mathbf{x}\pm\mathbf{h})
\leqslant v_{\lambda,n}(\mathbf{y}\pm\mathbf{h})
 +\norm{\mathbf{x}-\mathbf{y}}{X},
$$
we obtain
$$
\begin{aligned}
&\frac{\lambda}{2}
\bigl(v_{\lambda,n}(\mathbf{x}+\mathbf{h})+v_{\lambda,n}(\mathbf{x}-\mathbf{h})\bigr)
-c\norm{\mathbf{h}}{X}^2\leqslant\frac{\lambda}{2}
\bigl(v_{\lambda,n}(\mathbf{y}+\mathbf{h})+v_{\lambda,n}(\mathbf{y}-\mathbf{h})\bigr)
-c\norm{\mathbf{h}}{X}^2
+\lambda\norm{\mathbf{x}-\mathbf{y}}{X}.
\end{aligned}
$$
Taking the supremum over $\mathbf{h}$ and then interchanging $\mathbf{x}$ and $\mathbf{y}$ shows that the resulting supremum is a
$\lambda$-Lipschitz function. Its maximum with $\norm{\mathbf{x}}{X}$ is therefore still convex, and
$\Lip(v_{\lambda,n+1})\leqslant1$. The inductive hypothesis also gives
$$
v_{\lambda,n}(-\mathbf{x}+\mathbf{h})+v_{\lambda,n}(-\mathbf{x}-\mathbf{h})
=v_{\lambda,n}(\mathbf{x}-\mathbf{h})+v_{\lambda,n}(\mathbf{x}+\mathbf{h}),
$$
so $v_{\lambda,n+1}$ is even.
By \eqref{eq:discount-recursion},
$v_{\lambda,1}\geqslant\norm{\cdot}{X}=v_{\lambda,0}$.
If $v_{\lambda,n}\geqslant v_{\lambda,n-1}$, then, for every
$\mathbf{x},\mathbf{h}\in X$, we have
$$
\begin{aligned}
	&\frac{\lambda}{2}
	\bigl(v_{\lambda,n}(\mathbf{x}+\mathbf{h})
	+v_{\lambda,n}(\mathbf{x}-\mathbf{h})\bigr)
	-c\norm{\mathbf{h}}{X}^2\geqslant\frac{\lambda}{2}
	\bigl(v_{\lambda,n-1}(\mathbf{x}+\mathbf{h})
	+v_{\lambda,n-1}(\mathbf{x}-\mathbf{h})\bigr)
	-c\norm{\mathbf{h}}{X}^2.
\end{aligned}
$$
Taking the supremum over $\mathbf{h}$ and then using
\eqref{eq:discount-recursion},
we obtain $v_{\lambda,n+1}\geqslant v_{\lambda,n}$.
Thus, by induction, for every integer $n\geqslant0$,
$v_{\lambda,n+1}\geqslant v_{\lambda,n}$.

Set
$$
v_\lambda(\mathbf{x})\triangleq
\lim\limits_{n\to\infty}v_{\lambda,n}(\mathbf{x})
=\sup\limits_{n\geqslant0}v_{\lambda,n}(\mathbf{x}).
$$
By \eqref{eq:discount-bounds},
$$
\norm{\mathbf{x}}{X}\leqslant v_\lambda(\mathbf{x})
\leqslant\norm{\mathbf{x}}{X}+\frac{\lambda^2}{4c(1-\lambda)}<\infty.
$$
Evenness, convexity and the $1$-Lipschitz property are preserved under pointwise limits.
If $0<\lambda\leqslant\mu<1$ and $v_{\lambda,n}\leqslant v_{\mu,n}$, then, since
$v_{\lambda,n}\geqslant0$,
$$
\begin{aligned}
&\frac{\lambda}{2}
\bigl(v_{\lambda,n}(\mathbf{x}+\mathbf{h})+v_{\lambda,n}(\mathbf{x}-\mathbf{h})\bigr)\leqslant\frac{\mu}{2}
\bigl(v_{\mu,n}(\mathbf{x}+\mathbf{h})+v_{\mu,n}(\mathbf{x}-\mathbf{h})\bigr).
\end{aligned}
$$
Since $v_{\lambda,0}=v_{\mu,0}$, induction yields
$v_{\lambda,n}\leqslant v_{\mu,n},\qquad v_\lambda\leqslant v_\mu$.
Using $v_{\lambda,n}\uparrow v_\lambda$ and interchanging the two suprema, we pass to the limit in
\eqref{eq:discount-recursion} to obtain
\begin{eqnarray}\label{eq:discount-fixed}
v_\lambda(\mathbf{x})=
\max\left\{\norm{\mathbf{x}}{X},\ 
\sup\limits_{\mathbf{h}\in X}\left[
\frac{\lambda}{2}\bigl(v_\lambda(\mathbf{x}+\mathbf{h})+v_\lambda(\mathbf{x}-\mathbf{h})\bigr)
-c\norm{\mathbf{h}}{X}^2\right]\right\}.
\end{eqnarray}

\step{3}
Applying \eqref{eq:uniform-central-bound} to $v_\lambda$, choose
$\mathbf{x}_\lambda\in B_X(\mathbf{0},1)$ such that, for every $\mathbf{h}\in X$,
$$
\frac{v_\lambda(\mathbf{x}_\lambda+\mathbf{h})+v_\lambda(\mathbf{x}_\lambda-\mathbf{h})}{2}
\leqslant v_\lambda(\mathbf{x}_\lambda)+K\norm{\mathbf{h}}{X}^2.
$$
Since $c>\lambda K$, for every $\mathbf{h}\in X$,
$$
\begin{aligned}
&\frac{\lambda}{2}\bigl(v_\lambda(\mathbf{x}_\lambda+\mathbf{h})
+v_\lambda(\mathbf{x}_\lambda-\mathbf{h})\bigr)-c\norm{\mathbf{h}}{X}^2\leqslant\lambda v_\lambda(\mathbf{x}_\lambda)
-(c-\lambda K)\norm{\mathbf{h}}{X}^2
\leqslant\lambda v_\lambda(\mathbf{x}_\lambda).
\end{aligned}
$$
Equality holds when $\mathbf{h}=\mathbf{0}$, so \eqref{eq:discount-fixed} gives
$$
v_\lambda(\mathbf{x}_\lambda)
=\max\{\norm{\mathbf{x}_\lambda}{X},\lambda v_\lambda(\mathbf{x}_\lambda)\}.
$$
Since $0<\lambda<1$ and $v_\lambda(\mathbf{x}_\lambda)\geqslant0$, this implies
$v_\lambda(\mathbf{x}_\lambda)=\norm{\mathbf{x}_\lambda}{X}<1$.
We now have
$$
0\leqslant v_\lambda(\mathbf{0})
=v_\lambda\left(\frac{\mathbf{x}_\lambda+(-\mathbf{x}_\lambda)}{2}\right)
\leqslant\frac{v_\lambda(\mathbf{x}_\lambda)+v_\lambda(-\mathbf{x}_\lambda)}{2}
=v_\lambda(\mathbf{x}_\lambda)<1.
$$
Since $\Lip(v_\lambda)\leqslant1$, we also have
$$
\norm{\mathbf{x}}{X}\leqslant v_\lambda(\mathbf{x})
\leqslant v_\lambda(\mathbf{0})+\norm{\mathbf{x}}{X}
\leqslant\norm{\mathbf{x}}{X}+1.
$$
Consequently,
$u(\mathbf{x})\triangleq\lim\limits_{\lambda\uparrow1}v_\lambda(\mathbf{x})$
is even and convex, and
$$
\Lip(u)\leqslant1,\qquad
\norm{\mathbf{x}}{X}\leqslant u(\mathbf{x})\leqslant\norm{\mathbf{x}}{X}+1.
$$
By \eqref{eq:discount-fixed},
$$
\frac{\lambda}{2}
\bigl(v_\lambda(\mathbf{x}+\mathbf{h})+v_\lambda(\mathbf{x}-\mathbf{h})\bigr)
-c\norm{\mathbf{h}}{X}^2\leqslant v_\lambda(\mathbf{x}).
$$
Fixing $\mathbf{x},\mathbf{h}$ and letting $\lambda\uparrow1$, we obtain
$$
\frac{u(\mathbf{x}+\mathbf{h})+u(\mathbf{x}-\mathbf{h})}{2}
-c\norm{\mathbf{h}}{X}^2\leqslant u(\mathbf{x}).
$$
Combining this with the convexity of $u$, we find that, for every $\mathbf{x},\mathbf{h}\in X$,
\begin{eqnarray}\label{eq:global-central-bound}
0\leqslant u(\mathbf{x}+\mathbf{h})+u(\mathbf{x}-\mathbf{h})-2u(\mathbf{x})
\leqslant2c\norm{\mathbf{h}}{X}^2.
\end{eqnarray}

\step{4}
By \cite[Proposition 2.1 and its proof, p.~114]{Fabian1985}
and \eqref{eq:global-central-bound}, we have $u\in C^1(X)$, and there exists $C_0>0$ such that, for every $\mathbf{x},\mathbf{y}\in X$,
$$
\norm{Du(\mathbf{x})}{X^*}\leqslant1,\qquad
\norm{Du(\mathbf{x})-Du(\mathbf{y})}{X^*}
\leqslant C_0\norm{\mathbf{x}-\mathbf{y}}{X}.
$$
Choose $\theta\in C^\infty(\mathbb R)$ such that $0\leqslant\theta\leqslant1$ and
$$
\theta=1\ \text{on }\left(-\infty,u(\mathbf{0})+\frac{1}{4}\right],\qquad
\theta=0\ \text{on }\left[u(\mathbf{0})+\frac{1}{2},\infty\right).
$$
Set $b\triangleq\theta\circ u$. A direct computation gives
$$
b\in C^1(X),\qquad Db(\mathbf{x})=\theta'(u(\mathbf{x}))Du(\mathbf{x}),
\qquad b(\mathbf{0})=1.
$$
Moreover, since $u(\mathbf{x})\geqslant\norm{\mathbf{x}}{X}$,
$$
\{\mathbf{x}:b(\mathbf{x})\ne0\}
\subseteq\left\{\mathbf{x}:u(\mathbf{x})<u(\mathbf{0})+\frac{1}{2}\right\}
\subseteq\left\{\mathbf{x}:\norm{\mathbf{x}}{X}<u(\mathbf{0})+\frac{1}{2}\right\}.
$$
Hence $\supp b\subseteq\{\mathbf{x}:\norm{\mathbf{x}}{X}\leqslant u(\mathbf{0})+\frac{1}{2}\}$.
For every $\mathbf{x},\mathbf{y}\in X$,
$$
Db(\mathbf{x})-Db(\mathbf{y})
=\bigl(\theta'(u(\mathbf{x}))-\theta'(u(\mathbf{y}))\bigr)Du(\mathbf{x})
+\theta'(u(\mathbf{y}))\bigl(Du(\mathbf{x})-Du(\mathbf{y})\bigr).
$$
It follows that
$$
\begin{aligned}
\norm{Db(\mathbf{x})-Db(\mathbf{y})}{X^*}
&\leqslant\norm{\theta''}{L^\infty(\mathbb R)}
|u(\mathbf{x})-u(\mathbf{y})|\norm{Du(\mathbf{x})}{X^*}
+\norm{\theta'}{L^\infty(\mathbb R)}\norm{Du(\mathbf{x})-Du(\mathbf{y})}{X^*}\\
&\leqslant\left(\norm{\theta''}{L^\infty(\mathbb R)}
+C_0\norm{\theta'}{L^\infty(\mathbb R)}\right)\norm{\mathbf{x}-\mathbf{y}}{X}.
\end{aligned}
$$

Thus $b$ is a nonzero
$C^1$ function with bounded support and a Lipschitz derivative.
Applying \cite[Chapter~V, Theorem~3.2, p.~203]{DGZ1993Book}
with $\alpha=1$, we conclude that
$X$ admits an equivalent norm $N_X$ that is uniformly smooth of power type 2.
Applying \cite[Lemma 2.1(1), p.~691]{NZ2011}
with $q=2$ then gives
$$
N_X^2\in C^1(X),\qquad
\Lip\bigl(D(N_X^2)\bigr)<\infty.
$$

\end{proof}

Recall \eqref{eq:E-definition} and Lemma \ref{lem:E-complete}:
every function in $\mathcal E$ vanishes at the origin together with its first derivative, and $\mathcal E_+$ is the cone of convex functions in this space.

Our next aim is to reduce the existence of points of second-order Gâteaux differentiability of convex functions to a variational minimization problem on a complete metric space.
\begin{definition}\label{def:S}
Let $X$ be a separable infinite-dimensional real Banach space whose norm satisfies \eqref{eq:q-lipschitz}.
Fix a Lipschitz convex function $F:X\to\mathbb R$ satisfying
$F(\mathbf{0})=0$ and $\Lip(F)\leqslant\frac{1}{4\kappa}$.
Define a metric on $\mathcal E_+^{\mathbb N}$ by
$$
d(g,\widetilde g)\triangleq
\sum\limits_{j=1}^{\infty}2^{-j}\min\{1,\norm{g_j-\widetilde g_j}{\mathcal E}\}.
$$
Let $\mathcal S$ be the set of all triples $\mathbf{s}=(\mathbf{x},Q,g)$ satisfying the following conditions:
$\mathbf{x}\in X$, $Q\in\mathcal E$, $g\in\mathcal E_+^{\mathbb N}$, and there exists $\mathbf{p}\in X^{*}$ such that
\begin{eqnarray}\label{eq:S-definition}
\begin{aligned}
h_N^{\mathbf{s}}(\mathbf{z})\triangleq{}&F(\mathbf{x})+\mathbf{p}(\mathbf{z}-\mathbf{x})+Q(\mathbf{z})-Q(\mathbf{x})-DQ(\mathbf{x})(\mathbf{z}-\mathbf{x})\\
&-\sum\limits_{j=1}^{N}\bigl(g_j(\mathbf{z})-g_j(\mathbf{x})-Dg_j(\mathbf{x})(\mathbf{z}-\mathbf{x})\bigr)
\geqslant F(\mathbf{z})
\end{aligned}
\end{eqnarray}
for every $N\in\mathbb{N}_{0}$ and $\mathbf{z}\in X$, where the sum is zero when $N=0$.

On $\mathcal S$, define
\begin{eqnarray}\label{eq:two-metrics}
\begin{aligned}
D(\mathbf{s},\widetilde{\mathbf{s}})&\triangleq
\norm{\mathbf{x}-\widetilde{\mathbf{x}}}{X}+\norm{Q-\widetilde Q}{\mathcal E}+d(g,\widetilde g),\\
D_0(\mathbf{s},\widetilde{\mathbf{s}})&\triangleq\norm{\mathbf{x}-\widetilde{\mathbf{x}}}{X}+d(g,\widetilde g).
\end{aligned}
\end{eqnarray}
\end{definition}

\begin{lemma}\label{lem:S-gradient}
Let $\mathbf{s}=(\mathbf{x},Q,g)\in\mathcal S$, and let $\mathbf{p}\in X^*$ satisfy \eqref{eq:S-definition}.
Then $F$ is Fréchet differentiable at $\mathbf{x}$, $DF(\mathbf{x})=\mathbf{p}$, and
\begin{eqnarray}\label{eq:F-global-upper}
0\leqslant F(\mathbf{x}+\mathbf{v})-F(\mathbf{x})-DF(\mathbf{x})\mathbf{v}
\leqslant\frac{1}{2}\norm{Q}{\mathcal E}\norm{\mathbf{v}}{X}^{2}
\end{eqnarray}
for every $\mathbf{v}\in X$.
In particular, $\mathbf{p}$ satisfying \eqref{eq:S-definition} is unique.
\end{lemma}

\begin{proof}
By \cite[Chapter I, Proposition 5.2, p.~22]{ET1999}, choose
$\mathbf{q}\in\partial F(\mathbf{x})$. Applying \eqref{eq:S-definition} with $N=0$
and then using \eqref{eq:A-estimates}, we obtain
$$
\begin{aligned}
\mathbf{q}(\mathbf{v})
&\leqslant F(\mathbf{x}+\mathbf{v})-F(\mathbf{x})
\leqslant\mathbf{p}(\mathbf{v})+Q(\mathbf{x}+\mathbf{v})-Q(\mathbf{x})-DQ(\mathbf{x})\mathbf{v}\\
&\leqslant\mathbf{p}(\mathbf{v})+\frac{1}{2}\norm{Q}{\mathcal E}\norm{\mathbf{v}}{X}^2.
\end{aligned}
$$
For every $\mathbf{h}\in X$ and $t>0$, substituting
$\mathbf{v}=t\mathbf{h}$ and $\mathbf{v}=-t\mathbf{h}$, respectively, gives
$$
-\frac{t}{2}\norm{Q}{\mathcal E}\norm{\mathbf{h}}{X}^2
\leqslant(\mathbf{q}-\mathbf{p})(\mathbf{h})
\leqslant\frac{t}{2}\norm{Q}{\mathcal E}\norm{\mathbf{h}}{X}^2.
$$
Letting $t\downarrow0$ yields $\mathbf{q}(\mathbf{h})=\mathbf{p}(\mathbf{h})$; hence
$\mathbf{p}=\mathbf{q}\in\partial F(\mathbf{x})$.

For $\mathbf{v}\ne\mathbf{0}$, dividing by $\norm{\mathbf{v}}{X}$ and then letting $\mathbf{v}\to\mathbf{0}$ gives
$$
0\leqslant
\frac{F(\mathbf{x}+\mathbf{v})-F(\mathbf{x})-\mathbf{p}(\mathbf{v})}
     {\norm{\mathbf{v}}{X}}
\leqslant\frac{1}{2}\norm{Q}{\mathcal E}\norm{\mathbf{v}}{X}
\longrightarrow0.
$$
Therefore $F$ is Fréchet differentiable at $\mathbf{x}$ with $DF(\mathbf{x})=\mathbf{p}$,
which proves \eqref{eq:F-global-upper} and uniqueness.
\end{proof}
Let $M$ be a nonempty set. A mapping $\rho:M\times M\to[0,+\infty)$ satisfying
$$
\begin{gathered}
	\rho(x,x)=0,\qquad \rho(x,y)=\rho(y,x),\qquad
	\rho(x,z)\leqslant\rho(x,y)+\rho(y,z)
\end{gathered}
$$
for every $x,y,z\in M$ is called a pseudometric on $M$. As usual, $\left( M,\rho \right)$ carries the topology induced by this pseudometric.
\begin{lemma}\label{lem:S-complete}
The metric space $(\mathcal S,D)$ is nonempty and complete, and $D_0$ is a pseudometric on $\mathcal S$ that is continuous with respect to the metric $D$.
Moreover, there exists $\mathbf{s}_0=(\mathbf{x}_0,Q_0,0)\in\mathcal S$ such that
$\norm{\mathbf{x}_0}{X}<1$ and $\norm{Q_0}{\mathcal E}\leqslant1$.
\end{lemma}

\begin{proof}
\step{1}
Recall $r_\delta$ from Lemma \ref{lem:regularized-square} and \eqref{eq:rdelta-bounds}.
Set $V\triangleq\frac{1}{2\kappa}r_{\frac{1}{2}}-F$.
By \eqref{eq:rdelta-bounds}, together with $F(\mathbf{0})=0$ and
$\Lip(F)\leqslant\frac{1}{4\kappa}$,
$$
\begin{aligned}
V(\mathbf{z})
&\geqslant\frac{1}{2\kappa}
 \left(\norm{\mathbf{z}}{X}^2-\frac{1}{4}\right)
 -\frac{1}{4\kappa}\norm{\mathbf{z}}{X}=\frac{1}{2\kappa}
 \left(\norm{\mathbf{z}}{X}^2-\frac{1}{2}\norm{\mathbf{z}}{X}-\frac{1}{4}\right),
\qquad V(\mathbf{0})=0.
\end{aligned}
$$
Thus $V$ is continuous and bounded below. Applying Lemma \ref{lem:small-perturbation} with
$\varepsilon=\frac{1}{16\kappa}$ and $\beta=\frac{1}{2}$, we obtain $P\in\mathcal A(X)$ and
$\mathbf{x}_0\in X$ satisfying
$$
\begin{gathered}
0\leqslant P\leqslant\frac{1}{16\kappa},\qquad
\sup\limits_{\mathbf{z}\in X}\norm{H_P(\mathbf{z})}{\mathcal L(X,X^*)}
\leqslant\frac{1}{2},\qquad
V(\mathbf{x}_0)+P(\mathbf{x}_0)
=\min\limits_{\mathbf{z}\in X}\bigl(V(\mathbf{z})+P(\mathbf{z})\bigr).
\end{gathered}
$$
Substituting $\mathbf{z}=\mathbf{0}$ gives
$$
V(\mathbf{x}_0)
\leqslant V(\mathbf{x}_0)+P(\mathbf{x}_0)
\leqslant V(\mathbf{0})+P(\mathbf{0})
\leqslant\frac{1}{16\kappa}.
$$
On the other hand, for $s\geqslant1$,
$$
s^2-\frac{1}{2}s-\frac{1}{4}
=\frac{1}{4}+(s-1)\left(s+\frac{1}{2}\right)
\geqslant\frac{1}{4}.
$$
Hence
$$
\norm{\mathbf{z}}{X}\geqslant1
\quad\Longrightarrow\quad
V(\mathbf{z})\geqslant\frac{1}{8\kappa}
>\frac{1}{16\kappa}\geqslant V(\mathbf{x}_0),
$$
so $\norm{\mathbf{x}_0}{X}<1$.

Recall from Lemma \ref{lem:E-complete} that
$\mathcal N u(\mathbf{z})=u(\mathbf{z})-u(\mathbf{0})-Du(\mathbf{0})\mathbf{z}$ leaves the second derivative operator unchanged. Set
$$
Q_0\triangleq\mathcal N\left(\frac{1}{2\kappa}r_{\frac{1}{2}}+P\right),
\qquad
\mathbf{p}_0\triangleq D\left(\frac{1}{2\kappa}r_{\frac{1}{2}}+P\right)(\mathbf{x}_0).
$$
By Lemma \ref{lem:E-complete}, $Q_0\in\mathcal E$, and
$$
\norm{Q_0}{\mathcal E}
=\sup\limits_{\mathbf{z}\in X}
\norm{\frac{1}{2\kappa}H_{r_{\frac{1}{2}}}(\mathbf{z})+H_P(\mathbf{z})}{\mathcal L(X,X^*)}
\leqslant\frac{1}{2\kappa}\cdot\kappa+\frac{1}{2}=1.
$$
Since $V+P$ attains its minimum at $\mathbf{x}_0$, for every $\mathbf{z}\in X$,
$$
\begin{aligned}
F(\mathbf{z})
&\leqslant F(\mathbf{x}_0)
 +\left(\frac{1}{2\kappa}r_{\frac{1}{2}}+P\right)(\mathbf{z})
 -\left(\frac{1}{2\kappa}r_{\frac{1}{2}}+P\right)(\mathbf{x}_0)\\
&=F(\mathbf{x}_0)+\mathbf{p}_0(\mathbf{z}-\mathbf{x}_0)
 +Q_0(\mathbf{z})-Q_0(\mathbf{x}_0)
 -DQ_0(\mathbf{x}_0)(\mathbf{z}-\mathbf{x}_0).
\end{aligned}
$$
Taking $\mathbf{p}=\mathbf{p}_0$ and $g_j=0$ in \eqref{eq:S-definition}, we obtain
$\mathbf{s}_0=(\mathbf{x}_0,Q_0,0)\in\mathcal S$.

\step{2}
Let $\mathbf{s}_k=(\mathbf{x}_k,Q_k,g^{(k)})$ be a $D$-Cauchy sequence.
By \eqref{eq:two-metrics}, the sequences $(\mathbf{x}_k)_k$,
$(Q_k)_k$ and $(g^{(k)})_k$ are Cauchy in
$(X,\norm{\cdot}{X})$, $(\mathcal E,\norm{\cdot}{\mathcal E})$
and $(\mathcal E_+^{\mathbb N},d)$, respectively.
Since $X$ and $\mathcal E$ are complete, there exist $\mathbf{x}\in X$ and $Q\in\mathcal E$ such that
$\mathbf{x}_k\to\mathbf{x},\norm{Q_k-Q}{\mathcal E}\longrightarrow0$.
Fix $j\in\mathbb N$. As $k,l\to\infty$, we have
$$
2^{-j}\min\{1,\norm{g_j^{(k)}-g_j^{(l)}}{\mathcal E}\}
\leqslant d(g^{(k)},g^{(l)})\longrightarrow0.
$$
Thus $(g_j^{(k)})_k$ is Cauchy in $\mathcal E$.
Since $\mathcal E_+$ is closed, there exists $g_j\in\mathcal E_+$ such that
$\norm{g_j^{(k)}-g_j}{\mathcal E}\to0$.
Set $g=(g_j)_{j\in\mathbb N}$. For every $m\in\mathbb N$,
$$
\begin{aligned}
d(g^{(k)},g)
&=\sum\limits_{j=1}^{m}2^{-j}
 \min\{1,\norm{g_j^{(k)}-g_j}{\mathcal E}\}
 +\sum\limits_{j=m+1}^{\infty}2^{-j}
 \min\{1,\norm{g_j^{(k)}-g_j}{\mathcal E}\}\\
&\leqslant\sum\limits_{j=1}^{m}2^{-j}\norm{g_j^{(k)}-g_j}{\mathcal E}+2^{-m}.
\end{aligned}
$$
First letting $k\to\infty$ and then $m\to\infty$, we obtain $d(g^{(k)},g)\to0$.

Choose $M>0$ such that $\norm{Q_k}{\mathcal E}\leqslant M$ for every $k$.
By Lemma \ref{lem:S-gradient}, for every $k$ and $\mathbf{v}\in X$,
\begin{equation}\label{eq:S-gradient-quadratic}
	0\leqslant F(\mathbf{x}_k+\mathbf{v})-F(\mathbf{x}_k)
	-DF(\mathbf{x}_k)\mathbf{v}
	\leqslant\frac{M}{2}\norm{\mathbf{v}}{X}^2.
\end{equation}
Fix $k,l$, and write $a=\norm{\mathbf{x}_k-\mathbf{x}_l}{X}$.
If $a=0$, then $DF(\mathbf{x}_k)=DF(\mathbf{x}_l)$.
If $a>0$, then, for every unit vector $\mathbf{v}$, the convexity of $F$ and \eqref{eq:S-gradient-quadratic} give
$$
\begin{aligned}
F(\mathbf{x}_k)+DF(\mathbf{x}_k)(\mathbf{x}_l+a\mathbf{v}-\mathbf{x}_k)
&\leqslant F(\mathbf{x}_l+a\mathbf{v})\leqslant F(\mathbf{x}_l)+aDF(\mathbf{x}_l)\mathbf{v}+\frac{M}{2}a^2.
\end{aligned}
$$
Hence
$$
\begin{aligned}
a\bigl(DF(\mathbf{x}_k)-DF(\mathbf{x}_l)\bigr)\mathbf{v}
&\leqslant F(\mathbf{x}_l)-F(\mathbf{x}_k)
 -DF(\mathbf{x}_k)(\mathbf{x}_l-\mathbf{x}_k)+\frac{M}{2}a^2\\
&\leqslant\frac{M}{2}a^2+\frac{M}{2}a^2=Ma^2.
\end{aligned}
$$
Replacing $\mathbf{v}$ by $-\mathbf{v}$ and taking the supremum over all unit vectors, we obtain
$$
\norm{DF(\mathbf{x}_k)-DF(\mathbf{x}_l)}{X^*}
\leqslant M\norm{\mathbf{x}_k-\mathbf{x}_l}{X}\longrightarrow0,\qquad k,l\rightarrow \infty.
$$
Since $X^*$ is complete, there exists $\mathbf{p}\in X^*$ such that
$DF(\mathbf{x}_k)\to\mathbf{p}$.

By \eqref{eq:E-estimates} and the fact that $Q\in C^1(X)$,
$$
\begin{aligned}
|Q_k(\mathbf{x}_k)-Q(\mathbf{x})|
&\leqslant |(Q_k-Q)(\mathbf{x}_k)|+|Q(\mathbf{x}_k)-Q(\mathbf{x})|\\
&\leqslant\frac{1}{2}\norm{Q_k-Q}{\mathcal E}\norm{\mathbf{x}_k}{X}^2
 +|Q(\mathbf{x}_k)-Q(\mathbf{x})|\longrightarrow0,\\
\norm{DQ_k(\mathbf{x}_k)-DQ(\mathbf{x})}{X^*}
&\leqslant\norm{Q_k-Q}{\mathcal E}\norm{\mathbf{x}_k}{X}
 +\norm{DQ(\mathbf{x}_k)-DQ(\mathbf{x})}{X^*}\longrightarrow0.
\end{aligned}
$$
Similarly, for each fixed $j$ and $\mathbf{z}\in X$,
$g_j^{(k)}(\mathbf{x}_k)\to g_j(\mathbf{x})$,
$Dg_j^{(k)}(\mathbf{x}_k)\to Dg_j(\mathbf{x})$ in $X^*$, and
$Q_k(\mathbf{z})\to Q(\mathbf{z})$, $g_j^{(k)}(\mathbf{z})\to g_j(\mathbf{z})$.
Moreover,
$$
\begin{aligned}
&\left|DF(\mathbf{x}_k)(\mathbf{z}-\mathbf{x}_k)
             -\mathbf{p}(\mathbf{z}-\mathbf{x})\right|\leqslant\norm{DF(\mathbf{x}_k)-\mathbf{p}}{X^*}
                   \norm{\mathbf{z}-\mathbf{x}_k}{X}
 +\norm{\mathbf{p}}{X^*}\norm{\mathbf{x}_k-\mathbf{x}}{X}
 \longrightarrow0.
\end{aligned}
$$
Fix $N$ and $\mathbf{z}$. For $\mathbf{s}_k$, passing to the limit term by term in
\eqref{eq:S-definition} gives
$$
\begin{aligned}
F(\mathbf{z})\leqslant{}&F(\mathbf{x})+\mathbf{p}(\mathbf{z}-\mathbf{x})
 +Q(\mathbf{z})-Q(\mathbf{x})-DQ(\mathbf{x})(\mathbf{z}-\mathbf{x})\\
&-\sum\limits_{j=1}^{N}
 \bigl(g_j(\mathbf{z})-g_j(\mathbf{x})-Dg_j(\mathbf{x})(\mathbf{z}-\mathbf{x})\bigr).
\end{aligned}
$$
Thus $\mathbf{s}=(\mathbf{x},Q,g)\in\mathcal S$, and
$$
D(\mathbf{s}_k,\mathbf{s})
=\norm{\mathbf{x}_k-\mathbf{x}}{X}
 +\norm{Q_k-Q}{\mathcal E}+d(g^{(k)},g)\longrightarrow0.
$$
Therefore $(\mathcal S,D)$ is complete.

By definition, $D_0$ is a pseudometric and $D_0\leqslant D$. For every
$\mathbf{s},\mathbf{t},\widetilde{\mathbf{s}},\widetilde{\mathbf{t}}\in\mathcal S$,
$$
\begin{aligned}
|D_0(\mathbf{s},\mathbf{t})-D_0(\widetilde{\mathbf{s}},\widetilde{\mathbf{t}})|
&\leqslant D_0(\mathbf{s},\widetilde{\mathbf{s}})+D_0(\mathbf{t},\widetilde{\mathbf{t}})\leqslant D(\mathbf{s},\widetilde{\mathbf{s}})+D(\mathbf{t},\widetilde{\mathbf{t}}),
\end{aligned}
$$
which proves that $D_0$ is continuous with respect to $D$.
\end{proof}
Fix a dense sequence $(\mathbf{u}_n)_{n\in\mathbb N}$ in the unit sphere of $X$.
For a bounded symmetric operator $B:X\to X^{*}$, define
\begin{eqnarray}
	\tau(B)\triangleq\sum\limits_{n=1}^{\infty}2^{-n}\pair{B\mathbf{u}_n}{\mathbf{u}_n}.
	\label{eq:tau-definition}
\end{eqnarray}
Given $\mathbf{s}=(\mathbf{x},Q,g)\in\mathcal S$, recall $h_N^{\mathbf{s}}$ from \eqref{eq:S-definition} and set
$$
A_N^{\mathbf{s}}\triangleq H_{h_N^{\mathbf{s}}}(\mathbf{x})=H_Q(\mathbf{x})-\sum\limits_{j=1}^{N}H_{g_j}(\mathbf{x}).
$$

\begin{lemma}\label{lem:positive-limit}
For every bounded symmetric operator $B:X\to X^*$ and every $\mathbf{l}\in X^*$,
$$
|\tau(B)|\leqslant\norm{B}{\mathcal L(X,X^{*})},\qquad
B\geqslant0\ \Longrightarrow\ \tau(B)\geqslant0.
$$
\begin{eqnarray}
	\tau(\mathbf{l}\otimes\mathbf{l})\geqslant2^{-n}|\mathbf{l}(\mathbf{u}_n)|^{2}
	\label{eq:tau-rank-one}
\end{eqnarray}
for every $n\in\mathbb N$.
For every $\mathbf{s}=(\mathbf{x},Q,g)\in\mathcal S$ and $N\in\mathbb{N}_{0}$,
\begin{eqnarray}\label{eq:AN-order}
0\leqslant A_{N+1}^{\mathbf{s}}\leqslant A_N^{\mathbf{s}}\leqslant H_Q(\mathbf{x}),\qquad
\norm{A_N^{\mathbf{s}}}{\mathcal L(X,X^{*})}\leqslant\norm{Q}{\mathcal E}.
\end{eqnarray}
Moreover, there exists a bounded symmetric nonnegative operator $A^{\mathbf{s}}:X\to X^*$ such that
\begin{eqnarray}\label{eq:A-limit}
\begin{gathered}
\pair{A^{\mathbf{s}}\mathbf{h}}{\mathbf{k}}=\lim\limits_{N\to\infty}\pair{A_N^{\mathbf{s}}\mathbf{h}}{\mathbf{k}}
\quad\text{for every }\mathbf{h},\mathbf{k}\in X\text{},\\
\norm{A^{\mathbf{s}}}{\mathcal L(X,X^{*})}\leqslant\norm{Q}{\mathcal E},\qquad
\tau(A_N^{\mathbf{s}})\downarrow\tau(A^{\mathbf{s}}).
\end{gathered}
\end{eqnarray}
Moreover,
\begin{eqnarray}\label{eq:F-direction-upper}
\limsup\limits_{t\to0}
\frac{F(\mathbf{x}+t\mathbf{h})-F(\mathbf{x})-tDF(\mathbf{x})\mathbf{h}}{t^{2}}
\leqslant\frac{1}{2}\pair{A^{\mathbf{s}}\mathbf{h}}{\mathbf{h}}
\end{eqnarray}
for every $\mathbf{h}\in X$.
\end{lemma}

\begin{proof}
Since $\norm{\mathbf{u}_n}{X}=1$,
$$
\begin{aligned}
|\tau(B)|
&\leqslant\sum\limits_{n=1}^{\infty}2^{-n}\bigl|\pair{B\mathbf{u}_n}{\mathbf{u}_n}\bigr|\leqslant\sum\limits_{n=1}^{\infty}2^{-n}
\norm{B}{\mathcal L(X,X^*)}\norm{\mathbf{u}_n}{X}^2
=\norm{B}{\mathcal L(X,X^*)}.
\end{aligned}
$$
If $B\geqslant0$, each term in the definition of $\tau(B)$ is nonnegative, so $\tau(B)\geqslant0$.
Moreover,
$$
\begin{aligned}
\tau(\mathbf{l}\otimes\mathbf{l})
&=\sum\limits_{j=1}^{\infty}2^{-j}\pair{(\mathbf{l}\otimes\mathbf{l})\mathbf{u}_j}{\mathbf{u}_j}=\sum\limits_{j=1}^{\infty}2^{-j}|\mathbf{l}(\mathbf{u}_j)|^2
\geqslant2^{-n}|\mathbf{l}(\mathbf{u}_n)|^2,
\end{aligned}
$$
which gives \eqref{eq:tau-rank-one}.

Fix $\mathbf{s}=(\mathbf{x},Q,g)\in\mathcal S$.
Since $h_N^{\mathbf{s}}\geqslant F$ and $h_N^{\mathbf{s}}(\mathbf{x})=F(\mathbf{x})$,
for every $t\ne0$ and $\mathbf{h}\in X$,
$$
\begin{aligned}
&h_N^{\mathbf{s}}(\mathbf{x}+t\mathbf{h})
 +h_N^{\mathbf{s}}(\mathbf{x}-t\mathbf{h})-2h_N^{\mathbf{s}}(\mathbf{x})\geqslant F(\mathbf{x}+t\mathbf{h})+F(\mathbf{x}-t\mathbf{h})-2F(\mathbf{x})
\geqslant0.
\end{aligned}
$$
By \eqref{eq:A-taylor}, dividing by $t^2$ and then letting $t\to0$, we obtain
$$
\pair{A_N^{\mathbf{s}}\mathbf{h}}{\mathbf{h}}
=\lim\limits_{t\to0}
\frac{h_N^{\mathbf{s}}(\mathbf{x}+t\mathbf{h})
     +h_N^{\mathbf{s}}(\mathbf{x}-t\mathbf{h})-2h_N^{\mathbf{s}}(\mathbf{x})}{t^2}
\geqslant0.
$$
Similarly, since $g_j$ is convex,
$$
\pair{H_{g_j}(\mathbf{x})\mathbf{h}}{\mathbf{h}}
=\lim\limits_{t\to0}
\frac{g_j(\mathbf{x}+t\mathbf{h})+g_j(\mathbf{x}-t\mathbf{h})-2g_j(\mathbf{x})}{t^2}
\geqslant0.
$$
Hence
$$
A_N^{\mathbf{s}}-A_{N+1}^{\mathbf{s}}=H_{g_{N+1}}(\mathbf{x})\geqslant0,
\qquad
H_Q(\mathbf{x})-A_N^{\mathbf{s}}
=\sum\limits_{j=1}^{N}H_{g_j}(\mathbf{x})\geqslant0.
$$
This proves the first inequality in \eqref{eq:AN-order}.
By the Cauchy--Schwarz inequality for nonnegative symmetric bilinear forms,
$$
\begin{aligned}
\bigl|\pair{A_N^{\mathbf{s}}\mathbf{h}}{\mathbf{k}}\bigr|^2
&\leqslant\pair{A_N^{\mathbf{s}}\mathbf{h}}{\mathbf{h}}
\pair{A_N^{\mathbf{s}}\mathbf{k}}{\mathbf{k}}\\
&\leqslant\pair{H_Q(\mathbf{x})\mathbf{h}}{\mathbf{h}}
\pair{H_Q(\mathbf{x})\mathbf{k}}{\mathbf{k}}
\leqslant\norm{Q}{\mathcal E}^2\norm{\mathbf{h}}{X}^2\norm{\mathbf{k}}{X}^2.
\end{aligned}
$$
Consequently,
$$
\norm{A_N^{\mathbf{s}}}{\mathcal L(X,X^*)}
=\sup\limits_{\norm{\mathbf{h}}{X}\leqslant1}
 \sup\limits_{\norm{\mathbf{k}}{X}\leqslant1}
 \bigl|\pair{A_N^{\mathbf{s}}\mathbf{h}}{\mathbf{k}}\bigr|
\leqslant\norm{Q}{\mathcal E}.
$$

For each fixed $\mathbf{h}\in X$,
$$
0\leqslant\pair{A_{N+1}^{\mathbf{s}}\mathbf{h}}{\mathbf{h}}
\leqslant\pair{A_N^{\mathbf{s}}\mathbf{h}}{\mathbf{h}}
\leqslant\norm{Q}{\mathcal E}\norm{\mathbf{h}}{X}^2,
$$
so $\{\pair{A_N^{\mathbf{s}}\mathbf{h}}{\mathbf{h}}\}_{N=1}^{\infty}$
is nonincreasing and bounded below, and hence converges.

By the polarization identity,
$$
4\pair{A_N^{\mathbf{s}}\mathbf{h}}{\mathbf{k}}
=\pair{A_N^{\mathbf{s}}(\mathbf{h}+\mathbf{k})}{\mathbf{h}+\mathbf{k}}
-\pair{A_N^{\mathbf{s}}(\mathbf{h}-\mathbf{k})}{\mathbf{h}-\mathbf{k}},
$$
we may therefore define, for every $\mathbf{h},\mathbf{k}\in X$,
$$
\pair{A^{\mathbf{s}}\mathbf{h}}{\mathbf{k}}
\triangleq\lim\limits_{N\to\infty}\pair{A_N^{\mathbf{s}}\mathbf{h}}{\mathbf{k}}.
$$
This limit is linear in each of $\mathbf{h},\mathbf{k}$. For example, for every $a,b\in\mathbb R$,
$$
\begin{aligned}
\pair{A^{\mathbf{s}}(a\mathbf{h}_1+b\mathbf{h}_2)}{\mathbf{k}}
&=\lim\limits_{N\to\infty}
 \bigl(a\pair{A_N^{\mathbf{s}}\mathbf{h}_1}{\mathbf{k}}
       +b\pair{A_N^{\mathbf{s}}\mathbf{h}_2}{\mathbf{k}}\bigr)\\
&=a\pair{A^{\mathbf{s}}\mathbf{h}_1}{\mathbf{k}}
 +b\pair{A^{\mathbf{s}}\mathbf{h}_2}{\mathbf{k}}.
\end{aligned}
$$
We also have
$$
\begin{gathered}
\bigl|\pair{A^{\mathbf{s}}\mathbf{h}}{\mathbf{k}}\bigr|
\leqslant\norm{Q}{\mathcal E}\norm{\mathbf{h}}{X}\norm{\mathbf{k}}{X},\\
\pair{A^{\mathbf{s}}\mathbf{h}}{\mathbf{k}}
=\pair{A^{\mathbf{s}}\mathbf{k}}{\mathbf{h}},\qquad
0\leqslant A^{\mathbf{s}}\leqslant A_N^{\mathbf{s}}.
\end{gathered}
$$
Thus $A^{\mathbf{s}}\in\mathcal L(X,X^*)$ is symmetric and nonnegative, with
$\norm{A^{\mathbf{s}}}{\mathcal L(X,X^*)}\leqslant\norm{Q}{\mathcal E}$.

Recall the definition of $\tau$ in \eqref{eq:tau-definition}. For every integer $m\geqslant1$, since
$0\leqslant A_N^{\mathbf{s}}-A^{\mathbf{s}}\leqslant H_Q(\mathbf{x})$,
$$
\begin{aligned}
0&\leqslant\tau(A_N^{\mathbf{s}})-\tau(A^{\mathbf{s}})\\
&=\sum\limits_{n=1}^{m}2^{-n}
 \pair{(A_N^{\mathbf{s}}-A^{\mathbf{s}})\mathbf{u}_n}{\mathbf{u}_n}
 +\sum\limits_{n=m+1}^{\infty}2^{-n}
 \pair{(A_N^{\mathbf{s}}-A^{\mathbf{s}})\mathbf{u}_n}{\mathbf{u}_n}\\
&\leqslant\sum\limits_{n=1}^{m}2^{-n}
 \pair{(A_N^{\mathbf{s}}-A^{\mathbf{s}})\mathbf{u}_n}{\mathbf{u}_n}
 +2^{-m}\norm{Q}{\mathcal E}.
\end{aligned}
$$
Letting $N\to\infty$ and then $m\to\infty$ gives
$\tau(A_N^{\mathbf{s}})\to\tau(A^{\mathbf{s}})$; monotonicity follows from
$A_{N+1}^{\mathbf{s}}\leqslant A_N^{\mathbf{s}}$.

Finally, fix $N$ and $\mathbf{h}\in X$.
By $Dh_N^{\mathbf{s}}(\mathbf{x})=DF(\mathbf{x})$ and \eqref{eq:A-taylor},
$$
\begin{aligned}
&\frac{F(\mathbf{x}+t\mathbf{h})-F(\mathbf{x})-tDF(\mathbf{x})\mathbf{h}}{t^2}\\
&\quad\leqslant\frac{h_N^{\mathbf{s}}(\mathbf{x}+t\mathbf{h})
-h_N^{\mathbf{s}}(\mathbf{x})-tDh_N^{\mathbf{s}}(\mathbf{x})\mathbf{h}}{t^2}
=\frac{1}{2}\pair{A_N^{\mathbf{s}}\mathbf{h}}{\mathbf{h}}+o_{N,\mathbf{h}}(1).
\end{aligned}
$$
First taking the upper limit as $t\to0$ and then letting $N\to\infty$, we obtain
$$
\begin{aligned}
&\limsup\limits_{t\to0}
\frac{F(\mathbf{x}+t\mathbf{h})-F(\mathbf{x})-tDF(\mathbf{x})\mathbf{h}}{t^2}\leqslant\inf\limits_{N\geqslant0}
\frac{1}{2}\pair{A_N^{\mathbf{s}}\mathbf{h}}{\mathbf{h}}
=\frac{1}{2}\pair{A^{\mathbf{s}}\mathbf{h}}{\mathbf{h}}.
\end{aligned}
$$
This proves \eqref{eq:F-direction-upper}.
\end{proof}

\begin{definition}\label{def:J}
For $\mathbf{s}=(\mathbf{x},Q,g)\in\mathcal S$, define
\begin{eqnarray}\label{eq:J-definition}
J(\mathbf{s})\triangleq\tau(A^{\mathbf{s}})=\tau(H_Q(\mathbf{x}))-
\sum\limits_{j=1}^{\infty}\tau(H_{g_j}(\mathbf{x})).
\end{eqnarray}
\end{definition}
The following definition is taken from
\cite[Definition 2.1, p.~387]{LPT2010}.

\begin{definition}\label{def:lower-semicontinuity}
	 Let $(M,D)$ be a metric space, and let $D_0$ be a pseudometric on $M$ which, with respect to $D$,
	is continuous.
	\begin{itemize}
		\item A function $f:M\to\mathbb R$
		is said to be $(D,D_0)$-lower semicontinuous if there exist functions
		$\delta_k:M^k\to(0,+\infty)$, $k\in\mathbb N$,
		such that, whenever a sequence
		$(x_k)_{k\in\mathbb N}$ converges in $D$ to $x\in M$ and satisfies, for every $k\in\mathbb N$,
		$$
		D_0(x_k,x_{k+1})
		\leqslant\delta_k(x_1,\ldots,x_k),
		$$
		we have
		$
		f(x)\leqslant\liminf\limits_{k\to\infty}f(x_k).
		$\item The space $M$ is said to be $(D,D_0)$-complete if there exist functions
		$\delta_k:M^k\to(0,+\infty)$, $k\in\mathbb N$,
		such that the condition
		$$
		D_0(x_k,x_{k+1})
		\leqslant\delta_k(x_1,\ldots,x_k),
		\quad k=1,2,\cdots,
		$$
		on any $D$-Cauchy sequence $(x_k)_{k\in\mathbb N}$
		implies that it converges in the metric $D$ to a point of $M$.
	\end{itemize}
\end{definition}
\begin{proposition}\label{prop:variational-minimum}
Let $\mathbf{s}_0$ be as in Lemma \ref{lem:S-complete}.
There exist a $D_0$-continuous function $\varphi:\mathcal S\to\mathbb R$ and a $D$-convergent sequence $(\widehat{\mathbf{s}}_j)_{j\geqslant0}$ such that
$\widehat{\mathbf{s}}_0=\mathbf{s}_0$, $\widehat{\mathbf{s}}_j\to \mathbf{s}=(\mathbf{x},Q,g)\in\mathcal S$, and
\begin{eqnarray}\label{eq:variational-minimum}
\begin{gathered}
P_*(\mathbf{v})\triangleq\sum\limits_{j=0}^{\infty}2^{-j-1}D(\widehat{\mathbf{s}}_j,\mathbf{v}),\qquad
\mathcal J\triangleq J+\varphi+P_*,\qquad
\mathcal J(\mathbf{s})=\min\limits_{\mathbf{v}\in\mathcal S}\mathcal J(\mathbf{v}).
\end{gathered}
\end{eqnarray}

Moreover, $P_*$ is $1$-Lipschitz with respect to $D$, and
\begin{eqnarray}\label{eq:selected-bounds}
D(\mathbf{s}_0,\mathbf{s})\leqslant2,\qquad
\norm{\mathbf{x}}{X}<3,\qquad\norm{Q}{\mathcal E}\leqslant3.
\end{eqnarray}
\end{proposition}

\begin{proof}
Recall $D,D_0$ from \eqref{eq:two-metrics} and $J$ from \eqref{eq:J-definition}.
By \eqref{eq:AN-order} and \eqref{eq:A-limit}, $0\leqslant J(\mathbf{s})\leqslant\norm{Q}{\mathcal E}$, and
$$
0\leqslant\sum\limits_{j=1}^{N}\tau(H_{g_j}(\mathbf{x}))
=\tau(H_Q(\mathbf{x}))-\tau(A_N^{\mathbf{s}})
\leqslant\norm{Q}{\mathcal E}.
$$
Thus the series in \eqref{eq:J-definition} converges and $J$ is bounded below.

We first verify the semicontinuity condition required by the variational principle.
Fix $j,m\in\mathbb N$. For
$\mathbf{s}=(\mathbf{x},Q,g)$ and
$\widetilde{\mathbf{s}}=(\widetilde{\mathbf{x}},\widetilde Q,\widetilde g)$, we have
\begin{eqnarray}\label{qie1}
	\begin{aligned}
		|\tau(H_{\widetilde g_j}(\widetilde{\mathbf{x}}))
		-\tau(H_{g_j}(\mathbf{x}))|
		&\leqslant|\tau(H_{\widetilde g_j-g_j}(\widetilde{\mathbf{x}}))|
		+|\tau(H_{g_j}(\widetilde{\mathbf{x}})-H_{g_j}(\mathbf{x}))|\\
		&\leqslant\norm{\widetilde g_j-g_j}{\mathcal E}
		+\sum\limits_{n=1}^{\infty}2^{-n}
		\bigl|\pair{(H_{g_j}(\widetilde{\mathbf{x}})-H_{g_j}(\mathbf{x}))\mathbf{u}_n}{\mathbf{u}_n}\bigr|\\
		&\leqslant\norm{\widetilde g_j-g_j}{\mathcal E}
		+\sum\limits_{n=1}^{m}2^{-n}
		\norm{(H_{g_j}(\widetilde{\mathbf{x}})-H_{g_j}(\mathbf{x}))\mathbf{u}_n}{X^*}
		+2^{1-m}\norm{g_j}{\mathcal E}.
	\end{aligned}
\end{eqnarray}
Here we have used
$2\norm{g_j}{\mathcal E}\sum\limits_{n=m+1}^{\infty}2^{-n}=2^{1-m}\norm{g_j}{\mathcal E}$.

If $D_0(\widetilde{\mathbf{s}},\mathbf{s})\to0$, then
$$
\widetilde{\mathbf{x}}\to\mathbf{x},\qquad
2^{-j}\min\{1,\norm{\widetilde g_j-g_j}{\mathcal E}\}
\leqslant d(\widetilde g,g)\longrightarrow0,
$$
and hence $\norm{\widetilde g_j-g_j}{\mathcal E}\to0$.
By \eqref{eq:A-definition}, first letting
$D_0(\widetilde{\mathbf{s}},\mathbf{s})\to0$ and then $m\to\infty$, we obtain
$\tau(H_{\widetilde g_j}(\widetilde{\mathbf{x}})) \longrightarrow\tau(H_{g_j}(\mathbf{x}))$.
Thus $\mathbf{s}\mapsto\tau(H_{g_j}(\mathbf{x}))$ is continuous with respect to $D_0$.
Consequently,
$$
J_0(\mathbf{s})\triangleq-\sum\limits_{j=1}^{\infty}\tau(H_{g_j}(\mathbf{x}))
=\inf\limits_{N\geqslant0}
 \left(-\sum\limits_{j=1}^{N}\tau(H_{g_j}(\mathbf{x}))\right)
$$
is a real-valued function that is upper semicontinuous with respect to $D_0$.
For every $a\in\mathbb R$,
$$
\begin{aligned}
\{\mathbf{s}\in \mathcal{S}:J_0(\mathbf{s})<a\}
&=\bigcup\limits_{N\geqslant0}
 \left\{\mathbf{s}\in\mathcal{S}:-\sum\limits_{j=1}^{N}\tau(H_{g_j}(\mathbf{x}))<a\right\},\\
\{\mathbf{s}\in \mathcal{S}:J_0(\mathbf{s})\leqslant a\}
&=\bigcap\limits_{m=1}^{\infty}
 \left\{\mathbf{s}\in\mathcal{S}:J_0(\mathbf{s})<a+\frac{1}{m}\right\}.
\end{aligned}
$$
The right-hand side of the first identity is $D_0$-open, so $\{\mathbf{s}\in \mathcal{S}:J_0(\mathbf{s})\leqslant a\}$ is a
$G_\delta$ subset of $(\mathcal S,D_0)$.
By \cite[Lemma 2.2, pp.~387--388; Definition 2.1, p.~387]{LPT2010}, $J_0$ is $(D,D_0)$-lower semicontinuous. Thus there exist functions $\delta_k:\mathcal S^k\longrightarrow(0,+\infty)$,
$k\in\mathbb N$, such that, for every $D$-convergent sequence
$\mathbf{s}_k=(\mathbf{x}_k,Q_k,g^{(k)})\to\mathbf{s}=(\mathbf{x},Q,g)$,
if
$$
D_0(\mathbf{s}_k,\mathbf{s}_{k+1})
\leqslant\delta_k(\mathbf{s}_1,\ldots,\mathbf{s}_k)
$$
for every $k\in\mathbb N$, then
$
J_0(\mathbf{s})\leqslant
\liminf\limits_{k\to\infty}J_0(\mathbf{s}_k).
$

Replacing $g_j,\widetilde g_j$ in \eqref{qie1} by
$Q,\widetilde Q$, we obtain
$$
D(\widetilde{\mathbf{s}},\mathbf{s})\to0
\quad\Longrightarrow\quad
\tau(H_{\widetilde Q}(\widetilde{\mathbf{x}}))
\longrightarrow\tau(H_Q(\mathbf{x})).
$$
The $(D,D_0)$-lower semicontinuity of $J_0$ and the continuity of the map
$\mathbf{s}\mapsto\tau(H_Q(\mathbf{x}))$ with respect to $D$
show that
$
J(\mathbf{s})=J_0(\mathbf{s})+\tau(H_Q(\mathbf{x}))
$
is $(D,D_0)$-lower semicontinuous.

We now apply \cite[Theorem 2.4, p.~389]{LPT2010}.
For every integer $j\geqslant0$, take
$$
F_j(\mathbf{s},\mathbf{v})\triangleq2^{-j-1}D(\mathbf{s},\mathbf{v}),
\qquad r_j\triangleq2^{-j},\qquad\varepsilon_j\triangleq2^{-j}.
$$
Each $F_j$ is nonnegative and continuous in its second variable, with $F_j(\mathbf{s},\mathbf{s})=0$ and $r_j\downarrow0$, and
$$
\inf\limits_{D(\mathbf{s},\mathbf{v})>r_j}F_j(\mathbf{s},\mathbf{v})
\geqslant2^{-j-1}r_j=2^{-2j-1}>0.
$$
By Lemma \ref{lem:S-complete}, $(\mathcal S,D)$ is complete, and hence also satisfies
the $(D,D_0)$-completeness condition in Definition 2.1 of that paper.
Moreover,
$$
J(\mathbf{s}_0)
\leqslant\norm{Q_0}{\mathcal E}
\leqslant1
\leqslant\varepsilon_0+\inf\limits_{\mathbf{v}\in\mathcal S}J(\mathbf{v}).
$$
The theorem therefore yields a $D_0$-continuous function $\varphi$ and a $D$-convergent sequence
$\widehat{\mathbf{s}}_j\to\mathbf{s}$ for which \eqref{eq:variational-minimum} holds.

Recall that $P_*$ in \eqref{eq:variational-minimum} is a weighted series of distance functions.
By $D$-convergence, $\sup\limits_{j\geqslant0}D(\widehat{\mathbf{s}}_j,\mathbf{s})<\infty$.
Hence, for every $\mathbf{v}\in\mathcal S$,
$$
\begin{aligned}
P_*(\mathbf{v})
&\leqslant\sum\limits_{j=0}^{\infty}2^{-j-1}
 \bigl(D(\widehat{\mathbf{s}}_j,\mathbf{s})+D(\mathbf{s},\mathbf{v})\bigr)\leqslant\sup\limits_{j\geqslant0}D(\widehat{\mathbf{s}}_j,\mathbf{s})
 +D(\mathbf{s},\mathbf{v})<\infty.
\end{aligned}
$$
For every $\mathbf{u},\mathbf{v}\in\mathcal S$,
$$
\begin{aligned}
|P_*(\mathbf{u})-P_*(\mathbf{v})|
&\leqslant\sum\limits_{j=0}^{\infty}2^{-j-1}
 |D(\widehat{\mathbf{s}}_j,\mathbf{u})-D(\widehat{\mathbf{s}}_j,\mathbf{v})|\leqslant\sum\limits_{j=0}^{\infty}2^{-j-1}D(\mathbf{u},\mathbf{v})
=D(\mathbf{u},\mathbf{v}).
\end{aligned}
$$
Finally, by \cite[Theorem 2.4, formula (4), p.~389]{LPT2010},
$$\frac{1}{2}D(\mathbf{s}_0,\mathbf{s}) =F_0(\mathbf{s}_0,\mathbf{s})\leqslant\varepsilon_0=1.$$
Thus $D(\mathbf{s}_0,\mathbf{s})\leqslant2$, and
$$
\begin{aligned}
\norm{\mathbf{x}}{X}
\leqslant\norm{\mathbf{x}_0}{X}+\norm{\mathbf{x}-\mathbf{x}_0}{X}<1+2=3,\qquad
\norm{Q}{\mathcal E}
\leqslant\norm{Q_0}{\mathcal E}+\norm{Q-Q_0}{\mathcal E}\leqslant1+2=3.
\end{aligned}
$$
This proves \eqref{eq:selected-bounds}.
\end{proof}

Recall Proposition \ref{prop:variational-minimum} and \eqref{eq:variational-minimum}.

\begin{definition}\label{def:selected}
In what follows, fix the function $\varphi$, the sequence $(\widehat{\mathbf{s}}_j)_{j\geqslant0}$
and the triple $\mathbf{s}=(\mathbf{x},Q,g)$ obtained there, and retain the notation $P_*$ and $\mathcal J$.
Set $\mathbf{s}_N\triangleq(\mathbf{x},Q,(g_1,\ldots,g_N,0,\ldots))$.
For $t\ne0$, write
$$
F_t(\mathbf{w})\triangleq\frac{F(\mathbf{x}+t\mathbf{w})-F(\mathbf{x})-tDF(\mathbf{x})(\mathbf{w})}{t^2},\qquad
q_A^{\mathbf{s}}(\mathbf{w})\triangleq\frac{1}{2}\pair{A^{\mathbf{s}}\mathbf{w}}{\mathbf{w}}.
$$
For every $N\in\mathbb{N}_{0}$, define
$$
e_N(\mathbf{z})\triangleq\tau(H_{h_N^{\mathbf{s}}}(\mathbf{z}))-\tau(H_{h_N^{\mathbf{s}}}(\mathbf{x})).
$$
\end{definition}

\begin{lemma}\label{lem:selected-estimates}
With the notation of Definition \ref{def:selected},
\begin{eqnarray}\label{eq:truncation}
\mathbf{s}_N\in\mathcal S,\qquad
D(\mathbf{s}_N,\mathbf{s})=D_0(\mathbf{s}_N,\mathbf{s})\leqslant2^{-N},\qquad J(\mathbf{s}_N)\downarrow J(\mathbf{s}).
\end{eqnarray}
\begin{eqnarray}\label{eq:hN-second-difference}
h_N^{\mathbf{s}}(\mathbf{z}+\mathbf{w})+h_N^{\mathbf{s}}(\mathbf{z}-\mathbf{w})-2h_N^{\mathbf{s}}(\mathbf{z})\leqslant3\norm{\mathbf{w}}{X}^{2}
\end{eqnarray}
for every $N\geqslant0$ and $\mathbf{z},\mathbf{w}\in X$.
\begin{eqnarray}\label{eq:Ft-bounds}
0\leqslant F_t(\mathbf{w})\leqslant\frac{3}{2}\norm{\mathbf{w}}{X}^{2}.
\end{eqnarray}
This holds for every $t\ne0$ and $\mathbf{w}\in X$.
The family $(F_t)_{t\ne0}$ has a common Lipschitz constant on $B_X(\mathbf{0},2)$,
and $q_A^{\mathbf{s}}$ is Lipschitz on the same ball.
For every $N\in\mathbb{N}_{0}$, the function $e_N$ is continuous and $e_N(\mathbf{x})=0$.
\end{lemma}

\begin{proof}
For every integer $m\geqslant0$, the upper support function associated with $\mathbf{s}_N$ satisfies
$h_m^{\mathbf{s}_N}=h_{\min\{m,N\}}^{\mathbf{s}}\geqslant F$.
Hence $\mathbf{s}_N\in\mathcal S$. By the definition of the metric,
$$
\begin{aligned}
D(\mathbf{s}_N,\mathbf{s})=D_0(\mathbf{s}_N,\mathbf{s})
&=\sum\limits_{j=N+1}^{\infty}2^{-j}\min\{1,\norm{g_j}{\mathcal E}\}\leqslant\sum\limits_{j=N+1}^{\infty}2^{-j}=2^{-N}.
\end{aligned}
$$
Moreover, since $\mathbf{s}_N=(\mathbf{x},Q,(g_1,\ldots,g_N,0,\ldots))$
and $H_0(\mathbf{x})=0$, we obtain
$$
\begin{aligned}
A^{\mathbf{s}_N}
=H_Q(\mathbf{x})-\sum\limits_{j=1}^{N}H_{g_j}(\mathbf{x})
=A_N^{\mathbf{s}},\qquad
J(\mathbf{s}_N)=\tau(A_N^{\mathbf{s}})\downarrow\tau(A^{\mathbf{s}})
=J(\mathbf{s}).
\end{aligned}
$$
This proves \eqref{eq:truncation}.

A direct computation using the definition of $h_N^{\mathbf{s}}$ gives
$$
\begin{aligned}
&h_N^{\mathbf{s}}(\mathbf{z}+\mathbf{w})+h_N^{\mathbf{s}}(\mathbf{z}-\mathbf{w})-2h_N^{\mathbf{s}}(\mathbf{z})\\
&\quad=Q(\mathbf{z}+\mathbf{w})+Q(\mathbf{z}-\mathbf{w})-2Q(\mathbf{z})-\sum\limits_{j=1}^{N}
 \bigl(g_j(\mathbf{z}+\mathbf{w})+g_j(\mathbf{z}-\mathbf{w})-2g_j(\mathbf{z})\bigr)\\
&\quad\leqslant Q(\mathbf{z}+\mathbf{w})+Q(\mathbf{z}-\mathbf{w})-2Q(\mathbf{z}),
\end{aligned}
$$
where the last step uses the convexity of $g_j$.
By \eqref{eq:A-estimates},
$$
\begin{aligned}
&Q(\mathbf{z}+\mathbf{w})+Q(\mathbf{z}-\mathbf{w})-2Q(\mathbf{z})\\
&\quad=\bigl(Q(\mathbf{z}+\mathbf{w})-Q(\mathbf{z})-DQ(\mathbf{z})\mathbf{w}\bigr)
+\bigl(Q(\mathbf{z}-\mathbf{w})-Q(\mathbf{z})+DQ(\mathbf{z})\mathbf{w}\bigr)\\
&\quad\leqslant\frac{1}{2}\norm{Q}{\mathcal E}\norm{\mathbf{w}}{X}^2
+\frac{1}{2}\norm{Q}{\mathcal E}\norm{\mathbf{w}}{X}^2
\leqslant3\norm{\mathbf{w}}{X}^2.
\end{aligned}
$$
This proves \eqref{eq:hN-second-difference}.

Applying \eqref{eq:F-global-upper} with $\mathbf{v}=t\mathbf{w}$ gives
$$
\begin{aligned}
0\leqslant F_t(\mathbf{w})
&=\frac{F(\mathbf{x}+t\mathbf{w})-F(\mathbf{x})-tDF(\mathbf{x})(\mathbf{w})}{t^2}\leqslant\frac{\norm{Q}{\mathcal E}\norm{t\mathbf{w}}{X}^2}{2t^2}
\leqslant\frac{3}{2}\norm{\mathbf{w}}{X}^2.
\end{aligned}
$$
Hence \eqref{eq:Ft-bounds} holds. For every $t\ne0$, the function $F_t$ is convex and, for every $\mathbf{w}\in B_X(\mathbf{0},3)$,
$0\leqslant F_t(\mathbf{w})\leqslant\frac{27}{2}$.
By the local Lipschitz estimate for convex functions in \cite[Chapter I, Corollary 2.4 and Remark 2.1, pp.~12--13]{ET1999},
it follows that, for every $t\ne0$ and $\mathbf{u},\mathbf{v}\in B_X(\mathbf{0},2)$,
$$
|F_t(\mathbf{u})-F_t(\mathbf{v})|
\leqslant27\norm{\mathbf{u}-\mathbf{v}}{X}.
$$
On the other hand, for $\mathbf{u},\mathbf{v}\in B_X(\mathbf{0},2)$, since $A^{\mathbf{s}}$ is symmetric and $\norm{A^{\mathbf{s}}}{\mathcal L(X,X^*)}\leqslant3$,
$$
\begin{aligned}
|q_A^{\mathbf{s}}(\mathbf{u})-q_A^{\mathbf{s}}(\mathbf{v})|
&=\frac{1}{2}\bigl|\pair{A^{\mathbf{s}}(\mathbf{u}-\mathbf{v})}{\mathbf{u}+\mathbf{v}}\bigr|\\
&\leqslant\frac{1}{2}\norm{A^{\mathbf{s}}}{\mathcal L(X,X^*)}
\norm{\mathbf{u}-\mathbf{v}}{X}\norm{\mathbf{u}+\mathbf{v}}{X}
\leqslant6\norm{\mathbf{u}-\mathbf{v}}{X}.
\end{aligned}
$$

Fix $N$. Since $h_N^{\mathbf{s}}\in\mathcal A(X)$, for every $m\in\mathbb N$,
$$
\begin{aligned}
|e_N(\mathbf{z})|
&\leqslant\sum\limits_{n=1}^{m}2^{-n}
 \norm{(H_{h_N^{\mathbf{s}}}(\mathbf{z})-H_{h_N^{\mathbf{s}}}(\mathbf{x}))\mathbf{u}_n}{X^*}+2^{1-m}\sup\limits_{\mathbf{y}\in X}
 \norm{H_{h_N^{\mathbf{s}}}(\mathbf{y})}{\mathcal L(X,X^*)}.
\end{aligned}
$$
First letting $\mathbf{z}\to\mathbf{x}$ and then $m\to\infty$ gives $e_N(\mathbf{z})\to0$.
Replacing $\mathbf{x}$ in this estimate by an arbitrary fixed point shows that
$\mathbf{z}\mapsto\tau(H_{h_N^{\mathbf{s}}}(\mathbf{z}))$ is continuous.
Hence $e_N$ is continuous, and $e_N(\mathbf{x})=0$ by definition.
\end{proof}

\begin{lemma}\label{lem:fixed-direction-gap}
If there exists $\mathbf{w}\in X$ such that $F_t(\mathbf{w})$ does not converge to $q_A^{\mathbf{s}}(\mathbf{w})$ as $t\to0$,
then there exist $n\in\mathbb N$, $0<\rho<\frac{1}{2}$ and $t_k\downarrow0$ such that $\mathbf{h}\triangleq\mathbf{u}_n$ satisfies
\begin{eqnarray}\label{eq:fixed-direction-gap}
q_A^{\mathbf{s}}(\mathbf{h})-F_{t_k}(\mathbf{h})>6\rho^2
\end{eqnarray}
for every $k\in\mathbb N$. For each fixed $N\geqslant0$ and all sufficiently large $k$,
\begin{eqnarray}\label{eq:vN-gap}
h_N^{\mathbf{s}}(\mathbf{x}+t_k\mathbf{h})-F(\mathbf{x}+t_k\mathbf{h})>5\rho^2t_k^2.
\end{eqnarray}
\end{lemma}

\begin{proof}
Recall $F_t,q_A^{\mathbf{s}}$ from Definition \ref{def:selected}.
By \eqref{eq:AN-order} and \eqref{eq:A-limit}, $A_N^{\mathbf{s}}\geqslant A^{\mathbf{s}}$.
By \eqref{eq:F-direction-upper},
$\limsup\limits_{t\to0}F_t(\mathbf{w})\leqslant q_A^{\mathbf{s}}(\mathbf{w})$.
If $F_t(\mathbf{w})$ does not converge to $q_A^{\mathbf{s}}(\mathbf{w})$, then
$$\liminf\limits_{t\to0}F_t(\mathbf{w})<q_A^{\mathbf{s}}(\mathbf{w}), \qquad \mathbf{w}\ne\mathbf{0}.$$
Hence we can choose $\eta>0$ and $s_k\to0$, $s_k\ne0$, such that, for every $k\in\mathbb N$,
$$
q_A^{\mathbf{s}}(\mathbf{w})-F_{s_k}(\mathbf{w})
>8\eta\norm{\mathbf{w}}{X}^2.
$$
Passing to a subsequence, we may assume that all $s_k$ have the same sign and $|s_k|\downarrow0$.
Set
$
\mathbf{e}\triangleq\frac{s_1\mathbf{w}}{|s_1|\norm{\mathbf{w}}{X}},
t_k\triangleq\norm{\mathbf{w}}{X}|s_k|.
$
Then $\norm{\mathbf{e}}{X}=1$, $t_k\downarrow0$, and
$$
\begin{gathered}
t_k\mathbf{e}=s_k\mathbf{w},\qquad
F_{s_k}(\mathbf{w})=\norm{\mathbf{w}}{X}^2F_{t_k}(\mathbf{e}),\\
q_A^{\mathbf{s}}(\mathbf{w})=\norm{\mathbf{w}}{X}^2q_A^{\mathbf{s}}(\mathbf{e}),\qquad
q_A^{\mathbf{s}}(\mathbf{e})-F_{t_k}(\mathbf{e})>8\eta.
\end{gathered}
$$
By the density of $(\mathbf{u}_n)$ in the unit sphere, choose $n\in\mathbb N$ such that
$\norm{\mathbf{u}_n-\mathbf{e}}{X}<\frac{\eta}{33}$.
Set $\mathbf{h}\triangleq\mathbf{u}_n$. By the proof of Lemma \ref{lem:selected-estimates},
the functions $F_{t_k}$ and $q_A^{\mathbf{s}}$ on $B_X(\mathbf{0},2)$
have Lipschitz constants $27$ and $6$, respectively. Thus
$$
\begin{aligned}
q_A^{\mathbf{s}}(\mathbf{h})-F_{t_k}(\mathbf{h})
&\geqslant q_A^{\mathbf{s}}(\mathbf{e})-F_{t_k}(\mathbf{e})
-|q_A^{\mathbf{s}}(\mathbf{h})-q_A^{\mathbf{s}}(\mathbf{e})|
-|F_{t_k}(\mathbf{h})-F_{t_k}(\mathbf{e})|\\
&>8\eta-(6+27)\norm{\mathbf{h}-\mathbf{e}}{X}>7\eta.
\end{aligned}
$$
Choose
$0<\rho<\min\left\{\frac{1}{2},\sqrt{\eta}\right\}$.
Then, for every $k$,
$q_A^{\mathbf{s}}(\mathbf{h})-F_{t_k}(\mathbf{h})>7\eta>6\rho^2$,
which proves \eqref{eq:fixed-direction-gap}.

Fix $N\geqslant0$. By
$h_N^{\mathbf{s}}(\mathbf{x})=F(\mathbf{x})$, $Dh_N^{\mathbf{s}}(\mathbf{x})=DF(\mathbf{x})$
and \eqref{eq:A-taylor},
$$
\begin{aligned}
&\frac{\bigl(h_N^{\mathbf{s}}(\mathbf{x}+t_k\mathbf{h})-F(\mathbf{x}+t_k\mathbf{h})\bigr)}{t_k^2}
=\frac{h_N^{\mathbf{s}}(\mathbf{x}+t_k\mathbf{h})-F(\mathbf{x})
            -t_kDF(\mathbf{x})(\mathbf{h})}{t_k^2}
 -F_{t_k}(\mathbf{h})\\
&\quad=\frac{1}{2}\pair{A_N^{\mathbf{s}}\mathbf{h}}{\mathbf{h}}
 -F_{t_k}(\mathbf{h})+o_N(1)\geqslant q_A^{\mathbf{s}}(\mathbf{h})-F_{t_k}(\mathbf{h})+o_N(1),
\end{aligned}
$$
where the last step uses $A_N^{\mathbf{s}}\geqslant A^{\mathbf{s}}$.
For all sufficiently large $k$, we have $|o_N(1)|<\rho^2$, and hence
$$\frac{h_N^{\mathbf{s}}(\mathbf{x}+t_k\mathbf{h})-F(\mathbf{x}+t_k\mathbf{h})}{t_k^2} >6\rho^2-\rho^2=5\rho^2.$$
This proves \eqref{eq:vN-gap}.
\end{proof}

\begin{definition}\label{def:comparison-parameters}
Under the assumptions of Lemma \ref{lem:fixed-direction-gap}, fix $n$, $\rho$, $\mathbf{h}$ and $(t_k)$ as in that lemma.
By the Hahn--Banach theorem in \cite[Chapter IV, Theorem 1.1, pp.~69--70]{Lang1993},
choose $\mathbf{l}\in X^{*}$ such that $\norm{\mathbf{l}}{X^{*}}=1$ and $\mathbf{l}(\mathbf{h})=1$, and set
$R\mathbf{z}\triangleq \mathbf{z}-\mathbf{l}(\mathbf{z})\mathbf{h}$.
Then $R\mathbf{h}=\mathbf{h}-\mathbf{l}(\mathbf{h})\mathbf{h}=\mathbf{0}$, and
$$
\norm{R\mathbf{z}}{X}
\leqslant\norm{\mathbf{z}}{X}+|\mathbf{l}(\mathbf{z})|\norm{\mathbf{h}}{X}
\leqslant2\norm{\mathbf{z}}{X},\qquad\norm{R}{\mathcal L(X)}\leqslant2.
$$
Fix
\begin{eqnarray}\label{eq:perturbation-parameters}
M_0\triangleq2+\frac{5\kappa}{\rho^2}\norm{R}{\mathcal L(X)}^{2},\qquad
\alpha\triangleq\frac{5\cdot2^{n-1}M_0}{\rho^2}+1,
\end{eqnarray}
and
\begin{eqnarray}\label{eq:strict-decrease}
d_*\triangleq\frac{3}{2^{n+3}}e^{-\alpha}\alpha\rho^4>0.
\end{eqnarray}
\end{definition}

\begin{lemma}\label{lem:comparison}
Under the assumptions and notation of Definition \ref{def:comparison-parameters},
fix $N\in\mathbb{N}_{0}$ and choose $t=t_k$ satisfying \eqref{eq:vN-gap}.
For every $\beta>0$, there exist $\mathbf{y}\in X$, $B,P,T\in\mathcal A(X)$ and $\mu\in\mathbb R$ such that
\begin{eqnarray}\label{eq:comparison-minimum}
\mu=\min\limits_{\mathbf{z}\in X}\{\bigl(h_N^{\mathbf{s}}(\mathbf{z})-F(\mathbf{z})\bigr)+B(\mathbf{z})+P(\mathbf{z})\}
=\bigl(h_N^{\mathbf{s}}(\mathbf{y})-F(\mathbf{y})\bigr)+B(\mathbf{y})+P(\mathbf{y})<0,
\end{eqnarray}
\begin{eqnarray}\label{eq:comparison-location}
P\geqslant0,\qquad
\sup\limits_{\mathbf{z}\in X}\norm{H_P(\mathbf{z})}{\mathcal L(X,X^{*})}\leqslant\beta,
\qquad\norm{\mathbf{y}-\mathbf{x}}{X}<3t.
\end{eqnarray}
Moreover, $T$ and $T-B$ are convex, and
\begin{eqnarray}\label{eq:comparison-hessian}
-\tau(H_B(\mathbf{y}))-\sup\limits_{\mathbf{z}\in X}\norm{H_T(\mathbf{z})}{\mathcal L(X,X^{*})}\geqslant d_*.
\end{eqnarray}
\end{lemma}

\begin{proof}
Recall the triple from Definition \ref{def:selected};
by \eqref{eq:S-definition}, $h_N^{\mathbf{s}}-F\geqslant0$ and $\bigl(h_N^{\mathbf{s}}(\mathbf{x})-F(\mathbf{x})\bigr)=0$.
We retain the notation $R,\mathbf{l}$ from Definition \ref{def:comparison-parameters}
and $M_0,\alpha$ from \eqref{eq:perturbation-parameters}.

\step{1}
Set $\mathbf{a}\triangleq\mathbf{x}+t\mathbf{h}$ and $\eta\triangleq\frac{1}{2}\rho^2t^2$, and define
\begin{eqnarray}\label{eq:sigma-definition}
\sigma(\mathbf{z})
\triangleq\alpha\left[
\mathbf{l}^{2}\left(\frac{\mathbf{z}-\mathbf{a}}{t}\right)
 +\frac{5}{\rho^2}r_{\frac{\rho}{8}}\left(R\frac{\mathbf{z}-\mathbf{a}}{t}\right)\right],\qquad b(\mathbf{z})\triangleq-\eta e^{-\sigma(\mathbf{z})}.
\end{eqnarray}
By the convexity of $r_{\frac{\rho}{8}}$, together with $r_{\frac{\rho}{8}}(\mathbf{0})=0$ and $Dr_{\frac{\rho}{8}}(\mathbf{0})=\mathbf{0}$,
for every $\mathbf{v}\in X$, we have $r_{\frac{\rho}{8}}(\mathbf{v})\geqslant r_{\frac{\rho}{8}}(\mathbf{0})+Dr_{\frac{\rho}{8}}(\mathbf{0})\mathbf{v}=0$.
Thus $\sigma$ is nonnegative and convex. For every $\mathbf{u},\mathbf{v}\in X$,
\begin{eqnarray}\label{2}
	\begin{aligned}
		D\sigma(\mathbf{z})\mathbf{u}
		&=\frac{\alpha}{t}\left[
		2\mathbf{l}\left(\frac{\mathbf{z}-\mathbf{a}}{t}\right)\mathbf{l}(\mathbf{u})
		+\frac{5}{\rho^2}Dr_{\frac{\rho}{8}}\left(R\frac{\mathbf{z}-\mathbf{a}}{t}\right)R\mathbf{u}\right],\\
		\pair{H_\sigma(\mathbf{z})\mathbf{u}}{\mathbf{v}}
		&=\frac{\alpha}{t^2}\left[
		2\mathbf{l}(\mathbf{u})\mathbf{l}(\mathbf{v})
		+\frac{5}{\rho^2}\left\langle
		H_{r_{\frac{\rho}{8}}}\left(R\frac{\mathbf{z}-\mathbf{a}}{t}\right)R\mathbf{u},
		R\mathbf{v}\right\rangle_{X^*,X}\right].
	\end{aligned}
\end{eqnarray}
By $R\mathbf{h}=\mathbf{0}$, $\mathbf{l}(\mathbf{h})=1$ and \eqref{eq:rdelta-bounds},
\begin{eqnarray}\label{eq:sigma-bounds}
\begin{aligned}
\sigma(\mathbf{x})
&=\alpha\bigl[\mathbf{l}^2(-\mathbf{h})+\frac{5}{\rho^2}r_{\frac{\rho}{8}}(-R\mathbf{h})\bigr]
 =\alpha,\\
\norm{H_\sigma(\mathbf{z})}{\mathcal L(X,X^*)}
&\leqslant\frac{\alpha}{t^2}
 \bigl(2\norm{\mathbf{l}}{X^*}^{2}
       +\frac{5\kappa}{\rho^2}\norm{R}{\mathcal L(X)}^2\bigr)
 =\frac{\alpha M_0}{t^2}.
\end{aligned}
\end{eqnarray}
Equation \eqref{2} also gives
$$
H_\sigma(\mathbf{z})\mathbf{u}
=\frac{\alpha}{t^2}\left[
2\mathbf{l}(\mathbf{u})\mathbf{l}
+\frac{5}{\rho^2}R^*H_{r_{\frac{\rho}{8}}}\left(
R\frac{\mathbf{z}-\mathbf{a}}{t}
\right)R\mathbf{u}
\right].
$$
Hence $H_\sigma(\cdot)\mathbf{u}$ is continuous, and therefore $\sigma\in\mathcal A(X)$.
Differentiating $b$, we obtain
$$
Db=\eta e^{-\sigma}D\sigma,
\qquad
H_b=\eta e^{-\sigma}
\bigl(H_\sigma-D\sigma\otimes D\sigma\bigr).
$$
Applying \eqref{eq:sigma-gradient} to $\sigma$ gives
$$
\begin{aligned}
\norm{H_b(\mathbf{z})}{\mathcal L(X,X^*)}
&\leqslant\eta e^{-\sigma(\mathbf{z})}
 \left(\frac{\alpha M_0}{t^2}
       +\norm{D\sigma(\mathbf{z})}{X^*}^{2}\right)\\
&\leqslant\frac{\eta\alpha M_0}{t^2}
 e^{-\sigma(\mathbf{z})}\bigl(1+2\sigma(\mathbf{z})\bigr) \leqslant\frac{\eta\alpha M_0}{t^2}\left(1+\frac{2}{e}\right).
\end{aligned}
$$
Together with the continuity of $H_b(\cdot)\mathbf{u}$, this yields $b\in\mathcal A(X)$.

Since $h_N^{\mathbf{s}}-F\geqslant0$ and $-\eta\leqslant b<0$, the function $h_N^{\mathbf{s}}-F+b$ is continuous and bounded below.
Applying Lemma \ref{lem:small-perturbation}, we obtain $P\in\mathcal A(X)$ satisfying
$$
0\leqslant P\leqslant\frac{1}{4}\eta e^{-\alpha},
\qquad
\sup\limits_{\mathbf{z}\in X}
\norm{H_P(\mathbf{z})}{\mathcal L(X,X^*)}\leqslant\beta,
$$
such that $h_N^{\mathbf{s}}-F+b+P$ attains its minimum value $\mu$ at some point $\mathbf{y}$. Hence
\begin{eqnarray}\label{eq:mu-bounds}
\begin{aligned}
-\eta
&\leqslant\mu
 =\bigl(h_N^{\mathbf{s}}(\mathbf{y})-F(\mathbf{y})\bigr)+b(\mathbf{y})+P(\mathbf{y}) \leqslant \bigl(h_N^{\mathbf{s}}(\mathbf{x})-F(\mathbf{x})\bigr)+b(\mathbf{x})+P(\mathbf{x})\\
&\leqslant0-\eta e^{-\alpha}+\frac{1}{4}\eta e^{-\alpha}
 =-\frac{3}{4}\eta e^{-\alpha}<0.
\end{aligned}
\end{eqnarray}
Since $\bigl(h_N^{\mathbf{s}}(\mathbf{y})-F(\mathbf{y})\bigr)+P(\mathbf{y})\geqslant0$,
$$
-\eta e^{-\sigma(\mathbf{y})}
\leqslant\mu\leqslant-\frac{3}{4}\eta e^{-\alpha},
\qquad
e^{-\sigma(\mathbf{y})}\geqslant\frac{3}{4}e^{-\alpha}.
$$
Since \eqref{eq:perturbation-parameters} gives $\alpha\geqslant3$,
\begin{eqnarray}\label{eq:sigma-y-upper}
\sigma(\mathbf{y})
\leqslant\alpha+\log\frac{4}{3}
\leqslant\alpha+\frac{1}{3}
\leqslant\alpha+\frac{\alpha}{8}
=\frac{9}{8}\alpha.
\end{eqnarray}

\step{2}
Write $\mathbf{w}\triangleq\frac{\mathbf{y}-\mathbf{a}}{t}$.
By \eqref{eq:sigma-definition}, \eqref{eq:sigma-y-upper} and $r_{\frac{\rho}{8}}\geqslant0$,
$|\mathbf{l}(\mathbf{w})|^2 \leqslant\frac{\sigma(\mathbf{y})}{\alpha} \leqslant\frac{9}{8}$.
Moreover, \eqref{eq:rdelta-bounds} gives
$$
\norm{R\mathbf{w}}{X}^2
\leqslant r_{\frac{\rho}{8}}(R\mathbf{w})+\frac{\rho^2}{64} \leqslant\frac{\rho^2\sigma(\mathbf{y})}{5\alpha}+\frac{\rho^2}{64} \leqslant\frac{9\rho^2}{40}+\frac{\rho^2}{64}
 =\left(\frac{9}{40}+\frac{1}{64}\right)\rho^2  <\frac{1}{4}\rho^2.
$$
Since $\mathbf{w}=\mathbf{l}(\mathbf{w})\mathbf{h}+R\mathbf{w}$ and $\norm{\mathbf{h}}{X}=1$,
$$
\norm{\mathbf{y}-\mathbf{x}}{X}
=t\norm{\mathbf{h}+\mathbf{w}}{X} \leqslant t\bigl(1+|\mathbf{l}(\mathbf{w})|+\norm{R\mathbf{w}}{X}\bigr) \leqslant t\left(1+\sqrt{\frac{9}{8}}+\frac{\rho}{2}\right)
 <3t.
$$
By \eqref{eq:mu-bounds},
$$
\bigl(h_N^{\mathbf{s}}(\mathbf{y})-F(\mathbf{y})\bigr)
=\mu+\eta e^{-\sigma(\mathbf{y})}-P(\mathbf{y})
<\eta e^{-\sigma(\mathbf{y})}
\leqslant\eta=\frac{1}{2}\rho^2t^2.
$$
Suppose, to the contrary, that $\norm{\mathbf{y}-\mathbf{a}}{X}<\rho t$, and set $\mathbf{z}\triangleq2\mathbf{y}-\mathbf{a}$.
Since $\mathbf{y}=\frac{1}{2}(\mathbf{a}+\mathbf{z})$, the convexity of $F$ gives
$F(\mathbf{a})+F(\mathbf{z})-2F(\mathbf{y})\geqslant0$.
Combining this with $\bigl(h_N^{\mathbf{s}}(\mathbf{z})-F(\mathbf{z})\bigr)\geqslant0$ and \eqref{eq:hN-second-difference}, we obtain
$$
\begin{aligned}
	h_N^{\mathbf{s}}(\mathbf{a})-F(\mathbf{a})
	&\leqslant h_N^{\mathbf{s}}(\mathbf{a})-F(\mathbf{a})
	+h_N^{\mathbf{s}}(\mathbf{z})-F(\mathbf{z})\\
	&\leqslant 2\bigl(h_N^{\mathbf{s}}(\mathbf{y})-F(\mathbf{y})\bigr)
	+h_N^{\mathbf{s}}(\mathbf{a})+h_N^{\mathbf{s}}(\mathbf{z})
	-2h_N^{\mathbf{s}}(\mathbf{y})\\
	&\leqslant 2\bigl(h_N^{\mathbf{s}}(\mathbf{y})-F(\mathbf{y})\bigr)
	+3\norm{\mathbf{a}-\mathbf{y}}{X}^{2}<4\rho^2t^2.
\end{aligned}
$$
This contradicts $\bigl(h_N^{\mathbf{s}}(\mathbf{a})-F(\mathbf{a})\bigr)>5\rho^2t^2$ in \eqref{eq:vN-gap}. Hence
$\norm{\mathbf{w}}{X}=\frac{\norm{\mathbf{y}-\mathbf{a}}{X}}{t}\geqslant\rho$.
Using $\mathbf{w}=\mathbf{l}(\mathbf{w})\mathbf{h}+R\mathbf{w}$ once more, we obtain
\begin{eqnarray}\label{eq:sigma-y-lower}
|\mathbf{l}(\mathbf{w})|
\geqslant\norm{\mathbf{w}}{X}-\norm{R\mathbf{w}}{X}
 \geqslant\rho-\frac{\rho}{2}=\frac{\rho}{2},\qquad \sigma(\mathbf{y})
\geqslant\alpha|\mathbf{l}(\mathbf{w})|^2
 \geqslant\frac{1}{4}\alpha\rho^2>0.
\end{eqnarray}

\step{3}
Since $R\mathbf{h}=\mathbf{0}$ and $\mathbf{l}(\mathbf{h})=1$,
$$
D\sigma(\mathbf{y})\mathbf{h}
=\frac{\alpha}{t}\bigl[2\mathbf{l}(\mathbf{w})\mathbf{l}(\mathbf{h})
 +\frac{5}{\rho^2}Dr_{\frac{\rho}{8}}(R\mathbf{w})R\mathbf{h}\bigr]
=\frac{2\alpha}{t}\mathbf{l}(\mathbf{w}).
$$
Recall $\tau$ from \eqref{eq:tau-definition}. By $\mathbf{h}=\mathbf{u}_n$,
\eqref{eq:tau-rank-one} and \eqref{eq:sigma-y-lower},
$$
\begin{aligned}
\tau(D\sigma(\mathbf{y})\otimes D\sigma(\mathbf{y}))
&\geqslant2^{-n}|D\sigma(\mathbf{y})\mathbf{u}_n|^2 =\frac{2^{2-n}\alpha^2}{t^2}|\mathbf{l}(\mathbf{w})|^2 \geqslant\frac{2^{2-n}\alpha^2}{t^2}\frac{\rho^2}{4}
 =\frac{2^{-n}\alpha^2\rho^2}{t^2},\\
\tau(H_\sigma(\mathbf{y}))
&\leqslant\norm{H_\sigma(\mathbf{y})}{\mathcal L(X,X^*)}
 \leqslant\frac{\alpha M_0}{t^2}.
\end{aligned}
$$
Substituting these two estimates into the expression for $H_b$ gives
\begin{eqnarray}\label{eq:b-hessian-decrease}
\begin{aligned}
-\tau(H_b(\mathbf{y}))
&=\eta e^{-\sigma(\mathbf{y})}
 \bigl[\tau(D\sigma(\mathbf{y})\otimes D\sigma(\mathbf{y}))
       -\tau(H_\sigma(\mathbf{y}))\bigr]\\
&\geqslant\eta e^{-\sigma(\mathbf{y})}
 \left(\frac{2^{-n}\alpha^2\rho^2}{t^2}
       -\frac{\alpha M_0}{t^2}\right) =\frac{1}{2}\rho^2e^{-\sigma(\mathbf{y})}
 \bigl(2^{-n}\alpha^2\rho^2-\alpha M_0\bigr).
\end{aligned}
\end{eqnarray}

\step{4}
Recall $\psi_{\sigma(\mathbf{y})}$ from \eqref{def:psi}, and take $B\triangleq\eta\psi_{\sigma(\mathbf{y})}\circ\sigma,\quad T\triangleq\frac{3}{2}\eta e^{-\sigma(\mathbf{y})}\sigma$.
By Lemma \ref{lem:psi-estimates}, $B,T\in\mathcal A(X)$, $B\geqslant b$, and
$$\psi_{\sigma(\mathbf{y})}(\sigma(\mathbf{y}))=-e^{-\sigma(\mathbf{y})},\quad \psi_{\sigma(\mathbf{y})}'(\sigma(\mathbf{y}))=e^{-\sigma(\mathbf{y})},\quad \psi_{\sigma(\mathbf{y})}''(\sigma(\mathbf{y}))=-e^{-\sigma(\mathbf{y})}.$$
Hence
$$
B(\mathbf{y})=b(\mathbf{y}),\qquad
DB(\mathbf{y})=Db(\mathbf{y}),\qquad
H_B(\mathbf{y})=H_b(\mathbf{y}).
$$
For every $\mathbf{z}\in X$,
$$
\begin{aligned}
&\bigl(h_N^{\mathbf{s}}(\mathbf{z})-F(\mathbf{z})\bigr)+B(\mathbf{z})+P(\mathbf{z})\\
&\quad\geqslant \bigl(h_N^{\mathbf{s}}(\mathbf{z})-F(\mathbf{z})\bigr)+b(\mathbf{z})+P(\mathbf{z}) \geqslant\mu\\
&\quad=\bigl(h_N^{\mathbf{s}}(\mathbf{y})-F(\mathbf{y})\bigr)+B(\mathbf{y})+P(\mathbf{y}).
\end{aligned}
$$
Thus \eqref{eq:comparison-minimum} holds. By the convexity of $\sigma$ and Lemma \ref{lem:psi-estimates},
$T$ and $T-B$ are convex. Moreover,
$$
\begin{aligned}
\sup\limits_{\mathbf{z}\in X}\norm{H_T(\mathbf{z})}{\mathcal L(X,X^{*})}
&=\frac{3}{2}\eta e^{-\sigma(\mathbf{y})}
 \sup\limits_{\mathbf{z}\in X}\norm{H_\sigma(\mathbf{z})}{\mathcal L(X,X^*)}\\
&\leqslant\frac{3}{2}\cdot\frac{1}{2}\rho^2t^2e^{-\sigma(\mathbf{y})}
 \cdot\frac{\alpha M_0}{t^2}
 =\frac{3}{4}\rho^2e^{-\sigma(\mathbf{y})}\alpha M_0.
\end{aligned}
$$
By $H_B(\mathbf{y})=H_b(\mathbf{y})$ and \eqref{eq:b-hessian-decrease},
$$
\begin{aligned}
&-\tau(H_B(\mathbf{y}))-\sup\limits_{\mathbf{z}\in X}\norm{H_T(\mathbf{z})}{\mathcal L(X,X^{*})}\\
&\quad\geqslant\frac{1}{2}\rho^2e^{-\sigma(\mathbf{y})}
 \bigl(2^{-n}\alpha^2\rho^2-\alpha M_0\bigr)
 -\frac{3}{4}\rho^2e^{-\sigma(\mathbf{y})}\alpha M_0\\
&\quad=\frac{1}{2}\rho^2e^{-\sigma(\mathbf{y})}\alpha
 \left(2^{-n}\alpha\rho^2-\frac{5}{2}M_0\right).
\end{aligned}
$$
By \eqref{eq:perturbation-parameters},
$$
\begin{aligned}
	&2^{-n}\alpha\rho^2-\frac{5}{2}M_0
	=2^{-n}\rho^2
	\left(\frac{5\cdot2^{n-1}M_0}{\rho^2}+1\right)-\frac{5}{2}M_0\\
	&\quad=\frac{5}{2}M_0+2^{-n}\rho^2-\frac{5}{2}M_0
	=2^{-n}\rho^2.
\end{aligned}
$$
Finally, using $e^{-\sigma(\mathbf{y})}\geqslant\frac{3}{4}e^{-\alpha}$ from Step~1 and the definition of $d_*$ in \eqref{eq:strict-decrease}, we obtain
$$
\begin{aligned}
	&-\tau(H_B(\mathbf{y}))-\sup\limits_{\mathbf{z}\in X}
	\norm{H_T(\mathbf{z})}{\mathcal L(X,X^{*})}
	\geqslant 2^{-n-1}e^{-\sigma(\mathbf{y})}\alpha\rho^4\\
	&\quad\geqslant 2^{-n-1}\cdot\frac{3}{4}e^{-\alpha}\alpha\rho^4
	=\frac{3}{2^{n+3}}e^{-\alpha}\alpha\rho^4=d_*.
\end{aligned}
$$
\end{proof}

Recall the normalization introduced after \eqref{eq:E-definition}:
$\mathcal Nu(\mathbf{z})=u(\mathbf{z})-u(\mathbf{0})-Du(\mathbf{0})\mathbf{z}$.
With the notation of Lemma \ref{lem:comparison}, set
\begin{eqnarray}
	\begin{gathered}
		Q'\triangleq Q+\mathcal N(T+P),\qquad G\triangleq\mathcal N(T-B),\\
		g'\triangleq(g_1,\ldots,g_N,G,0,\ldots),\qquad
		\mathbf{s}'\triangleq(\mathbf{y},Q',g').
	\end{gathered}
	\label{def:comparison-triple}
\end{eqnarray}

\begin{lemma}\label{lem:comparison-estimates}
With the notation of \eqref{def:comparison-triple}, we have $G\in\mathcal E_+$,
$$\norm{Q'-Q}{\mathcal E}\leqslant\sup\limits_{\mathbf{z}\in X}\norm{H_T(\mathbf{z})}{\mathcal L(X,X^{*})}+\beta,\qquad\mathbf{s}'\in\mathcal S,$$ and
\begin{eqnarray}\label{eq:comparison-distances}
D(\mathbf{s}',\mathbf{s})\leqslant3t+\sup\limits_{\mathbf{z}\in X}\norm{H_T(\mathbf{z})}{\mathcal L(X,X^{*})}+\beta+2^{-N},\qquad
D_0(\mathbf{s}',\mathbf{s})\leqslant3t+2^{-N}.
\end{eqnarray}
Furthermore,
\begin{eqnarray}\label{eq:J-comparison}
J(\mathbf{s}')-J(\mathbf{s}_N)=e_N(\mathbf{y})+\tau(H_B(\mathbf{y}))+\tau(H_P(\mathbf{y}))
\leqslant e_N(\mathbf{y})+\tau(H_B(\mathbf{y}))+\beta.
\end{eqnarray}
\end{lemma}

\begin{proof}
By Lemma \ref{lem:E-complete} and the convexity of $T-B$,
$G=\mathcal N(T-B)\in\mathcal E_+, \quad Q'=Q+\mathcal N(T+P)\in\mathcal E$.
Moreover, since $H_{\mathcal N(T+P)}=H_T+H_P$,
$$
\begin{aligned}
\norm{Q'-Q}{\mathcal E}
&=\sup\limits_{\mathbf{z}\in X}
  \norm{H_T(\mathbf{z})+H_P(\mathbf{z})}{\mathcal L(X,X^*)}\\
&\leqslant\sup\limits_{\mathbf{z}\in X}
  \norm{H_T(\mathbf{z})}{\mathcal L(X,X^*)}
 +\sup\limits_{\mathbf{z}\in X}
  \norm{H_P(\mathbf{z})}{\mathcal L(X,X^*)} \leqslant\sup\limits_{\mathbf{z}\in X}\norm{H_T(\mathbf{z})}{\mathcal L(X,X^{*})}+\beta.
\end{aligned}
$$
By \eqref{eq:comparison-minimum},
$$
h_N^{\mathbf{s}}+B+P-\mu\geqslant F,
\qquad
h_N^{\mathbf{s}}(\mathbf{y})+B(\mathbf{y})+P(\mathbf{y})-\mu=F(\mathbf{y}).
$$
By \cite[Chapter I, Proposition 5.2, p.~22]{ET1999}, choose $\mathbf{q}\in\partial F(\mathbf{y})$.
For every $\mathbf{v}\in X$ and $s>0$,
$$
s\mathbf{q}(\mathbf{v})
\leqslant F(\mathbf{y}+s\mathbf{v})-F(\mathbf{y}) \leqslant(h_N^{\mathbf{s}}+B+P)(\mathbf{y}+s\mathbf{v})
 -(h_N^{\mathbf{s}}+B+P)(\mathbf{y}).
$$
Dividing by $s$ and letting $s\downarrow0$, we obtain
$\mathbf{q}(\mathbf{v})\leqslant D(h_N^{\mathbf{s}}+B+P)(\mathbf{y})\mathbf{v}$.
Replacing $\mathbf{v}$ by $-\mathbf{v}$ gives the reverse inequality. Thus
$\mathbf{q}=D(h_N^{\mathbf{s}}+B+P)(\mathbf{y})$.
Since $h_N^{\mathbf{s}}+B+P\in C^1(X)$,
$$
\begin{aligned}
0
&\leqslant F(\mathbf{y}+\mathbf{v})-F(\mathbf{y})-\mathbf{q}(\mathbf{v})\\
&\leqslant(h_N^{\mathbf{s}}+B+P)(\mathbf{y}+\mathbf{v})
 -(h_N^{\mathbf{s}}+B+P)(\mathbf{y}) -D(h_N^{\mathbf{s}}+B+P)(\mathbf{y})\mathbf{v}
 =o(\norm{\mathbf{v}}{X}).
\end{aligned}
$$
It follows that $F$ is Fr\'echet differentiable at $\mathbf{y}$, with
$DF(\mathbf{y})=D(h_N^{\mathbf{s}}+B+P)(\mathbf{y})$.

Take $\mathbf{p}=DF(\mathbf{y})$ in \eqref{eq:S-definition} and substitute the triple $\mathbf{s}'$.
By the linearity of $\mathcal N$,
$$
Q'-\sum\limits_{j=1}^{N+1}g'_j
=Q+\mathcal N(T+P)-\sum\limits_{j=1}^{N}g_j-\mathcal N(T-B) =Q-\sum\limits_{j=1}^{N}g_j+\mathcal N(B+P).
$$
Continuing the computation, we obtain
$$
\begin{aligned}
h_{N+1}^{\mathbf{s}'}(\mathbf{z})
&=F(\mathbf{y})+DF(\mathbf{y})(\mathbf{z}-\mathbf{y}) +(h_N^{\mathbf{s}}+B+P)(\mathbf{z})-(h_N^{\mathbf{s}}+B+P)(\mathbf{y})\\
&\quad-D(h_N^{\mathbf{s}}+B+P)(\mathbf{y})(\mathbf{z}-\mathbf{y}) =F(\mathbf{y})+(h_N^{\mathbf{s}}+B+P)(\mathbf{z})-(h_N^{\mathbf{s}}+B+P)(\mathbf{y})\\
&=h_N^{\mathbf{s}}(\mathbf{z})+B(\mathbf{z})+P(\mathbf{z})-\mu \geqslant F(\mathbf{z}).
\end{aligned}
$$
If $0\leqslant M\leqslant N$, the convexity of each $g'_j$ gives
$$
h_M^{\mathbf{s}'}(\mathbf{z})-h_{N+1}^{\mathbf{s}'}(\mathbf{z})
=\sum\limits_{j=M+1}^{N+1}
 \bigl[g'_j(\mathbf{z})-g'_j(\mathbf{y})
       -Dg'_j(\mathbf{y})(\mathbf{z}-\mathbf{y})\bigr] \geqslant0.
$$
If $M\geqslant N+1$, then $g'_j=0$ for every $j>N+1$, and hence
$h_M^{\mathbf{s}'}=h_{N+1}^{\mathbf{s}'}\geqslant F$.
Therefore $\mathbf{s}'\in\mathcal S$.

Recall $d$ from Definition \ref{def:S} and $D,D_0$ from \eqref{eq:two-metrics}. Since $g'_j=g_j$ for $j\leqslant N$,
$$
d(g',g)
=\sum\limits_{j=N+1}^{\infty}2^{-j}
 \min\{1,\norm{g'_j-g_j}{\mathcal E}\} \leqslant\sum\limits_{j=N+1}^{\infty}2^{-j}
 =2^{-N}.
$$
Hence
$$
\begin{aligned}
D_0(\mathbf{s}',\mathbf{s})
&=\norm{\mathbf{y}-\mathbf{x}}{X}+d(g',g)
 \leqslant3t+2^{-N},\\
D(\mathbf{s}',\mathbf{s})
&=D_0(\mathbf{s}',\mathbf{s})+\norm{Q'-Q}{\mathcal E}
 \leqslant3t+2^{-N}+\sup\limits_{\mathbf{z}\in X}\norm{H_T(\mathbf{z})}{\mathcal L(X,X^{*})}+\beta.
\end{aligned}
$$
This proves \eqref{eq:comparison-distances}.

Recall $J$ from \eqref{eq:J-definition}. Since $g'_j=0$ for $j>N+1$,
$$
J(\mathbf{s}')
=\tau\bigl(H_{h_{N+1}^{\mathbf{s}'}}(\mathbf{y})\bigr) =\tau(H_{h_N^{\mathbf{s}}}(\mathbf{y}))
  +\tau(H_B(\mathbf{y}))+\tau(H_P(\mathbf{y})),\qquad J(\mathbf{s}_N)=\tau(H_{h_N^{\mathbf{s}}}(\mathbf{x})).
$$
Recalling $e_N$ from Definition \ref{def:selected}, subtracting and using $\tau(H_P(\mathbf{y}))\leqslant\beta$, we obtain
$$
\begin{aligned}
J(\mathbf{s}')-J(\mathbf{s}_N)
&=\tau(H_{h_N^{\mathbf{s}}}(\mathbf{y}))-\tau(H_{h_N^{\mathbf{s}}}(\mathbf{x}))
  +\tau(H_B(\mathbf{y}))+\tau(H_P(\mathbf{y}))\\
&=e_N(\mathbf{y})+\tau(H_B(\mathbf{y}))+\tau(H_P(\mathbf{y})) \leqslant e_N(\mathbf{y})+\tau(H_B(\mathbf{y}))+\beta.
\end{aligned}
$$
This proves \eqref{eq:J-comparison}.
\end{proof}

\begin{proposition}\label{prop:G-expansion}
With the notation of Definition \ref{def:selected}, $\mathbf{x}$ satisfies
$$
F(\mathbf{x}+t\mathbf{h})=F(\mathbf{x})+tDF(\mathbf{x})(\mathbf{h})+\frac{t^2}{2}\pair{A^{\mathbf{s}}\mathbf{h}}{\mathbf{h}}+o_{\mathbf{h}}(t^2),\qquad t\to0,
$$
for every fixed $\mathbf{h}\in X$.
\end{proposition}

\begin{proof}
Recall $\mathbf{s}_N$ and $e_N$ from Definition \ref{def:selected},
and $\varphi,P_*$ from Proposition \ref{prop:variational-minimum};
by \eqref{eq:variational-minimum}, $\mathcal J=J+\varphi+P_*$ attains its minimum at $\mathbf{s}$.
Suppose, to the contrary, that the conclusion fails. By Lemma \ref{lem:fixed-direction-gap}, fix
$n$, $\rho$, $\mathbf{h}$ and $(t_k)$ as in that lemma, and let $\alpha$ and $d_*$ be defined by
\eqref{eq:perturbation-parameters} and \eqref{eq:strict-decrease}, respectively.

\step{1}
By the $D_0$-continuity of $\varphi$ at $\mathbf{s}$, choose $\theta>0$ such that
$$
D_0(\mathbf{v},\mathbf{s})<\theta
\quad\Longrightarrow\quad
|\varphi(\mathbf{v})-\varphi(\mathbf{s})|<\frac{d_*}{8}.
$$
By \eqref{eq:truncation},
$2^{-N}\longrightarrow0, \quad J(\mathbf{s}_N)-J(\mathbf{s})\downarrow0$.
We may therefore fix $N$ such that
\begin{eqnarray}\label{eq:N-choice}
2^{-N}<\frac{\theta}{2},\qquad
J(\mathbf{s}_N)-J(\mathbf{s})+2^{-N}<\frac{d_*}{8}.
\end{eqnarray}

\step{2}
Since $e_N$ is continuous at $\mathbf{x}$ and $e_N(\mathbf{x})=0$,
$$
\lim\limits_{r\downarrow0}
\sup\limits_{\norm{\mathbf{z}-\mathbf{x}}{X}\leqslant r}
|e_N(\mathbf{z})|=0.
$$
Choose $k\in \mathbb{N}$ sufficiently large that $t=t_k$ satisfies \eqref{eq:vN-gap} and
\begin{eqnarray}\label{eq:t-choice}
3t<\frac{\theta}{2},\qquad
3t+\sup\limits_{\norm{\mathbf{z}-\mathbf{x}}{X}\leqslant3t}
|e_N(\mathbf{z})|<\frac{d_*}{8}.
\end{eqnarray}
Next choose $0<\beta<\frac{d_*}{16}$, apply Lemma \ref{lem:comparison},
and define $\mathbf{s}'$ by \eqref{def:comparison-triple}. By Lemma \ref{lem:comparison-estimates},
$$
D_0(\mathbf{s}',\mathbf{s})
\leqslant3t+2^{-N}
 <\frac{\theta}{2}+\frac{\theta}{2}=\theta,\qquad |\varphi(\mathbf{s}')-\varphi(\mathbf{s})|
<\frac{d_*}{8}.
$$

\step{3}
We estimate the three terms of $\mathcal J=J+\varphi+P_*$ separately. By \eqref{eq:J-comparison},
$$
J(\mathbf{s}')-J(\mathbf{s})
=J(\mathbf{s}')-J(\mathbf{s}_N)+J(\mathbf{s}_N)-J(\mathbf{s}) \leqslant e_N(\mathbf{y})+\tau(H_B(\mathbf{y}))+\beta
 +J(\mathbf{s}_N)-J(\mathbf{s}).
$$
Since $P_*$ is $1$-Lipschitz, \eqref{eq:comparison-distances} gives
$$
P_*(\mathbf{s}')-P_*(\mathbf{s})
\leqslant D(\mathbf{s}',\mathbf{s})
\leqslant3t+\sup\limits_{\mathbf{z}\in X}\norm{H_T(\mathbf{z})}{\mathcal L(X,X^{*})}+\beta+2^{-N}.
$$
Combining this with the estimate for $|\varphi(\mathbf{s}')-\varphi(\mathbf{s})|$ from Step~2,
and using \eqref{eq:N-choice}, \eqref{eq:comparison-location},
\eqref{eq:t-choice} and $0<\beta<\frac{d_*}{16}$, we obtain
$$
\begin{aligned}
	&\mathcal J(\mathbf{s}')-\mathcal J(\mathbf{s})
	=J(\mathbf{s}')-J(\mathbf{s})
	+\varphi(\mathbf{s}')-\varphi(\mathbf{s})
	+P_*(\mathbf{s}')-P_*(\mathbf{s})\\
	&\quad\leqslant\tau(H_B(\mathbf{y}))
	+\sup\limits_{\mathbf{z}\in X}\norm{H_T(\mathbf{z})}{\mathcal L(X,X^{*})}\\
	&\qquad+\bigl[J(\mathbf{s}_N)-J(\mathbf{s})+2^{-N}\bigr]
	+\bigl[3t+|e_N(\mathbf{y})|\bigr]
	+2\beta+|\varphi(\mathbf{s}')-\varphi(\mathbf{s})|\\
	&\quad<\tau(H_B(\mathbf{y}))
	+\sup\limits_{\mathbf{z}\in X}\norm{H_T(\mathbf{z})}{\mathcal L(X,X^{*})}
	+\underbrace{\frac{d_*}{8}+\frac{d_*}{8}+\frac{d_*}{8}+\frac{d_*}{8}}_{=\frac{d_*}{2}}.
\end{aligned}
$$
By \eqref{eq:comparison-hessian},
$$
\mathcal J(\mathbf{s}')-\mathcal J(\mathbf{s})
<-d_*+\frac{d_*}{2}
=-\frac{d_*}{2}<0,
$$
which contradicts \eqref{eq:variational-minimum}.
\end{proof}

\begin{proof}[Proof of Theorem~\ref{thm:main-G}]
The implication $\textup{(ii)}\Longrightarrow\textup{(i)}$ follows immediately from nonemptiness.
Conversely, suppose that \textup{(i)} holds. For any $\mathbf{a}\in U$ and any
$r>0$ such that $B_X(\mathbf{a},r)\subset U$, apply \textup{(i)} to
$f|_{B_X(\mathbf{a},r)}$ to obtain a point of second-order Gâteaux differentiability in this ball.
Thus $\textup{(i)}\Longrightarrow\textup{(ii)}$.

Suppose that \textup{(ii)} holds. Let $U\subset X$ be any nonempty open convex set,
let $f:U\to\mathbb R$ be a continuous convex function, and let $\mathbf{x}\in U$ be any point at which $f$
is second-order Gâteaux differentiable.
By the local Lipschitz continuity of $f$ and
the convex Lipschitz extension theorem in \cite[Theorem 2.1, p.~1626]{NK2021},
there exists a Lipschitz convex function $\widetilde f:X\to\mathbb R$
such that $\widetilde f$ agrees with $f$ in a neighborhood of $\mathbf{x}$.
Hence $\widetilde f$ is second-order Gâteaux differentiable at $\mathbf{x}$.
By \cite[Proposition 2.2, p.~47]{BN1994},
$\mathbf{x}$ is a Lipschitz smooth point of $\widetilde f$,
and hence also of $f$.
By \textup{(ii)}, the Lipschitz smooth points of $f$ are dense in $U$.
Thus the assumptions of Proposition \ref{prop:necessary} hold. By that proposition, $X$ admits an equivalent norm $N_X$ satisfying
$N_X^2\in C^1(X),\quad \Lip\bigl(D(N_X^2)\bigr)<\infty$.
By \eqref{prop:square-smoothness} and
\cite[Proposition 2.4(b), p.~336; Theorem 3.1(b), p.~337]{Pisier1975},
$X$ has martingale type $2$, proving $\textup{(ii)}\Longrightarrow\textup{(iii)}$.

Suppose that \textup{(iii)} holds. If $X$ is finite-dimensional, then, by
Alexandrov\textquotesingle{}s theorem in \cite{Alexandrov1939}, every continuous convex function is second-order Fréchet differentiable almost everywhere in each nonempty open ball,
and \textup{(ii)} follows. Henceforth assume that $X$ is infinite-dimensional.
By the characterization of martingale type $2$ through equivalent renormings in Remark \ref{1}
and \eqref{prop:square-smoothness},
choose an equivalent norm satisfying \eqref{eq:q-lipschitz}.
Equivalent norms induce the same open sets and the same bounded bilinear forms, and leave the limit in
\eqref{eq:gateaux} unchanged. Thus second-order Gâteaux differentiability is preserved under this renorming.

Suppose that
$F(\mathbf{0})=0, \quad \Lip(F)\leqslant\frac{1}{4\kappa}$
and that $F:X\to\mathbb R$ is Lipschitz and convex. Then
Proposition \ref{prop:G-expansion} and \eqref{eq:selected-bounds} yield
$\mathbf{x}\in B_X(\mathbf{0},3)$ and a bounded symmetric nonnegative operator $A$ such that
$$
F(\mathbf{x}+t\mathbf{h})
=F(\mathbf{x})+tDF(\mathbf{x})\mathbf{h}
 +\frac{t^2}{2}\pair{A\mathbf{h}}{\mathbf{h}}+o_{\mathbf{h}}(t^2)
$$
for every fixed $\mathbf{h}\in X$.
Thus the assumptions of Lemma \ref{lem:localization} hold, and \textup{(ii)} follows from that lemma.
\end{proof}

\subsection{Proof of Theorem \ref{thm:main-F}}\label{subsec:frechet}

\begin{proof}[Proof of Theorem~\ref{thm:main-F}]
\step{1}
Let $X\triangleq\ell^{p} \left( \mathbb{N} \right)$, where $2<p<\infty$, equipped with its usual norm.
Set $\kappa\triangleq2(p-1)$ and retain the notation $q(\mathbf{z})=\norm{\mathbf{z}}{X}^2$ from \eqref{eq:q-lipschitz}.
By \cite[Theorem~3.1, p.~238]{LS1974},
the usual norms on $X$ and $\ell^p(\mathbb{N}_{0})$ are both $C^2$ away from the origin.
By \cite[Lemma~2.4, p.~142, and its proof, pp.~150--151]{DGVW2010},
\begin{eqnarray}\label{3}
	0\leqslant D^2q(\mathbf{z})[\mathbf{h},\mathbf{h}]
	\leqslant\kappa\norm{\mathbf{h}}{X}^2
	\quad\text{for all }\mathbf{z}\ne\mathbf{0},\ \mathbf{h}\in X\text{}.
\end{eqnarray}
Since $D^2q(\mathbf{z})$ is symmetric and nonnegative,
$$
|D^2q(\mathbf{z})[\mathbf{h},\mathbf{k}]|^2
\leqslant D^2q(\mathbf{z})[\mathbf{h},\mathbf{h}]
           D^2q(\mathbf{z})[\mathbf{k},\mathbf{k}] \leqslant\kappa^2\norm{\mathbf{h}}{X}^2\norm{\mathbf{k}}{X}^2.
$$
Therefore,
\begin{eqnarray}\label{4}
	\norm{D^2q(\mathbf{z})}{\mathcal L(X,X^*)}
	=\sup\limits_{\norm{\mathbf{h}}{X}\leqslant1}
	\sup\limits_{\norm{\mathbf{k}}{X}\leqslant1}
	|D^2q(\mathbf{z})[\mathbf{h},\mathbf{k}]| \leqslant\kappa.
\end{eqnarray}
At the origin,
$$
\frac{|q(\mathbf{v})-q(\mathbf{0})|}{\norm{\mathbf{v}}{X}}
=\norm{\mathbf{v}}{X}\longrightarrow0,
\qquad Dq(\mathbf{0})=\mathbf{0}.
$$
Moreover, dividing
$$
|q(\mathbf{z}+s\mathbf{h})-q(\mathbf{z})|
\leqslant |s|\norm{\mathbf{h}}{X}
 \bigl(2\norm{\mathbf{z}}{X}+|s|\norm{\mathbf{h}}{X}\bigr),
$$
by $|s|$ and letting $s\to0$, we obtain
$$
|Dq(\mathbf{z})\mathbf{h}|
\leqslant2\norm{\mathbf{z}}{X}\norm{\mathbf{h}}{X},
\qquad
\norm{Dq(\mathbf{z})}{X^*}\leqslant2\norm{\mathbf{z}}{X}.
$$
Thus $Dq$ is continuous at the origin, and $q\in C^1(X)$.

Let $\mathbf{z}_0,\mathbf{z}_1\in X$. If the line segment joining these points does not contain the origin, then
$$
\begin{aligned}
Dq(\mathbf{z}_1)-Dq(\mathbf{z}_0)
&=\int_0^1D^2q\bigl(\mathbf{z}_0+s(\mathbf{z}_1-\mathbf{z}_0)\bigr)
 (\mathbf{z}_1-\mathbf{z}_0)\,\mathrm ds,\\
\norm{Dq(\mathbf{z}_1)-Dq(\mathbf{z}_0)}{X^*}
&\leqslant\int_0^1\kappa\norm{\mathbf{z}_1-\mathbf{z}_0}{X}\,\mathrm ds =\kappa\norm{\mathbf{z}_1-\mathbf{z}_0}{X}.
\end{aligned}
$$
If there exists $\theta\in[0,1]$ such that
$\mathbf{z}_0+\theta(\mathbf{z}_1-\mathbf{z}_0)=\mathbf{0}$, then
$\mathbf{z}_0=-\theta(\mathbf{z}_1-\mathbf{z}_0), \quad \mathbf{z}_1=(1-\theta)(\mathbf{z}_1-\mathbf{z}_0)$.
Hence
$$
\begin{aligned}
\norm{Dq(\mathbf{z}_1)-Dq(\mathbf{z}_0)}{X^*}
&\leqslant\norm{Dq(\mathbf{z}_1)}{X^*}+\norm{Dq(\mathbf{z}_0)}{X^*} \leqslant2\norm{\mathbf{z}_1}{X}+2\norm{\mathbf{z}_0}{X}\\
&=2(1-\theta)\norm{\mathbf{z}_1-\mathbf{z}_0}{X}
 +2\theta\norm{\mathbf{z}_1-\mathbf{z}_0}{X}\\
&=2\norm{\mathbf{z}_1-\mathbf{z}_0}{X}
 \leqslant\kappa\norm{\mathbf{z}_1-\mathbf{z}_0}{X}.
\end{aligned}
$$
Thus \eqref{eq:q-lipschitz} holds. The same estimates apply to
$\ell^p(\mathbb{N}_{0})$.

For the remainder of this proof, we redefine $r_\delta$ by the formula below,
replacing the functions constructed in Lemma \ref{lem:regularized-square}.
For each $\delta>0$, define
\begin{eqnarray}\label{eq:lp-rdelta}
r_\delta(\mathbf{z})\triangleq
 \bigl(\delta^p+\norm{\mathbf{z}}{X}^p\bigr)^{\frac{2}{p}}-\delta^2.
\end{eqnarray}
Since
$$
r_\delta(\mathbf{z})+\delta^2
=\norm{(\delta,\mathbf{z})}{\ell^p(\mathbb{N}_{0})}^2,
\qquad (\delta,\mathbf{z})\ne\mathbf{0},
$$
we have $r_\delta\in C^2(X)$, and $r_\delta$ is even and convex.
The comparison of norms for $p>2$ gives
$$
\norm{\mathbf{z}}{X}^2
\leqslant\bigl(\delta^p+\norm{\mathbf{z}}{X}^p\bigr)^{\frac{2}{p}}
\leqslant\delta^2+\norm{\mathbf{z}}{X}^2.
$$
Subtracting $\delta^2$ throughout and using \eqref{3} and \eqref{4}, we obtain
\begin{eqnarray}\label{eq:lp-rdelta-bounds}
\begin{gathered}
r_\delta(\mathbf{0})=0,
\qquad Dr_\delta(\mathbf{0})=\mathbf{0},\qquad \norm{\mathbf{z}}{X}^2-\delta^2
\leqslant r_\delta(\mathbf{z})\leqslant\norm{\mathbf{z}}{X}^2,\\
0\leqslant D^2r_\delta(\mathbf{z}),
\qquad
\sup\limits_{\mathbf{z}\in X}
\norm{D^2r_\delta(\mathbf{z})}{\mathcal L(X,X^*)}
\leqslant\kappa=2(p-1).
\end{gathered}
\end{eqnarray}
Here $Dr_\delta(\mathbf{0})=\mathbf{0}$ follows from evenness.
Moreover, for all $\mathbf{z},\mathbf{h},\mathbf{k}\in X$,
$$
D^2r_\delta(\mathbf{z})[\mathbf{h},\mathbf{k}]
=D^2(\norm{\cdot}{\ell^p(\mathbb{N}_{0})}^2)(\delta,\mathbf{z})
[(0,\mathbf{h}),(0,\mathbf{k})].
$$
The identity $\norm{(0,\mathbf{h})}{\ell^p(\mathbb{N}_{0})}=\norm{\mathbf{h}}{X}$ then yields the nonnegativity of the second derivative and the operator norm bound in \eqref{eq:lp-rdelta-bounds}.

\step{2}
Recall the Banach spaces $\mathcal E,\mathcal Y$ from Lemmas \ref{lem:E-complete} and \ref{lem:small-perturbation}.
Let $\mathcal E_2\triangleq\mathcal E\cap C^2(X), \quad \mathcal Y_2\triangleq\mathcal Y\cap C^2(X)$,
equipped with the norms of $\mathcal E$ and $\mathcal Y$, respectively.
If $(u_n)$ is a Cauchy sequence in either of these spaces, then Lemma
\ref{lem:E-complete} or Lemma \ref{lem:small-perturbation} gives a limit $u$ in the corresponding ambient space, with
$$
\lim\limits_{n\to\infty}
\sup\limits_{\mathbf{z}\in X}
\norm{D^2u_n(\mathbf{z})-H_u(\mathbf{z})}{\mathcal L(X,X^*)}=0.
$$
Consequently, $H_u:X\to\mathcal L(X,X^*)$ is continuous in the operator norm. By \eqref{eq:gradient-integral},
$$
Du(\mathbf{x}+\mathbf{h})-Du(\mathbf{x})-H_u(\mathbf{x})\mathbf{h} =\int_0^1
 \bigl(H_u(\mathbf{x}+s\mathbf{h})-H_u(\mathbf{x})\bigr)\mathbf{h}\,\mathrm ds.
$$
Hence
$$
\begin{aligned}
&\norm{Du(\mathbf{x}+\mathbf{h})-Du(\mathbf{x})-H_u(\mathbf{x})\mathbf{h}}{X^*} \leqslant\int_0^1
 \norm{H_u(\mathbf{x}+s\mathbf{h})-H_u(\mathbf{x})}{\mathcal L(X,X^*)}
 \norm{\mathbf{h}}{X}\,\mathrm ds\\
&\leqslant\norm{\mathbf{h}}{X}
 \sup\limits_{0\leqslant s\leqslant1}
 \norm{H_u(\mathbf{x}+s\mathbf{h})-H_u(\mathbf{x})}{\mathcal L(X,X^*)} =o\bigl(\norm{\mathbf{h}}{X}\bigr).
\end{aligned}
$$
Thus $Du$ is Fréchet differentiable and $D^2u=H_u$ is continuous, so $u\in C^2(X)$.
Therefore, $\mathcal E_2$ and $\mathcal Y_2$ are closed subspaces.
By Lemma \ref{lem:E-complete}, $\mathcal E_2\cap\mathcal E_+$ is a closed cone.

Choose $\chi\in C_c^\infty(\mathbb R)$ with $\chi(0)=1$, and choose $R_0>1$ such that
$\supp\chi\subset[-R_0,R_0]$. Set $b=\chi\circ r_1$. Then
$$
Db(\mathbf{z})
=\chi'(r_1(\mathbf{z}))Dr_1(\mathbf{z}),\qquad D^2b(\mathbf{z})
=\chi''(r_1(\mathbf{z}))
  Dr_1(\mathbf{z})\otimes Dr_1(\mathbf{z})
 +\chi'(r_1(\mathbf{z}))D^2r_1(\mathbf{z}).
$$
By \eqref{eq:lp-rdelta-bounds},
$$r_1(\mathbf{z})\leqslant R_0 \quad\Longrightarrow\quad \norm{\mathbf{z}}{X}^{2}\leqslant r_1(\mathbf{z})+1\leqslant R_0+1.$$
If $r_1(\mathbf{z})>R_0$, then $b$ and its first two derivatives vanish.
Using $Dr_1(\mathbf{0})=\mathbf{0}$ and $\Lip(Dr_1)\leqslant\kappa$, we obtain
$$
\begin{aligned}
\sup\limits_{\mathbf{z}\in X}|b(\mathbf{z})|
&\leqslant\norm{\chi}{L^\infty(\mathbb R)},\qquad \sup\limits_{\mathbf{z}\in X}\norm{Db(\mathbf{z})}{X^*}
\leqslant\kappa\sqrt{R_0+1}\,
 \norm{\chi'}{L^\infty(\mathbb R)},\\
\sup\limits_{\mathbf{z}\in X}\norm{D^2b(\mathbf{z})}{\mathcal L(X,X^*)}
&\leqslant\kappa^2(R_0+1)\norm{\chi''}{L^\infty(\mathbb R)}
 +\kappa\norm{\chi'}{L^\infty(\mathbb R)}.
\end{aligned}
$$
It follows that
$b\in\mathcal Y_2, \quad b(\mathbf{0})=1, \quad \supp b\subseteq\{\mathbf{z}\in X:\norm{\mathbf{z}}{X}\leqslant\sqrt{R_0+1}\}$.
For any $u\in\mathcal Y_2$, $\mathbf{a}\in X$, and $\lambda\in\mathbb R$,
$$
D\bigl[u(\mathbf{a}+\lambda\,\cdot)\bigr](\mathbf{z})
=\lambda Du(\mathbf{a}+\lambda\mathbf{z}),\qquad D^2\bigl[u(\mathbf{a}+\lambda\,\cdot)\bigr](\mathbf{z})
=\lambda^2D^2u(\mathbf{a}+\lambda\mathbf{z}).
$$
Thus $u(\mathbf{a}+\lambda\,\cdot)\in\mathcal Y_2$, and
$$
\norm{u(\mathbf{a}+\lambda\,\cdot)}{\mathcal Y}
\leqslant\sup\limits_X|u|
 +|\lambda|\sup\limits_X\norm{Du}{X^*}
 +\lambda^2\sup\limits_X\norm{D^2u}{\mathcal L(X,X^*)} \leqslant\max\{1,|\lambda|,\lambda^2\}\norm{u}{\mathcal Y}.
$$
Moreover, $\norm{u(\mathbf{a}+\cdot)}{\mathcal Y}=\norm{u}{\mathcal Y}$.
We may therefore apply \cite[Theorem II.1, pp.~198--199]{DGZ1993} to $\mathcal Y_2$.
Given a continuous function $V:X\to\mathbb R$ bounded below and $\varepsilon,\beta>0$,
choose $u\in\mathcal Y_2$ provided by that result, satisfying
$$
\norm{u}{\mathcal Y}<\min\left\{\frac{\varepsilon}{2},\beta\right\},
\qquad
(V+u)(\mathbf{y})=\min\limits_{\mathbf{z}\in X}(V+u)(\mathbf{z}),
$$
and set $P=u+\frac{\varepsilon}{2}$. Then $P\in C^2(X)$, and
\begin{eqnarray}\label{eq:lp-C2-perturbation}
0\leqslant P\leqslant\varepsilon,
\qquad
\sup\limits_{\mathbf{z}\in X}\norm{D^2P(\mathbf{z})}{\mathcal L(X,X^*)}
\leqslant\beta,\qquad V(\mathbf{y})+P(\mathbf{y})
=\inf\limits_{\mathbf{z}\in X}\bigl(V(\mathbf{z})+P(\mathbf{z})\bigr).
\end{eqnarray}

\step{3}
Fix a Lipschitz convex function $F:X\to\mathbb R$ satisfying \eqref{eq:F-normalization}.
In the construction of Section~\ref{subsec:gateaux}, use
$r_\delta$ from \eqref{eq:lp-rdelta} and restrict $\mathcal S$ in Definition \ref{def:S} to
$$
\mathcal S_2\triangleq
\{(\mathbf{x},Q,g)\in\mathcal S:
 Q\in\mathcal E_2,\ g_j\in\mathcal E_2\text{ for all }j\in\mathbb N\}.
$$
Recall $D,D_0,J$ from \eqref{eq:two-metrics} and \eqref{eq:J-definition}, and restrict them to $\mathcal S_2$.
The closedness established in Step~2 implies that $\mathcal S_2$ is a closed subset of $(\mathcal S,D)$.
In the initial construction in Lemma \ref{lem:S-complete},
using \eqref{eq:lp-C2-perturbation}, we obtain
$$
Q_0=\mathcal N\left(\frac{1}{2\kappa}r_{\frac{1}{2}}+P\right)\in\mathcal E_2,
\qquad
\mathbf{s}_0=(\mathbf{x}_0,Q_0,0)\in\mathcal S_2.
$$
Hence $(\mathcal S_2,D)$ is nonempty and complete.

By the proof of Proposition \ref{prop:variational-minimum},
the restriction of $J$ to $\mathcal S_2$ remains $(D,D_0)$-lower semicontinuous,
and
$
0\leqslant J(\mathbf{s}_0)\leqslant\norm{Q_0}{\mathcal E}\leqslant1.
$
Since $(\mathcal S_2,D)$ is complete, applying the variational principle used in the proof of that proposition
to $\mathcal S_2$ yields a $D_0$-continuous function
$\varphi:\mathcal S_2\to\mathbb R$ and a $D$-convergent sequence
$\widehat{\mathbf{s}}_j\to\mathbf{s}=(\mathbf{x},Q,g)\in\mathcal S_2$
such that, with
$$
P_*(\mathbf{v})\triangleq
\sum\limits_{j=0}^{\infty}2^{-j-1}
D(\widehat{\mathbf{s}}_j,\mathbf{v}),
\qquad
\mathcal J\triangleq J+\varphi+P_*,
$$
we have
$
\mathcal J(\mathbf{s})
=\min\limits_{\mathbf{v}\in\mathcal S_2}\mathcal J(\mathbf{v}).
$
Moreover, $P_*$ is, with respect to $D$, a $1$-Lipschitz function,
and \eqref{eq:selected-bounds} holds.

By Definition \ref{def:selected} and \eqref{eq:truncation},
for every $N\geqslant0$,
$
\mathbf{s}_N
=(\mathbf{x},Q,(g_1,\ldots,g_N,0,\ldots))
\in\mathcal S_2.
$
Thus the conclusions of Lemmas \ref{lem:selected-estimates} and
\ref{lem:fixed-direction-gap} remain valid.

By \eqref{eq:lp-rdelta-bounds},
$r_\delta$ satisfies \eqref{eq:rdelta-bounds}.
In Step~1 of the proof of Lemma \ref{lem:comparison},
\eqref{eq:sigma-definition} and $r_{\frac{\rho}{8}}\in C^2(X)$
give $\sigma\in C^2(X)$.
Applying \eqref{eq:lp-C2-perturbation} to
$h_N^{\mathbf{s}}-F-\eta e^{-\sigma}$, we may choose $P\in C^2(X)$.
Moreover, since $\psi_{\sigma(\mathbf{y})}\in C^2(\mathbb R)$,
$$
B=\eta\psi_{\sigma(\mathbf{y})}\circ\sigma\in C^2(X),
\qquad
T=\frac{3}{2}\eta e^{-\sigma(\mathbf{y})}\sigma\in C^2(X).
$$
\eqref{def:comparison-triple} and Lemma
\ref{lem:comparison-estimates} yield
$$
Q'=Q+\mathcal N(T+P)\in\mathcal E_2,
\qquad
G=\mathcal N(T-B)\in\mathcal E_2\cap\mathcal E_+.
$$
Therefore,
$$
\mathbf{s}'
=(\mathbf{y},Q',(g_1,\ldots,g_N,G,0,\ldots))
\in\mathcal S_2,
$$
and \eqref{eq:comparison-distances} and
\eqref{eq:J-comparison} hold.

The proof of Proposition \ref{prop:G-expansion} gives
$\mathbf{x}\in B_X(\mathbf{0},3)$, $Q\in\mathcal E_2$, and
\begin{eqnarray}\label{eq:lp-selected-expansion}
F(\mathbf{x}+t\mathbf{h})
=F(\mathbf{x})+t\pair{DF(\mathbf{x})}{\mathbf{h}}
+\frac{t^2}{2}\pair{A^{\mathbf{s}}\mathbf{h}}{\mathbf{h}}
+o_{\mathbf{h}}(t^2),
\qquad t\to0,
\end{eqnarray}
for every fixed $\mathbf{h}\in X$, where
$A^{\mathbf{s}}\in\mathcal L(X,X^*)$ is symmetric and nonnegative.

\step{4}
Recall the triple from Definition \ref{def:selected}. Since $Q\in\mathcal E_2$, \eqref{eq:S-definition} gives
$$h_0^{\mathbf{s}}\in C^2(X),\quad h_0^{\mathbf{s}}\geqslant F,\quad h_0^{\mathbf{s}}(\mathbf{x})=F(\mathbf{x}),\quad Dh_0^{\mathbf{s}}(\mathbf{x})=DF(\mathbf{x}),\quad D^2h_0^{\mathbf{s}}(\mathbf{x})=D^2Q(\mathbf{x}).$$ The integral representation gives
$$
\begin{aligned}
&h_0^{\mathbf{s}}(\mathbf{x}+\mathbf{v})-h_0^{\mathbf{s}}(\mathbf{x})-Dh_0^{\mathbf{s}}(\mathbf{x})\mathbf{v}
 -\frac{1}{2}\pair{D^2Q(\mathbf{x})\mathbf{v}}{\mathbf{v}}\\
&=\int_0^1(1-s)
 \left\langle\bigl(D^2h_0^{\mathbf{s}}(\mathbf{x}+s\mathbf{v})-D^2Q(\mathbf{x})\bigr)\mathbf{v},
 \mathbf{v}\right\rangle_{X^*,X}\,\mathrm ds.
\end{aligned}
$$
Since $D^2h_0^{\mathbf{s}}$ is continuous in the operator norm, the absolute value of the right-hand side is at most
$$
\begin{aligned}
&\int_0^1(1-s)
 \norm{D^2h_0^{\mathbf{s}}(\mathbf{x}+s\mathbf{v})-D^2Q(\mathbf{x})}{\mathcal L(X,X^*)}
 \norm{\mathbf{v}}{X}^2\,\mathrm ds\\
&\leqslant\frac{1}{2}\norm{\mathbf{v}}{X}^2
 \sup\limits_{0\leqslant s\leqslant1}
 \norm{D^2h_0^{\mathbf{s}}(\mathbf{x}+s\mathbf{v})-D^2Q(\mathbf{x})}{\mathcal L(X,X^*)} =o\bigl(\norm{\mathbf{v}}{X}^2\bigr).
\end{aligned}
$$
Combining this with the convexity of $F$, we obtain
\begin{eqnarray}\label{eq:lp-compact-majorant}
\begin{aligned}
0
&\leqslant F(\mathbf{x}+\mathbf{v})-F(\mathbf{x})
 -\pair{DF(\mathbf{x})}{\mathbf{v}} \leqslant h_0^{\mathbf{s}}(\mathbf{x}+\mathbf{v})-h_0^{\mathbf{s}}(\mathbf{x})
 -Dh_0^{\mathbf{s}}(\mathbf{x})\mathbf{v}\\
&=\frac{1}{2}\pair{D^2Q(\mathbf{x})\mathbf{v}}{\mathbf{v}}
 +o\bigl(\norm{\mathbf{v}}{X}^2\bigr),
\qquad \mathbf{v}\to\mathbf{0}.
\end{aligned}
\end{eqnarray}
Setting $\mathbf{v}=t\mathbf{h}$, dividing by $t^2$, and using \eqref{eq:lp-selected-expansion}, we obtain for all $\mathbf{h}\in X$, it holds that
$$0\leqslant\frac{1}{2}\pair{A^{\mathbf{s}}\mathbf{h}}{\mathbf{h}} \leqslant\frac{1}{2}\pair{D^2Q(\mathbf{x})\mathbf{h}}{\mathbf{h}} .$$
Hence $0\leqslant A^{\mathbf{s}}\leqslant D^2Q(\mathbf{x})$.

Since $X^*=\ell^{\frac{p}{p-1}} \left( \mathbb{N} \right)$ and $p>2$,
$1<\frac{p}{p-1}<p<\infty$.
Therefore, by Pitt\textquotesingle{}s theorem in \cite[Theorem~\textup{(Pitt)}, p.~3693]{FZ2003},
$D^2Q(\mathbf{x}):\ell^{p} \left( \mathbb{N} \right)\longrightarrow\ell^{\frac{p}{p-1}} \left( \mathbb{N} \right) $ is compact.
By \eqref{eq:lp-selected-expansion} and \eqref{eq:lp-compact-majorant},
applying Lemma \ref{lem:compact-lift} to the convex function
$\mathbf{v}\longmapsto F(\mathbf{x}+\mathbf{v})-F(\mathbf{x})
-\pair{DF(\mathbf{x})}{\mathbf{v}}$, we obtain
$$
F(\mathbf{x}+\mathbf{v})=F(\mathbf{x})+\pair{DF(\mathbf{x})}{\mathbf{v}}
+\frac{1}{2}\pair{A^{\mathbf{s}}\mathbf{v}}{\mathbf{v}}
+o\bigl(\norm{\mathbf{v}}{X}^2\bigr),
\qquad\mathbf{v}\to\mathbf{0}.
$$
This proves that every Lipschitz convex function satisfying \eqref{eq:F-normalization}
has a point of second-order Fréchet differentiability in $B_X(\mathbf{0},3)$.
Lemma \ref{lem:localization} then implies that the points of second-order Fréchet differentiability of any continuous convex function $f:U\to\mathbb R$
are dense in $U$.
By the same theorem of Pitt, every bounded linear operator
$\ell^{p} \left( \mathbb{N} \right)\to\ell^{\frac{p}{p-1}} \left( \mathbb{N} \right)$ is compact, so the second derivative operators at these points are compact.
\end{proof}

\section{Characterizations via Lipschitz smooth points and proximal subgradients}\label{sec:proximal}

In this section we prove Theorem \ref{thm:main-P}. Throughout, $X$ is a real Banach space, with no separability assumption.

\begin{definition}\label{def:upper-bound}
Let $U\subset X$ be a nonempty open convex set, and let $f:U\to\mathbb R$ be continuous and convex.
We call $\mathbf{x}\in U$ a Lipschitz smooth point of $f$
if there exist $\mathbf{p}\in X^*$ and $C,r>0$ such that $B_X(\mathbf{x},r)\subset U$ and
$$
0\leqslant f(\mathbf{x}+\mathbf{h})-f(\mathbf{x})-\mathbf{p}(\mathbf{h})
\leqslant C\norm{\mathbf{h}}{X}^2
\quad\text{for all }\mathbf{h}\in B_X(\mathbf{0},r)\text{}.
$$
Whenever $\mathbf{x}\pm\mathbf{h}\in U$, write
$$
\Delta_{\mathbf{h}}f(\mathbf{x})\triangleq
f(\mathbf{x}+\mathbf{h})+f(\mathbf{x}-\mathbf{h})-2f(\mathbf{x}).
$$
\end{definition}

\begin{definition}\label{def:proximal-subgradient}
Let $U\subset X$ be a nonempty open set, $g:U\to\mathbb R$, and $\mathbf{x}\in U$.
We call $\mathbf{p}\in X^*$ a proximal subgradient of $g$ at $\mathbf{x}$
if there exist $C,r>0$ such that $B_X(\mathbf{x},r)\subset U$ and, for all $\mathbf{h}\in B_X(\mathbf{0},r)$,
$$
g(\mathbf{x}+\mathbf{h})
\geqslant g(\mathbf{x})+\mathbf{p}(\mathbf{h})-C\norm{\mathbf{h}}{X}^2.
$$
We denote the set of all proximal subgradients by $\partial_Pg(\mathbf{x})$.
\end{definition}

\begin{remark}\label{rem:upper-proximal}
Let $U\subset X$ be a nonempty open convex set, let $f:U\to\mathbb R$ be continuous and convex, and let $\mathbf{x}\in U$.
Choose $\mathbf{p}\in\partial f(\mathbf{x})$. Whenever $\mathbf{x}\pm\mathbf{h}\in U$,
$$
\begin{aligned}
0&\leqslant f(\mathbf{x}+\mathbf{h})-f(\mathbf{x})-\mathbf{p}(\mathbf{h})\\
&\leqslant f(\mathbf{x}+\mathbf{h})-f(\mathbf{x})-\mathbf{p}(\mathbf{h})
+f(\mathbf{x}-\mathbf{h})-f(\mathbf{x})+\mathbf{p}(\mathbf{h})
=\Delta_{\mathbf{h}}f(\mathbf{x}).
\end{aligned}
$$
Conversely, if the estimate in Definition \ref{def:upper-bound} holds with constants $C_0,r>0$, then
$$
\begin{aligned}
\Delta_{\mathbf{h}}f(\mathbf{x})
&=\bigl[f(\mathbf{x}+\mathbf{h})-f(\mathbf{x})-\mathbf{p}(\mathbf{h})\bigr]
+\bigl[f(\mathbf{x}-\mathbf{h})-f(\mathbf{x})+\mathbf{p}(\mathbf{h})\bigr]\\
&\leqslant C_0\norm{\mathbf{h}}{X}^2+C_0\norm{-\mathbf{h}}{X}^2
=2C_0\norm{\mathbf{h}}{X}^2
\end{aligned}
$$
for all $\mathbf{h}\in B_X(\mathbf{0},r)$.
Thus $\mathbf{x}$ is a Lipschitz smooth point if and only if there exist $C,r>0$
such that $B_X(\mathbf{x},r)\subset U$ and, for all $\mathbf{h}\in B_X(\mathbf{0},r)$,
\begin{eqnarray}\label{eq:upper-central-local}
0\leqslant\Delta_{\mathbf{h}}f(\mathbf{x})\leqslant C\norm{\mathbf{h}}{X}^2.
\end{eqnarray}
Moreover, the estimate in Definition \ref{def:upper-bound} gives
$$
0\leqslant
\frac{|f(\mathbf{x}+\mathbf{h})-f(\mathbf{x})-\mathbf{p}(\mathbf{h})|}
{\norm{\mathbf{h}}{X}}
\leqslant C\norm{\mathbf{h}}{X}\longrightarrow0,
\qquad\mathbf{h}\to\mathbf{0},\quad\mathbf{h}\ne\mathbf{0},
$$
so $f$ is Fréchet differentiable at $\mathbf{x}$, with $Df(\mathbf{x})=\mathbf{p}$.

If $\mathbf{x}$ is a Lipschitz smooth point of $f$, then
$-Df(\mathbf{x})\in\partial_P(-f)(\mathbf{x})$.
Conversely, if $\mathbf{q}\in\partial_P(-f)(\mathbf{x})$, applying the inequality in Definition \ref{def:proximal-subgradient} to
$\mathbf{h}$ and $-\mathbf{h}$ and adding the resulting inequalities gives
$\Delta_{\mathbf{h}}f(\mathbf{x})\leqslant2C\norm{\mathbf{h}}{X}^2$
for all sufficiently small $\mathbf{h}$. By \eqref{eq:upper-central-local},
$\mathbf{x}$ is a Lipschitz smooth point of $f$. Hence
\begin{eqnarray}\label{eq:upper-proximal-equivalence}
\partial_P(-f)(\mathbf{x})\ne\varnothing
\quad\Longleftrightarrow\quad
\mathbf{x}\text{ is a Lipschitz smooth point of }f\text{}.
\end{eqnarray}
Both the nonemptiness of the proximal subdifferential and the property of being a Lipschitz smooth point are preserved under equivalent renormings.
\end{remark}
For the following lemma, we adopt
Fabian\textquotesingle{}s \cite[Theorem~2.7, pp.~119--120]{Fabian1985}
method.
\begin{lemma}\label{lem:separable-central}
Let $F:X\to\mathbb R$ be a Lipschitz convex function, and let $\mathbf{a}\in X$.
Then $\mathbf{a}$ is contained in a separable closed linear subspace $Y\subset X$ such that
\begin{eqnarray}\label{eq:separable-central-supremum}
\sup\limits_{\mathbf{h}\in\overline B_X(\mathbf{0},1)}
\Delta_{t\mathbf{h}}F(\mathbf{x})
=\sup\limits_{\mathbf{h}\in\overline B_Y(\mathbf{0},1)}
\Delta_{t\mathbf{h}}F(\mathbf{x})
\end{eqnarray}
for all $\mathbf{x}\in Y$ and $t>0$, where the norm on $Y$ is the restriction of the norm of $X$ to $Y$.
\end{lemma}

\begin{proof}
\step{1}
Choose $L>0$ such that $\Lip(F)\leqslant L$. For each linear subspace $Z\subset X$, write
$$
M_Z(\mathbf{x},t)\triangleq
\sup\limits_{\mathbf{h}\in\overline B_Z(\mathbf{0},1)}
\Delta_{t\mathbf{h}}F(\mathbf{x}),
\qquad \mathbf{x}\in X,\quad t>0.
$$
The convexity of $F$ and the bound $\Lip(F)\leqslant L$ give $0\leqslant M_Z(\mathbf{x},t)\leqslant2Lt$.
Set $Y_0\triangleq\operatorname{span}\{\mathbf{a}\}$.
Once a separable closed linear subspace $Y_n$ has been constructed, choose a countable dense subset $D_n$.
For each $\mathbf{x}\in D_n$, $t\in\mathbb Q\cap(0,\infty)$, and $m\in\mathbb N$,
choose $\mathbf{h}_{n,\mathbf{x},t,m}\in\overline B_X(\mathbf{0},1)$ such that
\begin{eqnarray}\label{eq:central-approximation}
\Delta_{t\mathbf{h}_{n,\mathbf{x},t,m}}F(\mathbf{x})
>M_X(\mathbf{x},t)-\frac{1}{m}.
\end{eqnarray}
Set
$$
Y_{n+1}\triangleq\overline{\operatorname{span}}
\left(Y_n\cup
\left\{\mathbf{h}_{n,\mathbf{x},t,m}:
\mathbf{x}\in D_n,\ t\in\mathbb Q\cap(0,\infty),\ m\in\mathbb N\right\}\right).
$$
Then $Y_{n+1}$ is again a separable closed linear subspace, and $Y_n\subset Y_{n+1}$.
Consequently,
$
Y\triangleq\overline{\bigcup\limits_{n=0}^{\infty}Y_n}
$
is a separable closed linear subspace containing $\mathbf{a}$, and
$D\triangleq\bigcup\limits_{n=0}^{\infty}D_n$ is dense in $Y$.

Fix $n\geqslant0$, $\mathbf{x}\in D_n$, and $t\in\mathbb Q\cap(0,\infty)$.
Since $\mathbf{h}_{n,\mathbf{x},t,m}\in\overline B_Y(\mathbf{0},1)$,
\eqref{eq:central-approximation} gives
$$
M_Y(\mathbf{x},t)
\geqslant\Delta_{t\mathbf{h}_{n,\mathbf{x},t,m}}F(\mathbf{x})
>M_X(\mathbf{x},t)-\frac{1}{m}
$$
for every $m\in\mathbb N$. Letting $m\to\infty$ and using
$M_Y\leqslant M_X$, we obtain $M_Y(\mathbf{x},t)=M_X(\mathbf{x},t)$.

\step{2}
For all $\mathbf{x},\mathbf{y}\in X$, $s,t>0$, and
$\mathbf{h}\in\overline B_X(\mathbf{0},1)$, we have
$$
\begin{aligned}
\left|\Delta_{t\mathbf{h}}F(\mathbf{x})-\Delta_{s\mathbf{h}}F(\mathbf{y})\right|
&\leqslant|F(\mathbf{x}+t\mathbf{h})-F(\mathbf{y}+s\mathbf{h})|
+|F(\mathbf{x}-t\mathbf{h})-F(\mathbf{y}-s\mathbf{h})|\\
&\quad+2|F(\mathbf{x})-F(\mathbf{y})|\\
&\leqslant4L\norm{\mathbf{x}-\mathbf{y}}{X}+2L|t-s|.
\end{aligned}
$$
Hence, for $Z=X$ or $Z=Y$,
$$
|M_Z(\mathbf{x},t)-M_Z(\mathbf{y},s)|
\leqslant4L\norm{\mathbf{x}-\mathbf{y}}{X}+2L|t-s|.
$$
Since $D$ is dense in $Y$ and the positive rationals are dense in $(0,\infty)$,
the equality in Step~1 extends to all $\mathbf{x}\in Y$ and $t>0$,
which proves \eqref{eq:separable-central-supremum}.
\end{proof}

\begin{proof}[Proof of Theorem~\ref{thm:main-P}]
\step{1}
By \eqref{eq:upper-proximal-equivalence},
$\textup{(ii)}\Longleftrightarrow\textup{(iii)}$.
Applying \textup{(ii)} with $U=X$ to $1$-Lipschitz concave functions gives
$\textup{(ii)}\Longrightarrow\textup{(i)}$.

\step{2}
Assume \textup{(i)}. We first prove that there exists a constant $K>0$, independent of the function,
such that, for every $1$-Lipschitz convex function $f:X\to\mathbb R$,
there exists $\mathbf{x}\in B_X(\mathbf{0},1)$ for which
\eqref{eq:uniform-central-bound} holds for all $\mathbf{h}\in X$.
Otherwise, for each $n\in\mathbb N$, there exists a $1$-Lipschitz convex function
$f_n:X\to\mathbb R$ such that, for every $\mathbf{y}\in B_X(\mathbf{0},1)$,
there exists $\mathbf{k}\in X\setminus\{\mathbf{0}\}$ satisfying
\begin{eqnarray}\label{eq:proximal-uniform-failure}
\frac{1}{2}\Delta_{\mathbf{k}}f_n(\mathbf{y})
>n4^n\norm{\mathbf{k}}{X}^2.
\end{eqnarray}
Subtracting a constant, we may assume that $f_n(\mathbf{0})=0$. Set
$$
u_n(\mathbf{z})\triangleq n f_n\left(\frac{\mathbf{z}}{n}\right),
\qquad
F(\mathbf{z})\triangleq\sum\limits_{n=1}^{\infty}2^{-n}u_n(\mathbf{z}).
$$
Each $u_n$ is convex, and for all $\mathbf{y},\mathbf{z}\in X$,
$$
\begin{aligned}
|u_n(\mathbf{z})|\leqslant n\norm{\frac{\mathbf{z}}{n}}{X}
=\norm{\mathbf{z}}{X},\qquad
|u_n(\mathbf{y})-u_n(\mathbf{z})|
\leqslant n\norm{\frac{\mathbf{y}-\mathbf{z}}{n}}{X}
=\norm{\mathbf{y}-\mathbf{z}}{X}.
\end{aligned}
$$
Thus the series is uniformly absolutely convergent on bounded sets, and $F$ is a $1$-Lipschitz convex function.

Fix any $\mathbf{x}\in X$. For every $n>\norm{\mathbf{x}}{X}$ with $n$ an integer,
we have $\frac{\mathbf{x}}{n}\in B_X(\mathbf{0},1)$.
By \eqref{eq:proximal-uniform-failure}, we may choose
$\mathbf{k}_n\ne\mathbf{0}$ such that
$$
\frac{1}{2}\Delta_{\mathbf{k}_n}f_n\left(\frac{\mathbf{x}}{n}\right)
>n4^n\norm{\mathbf{k}_n}{X}^2.
$$
Set $\mathbf{h}_n\triangleq n\mathbf{k}_n$.
By the convexity of each $u_j$ and the uniform absolute convergence on bounded sets of the series defining $F$,
$$
\begin{aligned}
\frac{1}{2}\Delta_{\mathbf{h}_n}F(\mathbf{x})
&=\sum\limits_{j=1}^{\infty}2^{-j}\frac{1}{2}
\Delta_{\mathbf{h}_n}u_j(\mathbf{x})
\geqslant2^{-n}\frac{1}{2}\Delta_{\mathbf{h}_n}u_n(\mathbf{x})\\
&=2^{-n}n\frac{1}{2}
\Delta_{\mathbf{k}_n}f_n\left(\frac{\mathbf{x}}{n}\right)
>2^{-n}n^24^n\norm{\mathbf{k}_n}{X}^2
=2^n\norm{\mathbf{h}_n}{X}^2.
\end{aligned}
$$
On the other hand, since $\Lip(F)\leqslant1$,
$$
\frac{1}{2}\Delta_{\mathbf{h}_n}F(\mathbf{x})
\leqslant\frac{|F(\mathbf{x}+\mathbf{h}_n)-F(\mathbf{x})|
+|F(\mathbf{x}-\mathbf{h}_n)-F(\mathbf{x})|}{2}
\leqslant\norm{\mathbf{h}_n}{X}.
$$
Therefore,
$$
0<\norm{\mathbf{h}_n}{X}<2^{-n}\longrightarrow0,
\qquad
\frac{\Delta_{\mathbf{h}_n}F(\mathbf{x})}
{2\norm{\mathbf{h}_n}{X}^2}>2^n\longrightarrow+\infty.
$$
By \eqref{eq:upper-central-local} and \eqref{eq:upper-proximal-equivalence},
$\partial_P(-F)(\mathbf{x})=\varnothing$.
Since $\mathbf{x}\in X$ was arbitrary, $-F$ is a $1$-Lipschitz concave function with no proximal subgradient at any point,
contradicting \textup{(i)}. Thus \eqref{eq:uniform-central-bound} holds.

Steps~2--4 in the proof of Proposition \ref{prop:necessary} use only
\eqref{eq:uniform-central-bound} and do not require $X$ to be separable.
These steps show that $X$ admits an equivalent norm $N_X$ satisfying
$$
N_X^2\in C^1(X),\qquad \Lip\bigl(D(N_X^2)\bigr)<\infty.
$$
By \eqref{prop:square-smoothness} and
\cite[Proposition 2.4(b), p.~336; Theorem 3.1(b), p.~337]{Pisier1975},
$X$ has martingale type $2$, proving $\textup{(i)}\Longrightarrow\textup{(iv)}$.

\step{3}
Assume \textup{(iv)}. Fix a nonempty open convex set $U\subset X$, a continuous convex function
$f:U\to\mathbb R$, $\mathbf{a}\in U$, and $\varepsilon>0$.
By \cite[Chapter I, Corollary 2.4, p.~12]{ET1999}, $f$ is locally Lipschitz.
Thus we may choose $r,L>0$ such that
$$
r<\varepsilon,\qquad
W\triangleq B_X(\mathbf{a},2r)\subset U,
\qquad\Lip(f|_W)\leqslant L.
$$
By \cite[Theorem 2.1, p.~1626]{NK2021}, the function
$$
F(\mathbf{z})\triangleq
\inf\limits_{\mathbf{y}\in W}
\bigl\{f(\mathbf{y})+L\norm{\mathbf{z}-\mathbf{y}}{X}\bigr\},
\qquad\mathbf{z}\in X,
$$
is Lipschitz and convex, with $\Lip(F)\leqslant L$ and $F|_W=f|_W$.
By Lemma \ref{lem:separable-central}, we may include $\mathbf{a}$ in a separable closed linear subspace
$Y\subset X$ for which \eqref{eq:separable-central-supremum} holds.

By \eqref{prop:square-smoothness}, $X$ admits an equivalent norm $N_X$
such that $N_X^2\in C^1(X)$ and $D(N_X^2)$ is Lipschitz.
Restricting $N_X$ to $Y$ gives an equivalent norm $N_Y$, and
$$
N_Y^2\in C^1(Y),\qquad
D(N_Y^2)(\mathbf{y})=D(N_X^2)(\mathbf{y})|_Y
\quad\text{for all }\mathbf{y}\in Y\text{}.
$$
The restriction map $X^*\to Y^*$ has norm at most $1$, so $D(N_Y^2)$ is also Lipschitz.
By the equivalent characterization of martingale type $2$ in Remark \ref{1} and
\eqref{prop:square-smoothness}, $Y$ has martingale type $2$.
We may therefore apply Theorem \ref{thm:main-G} to $F|_Y$ to obtain
$\mathbf{x}\in B_Y(\mathbf{a},r)$ such that $F|_Y$ is second-order Gâteaux differentiable at $\mathbf{x}$.
By \cite[Proposition 2.2, p.~47]{BN1994} and \eqref{eq:upper-central-local},
there exist $C,\rho>0$ such that
$$
0\leqslant\Delta_{\mathbf{h}}F(\mathbf{x})
\leqslant C\norm{\mathbf{h}}{X}^2
\quad\text{for all }\mathbf{h}\in B_Y(\mathbf{0},\rho)\text{}.
$$
Hence, for every $0<t<\rho$,
$$
\sup\limits_{\mathbf{h}\in\overline B_Y(\mathbf{0},1)}
\Delta_{t\mathbf{h}}F(\mathbf{x})\leqslant Ct^2.
$$
Fix $\mathbf{v}\in X$ satisfying $0<\norm{\mathbf{v}}{X}<\rho$.
Setting $t\triangleq\norm{\mathbf{v}}{X}$ and using \eqref{eq:separable-central-supremum}, we obtain
$$
\begin{aligned}
0\leqslant\Delta_{\mathbf{v}}F(\mathbf{x})
&\leqslant\sup\limits_{\mathbf{h}\in\overline B_X(\mathbf{0},1)}
\Delta_{t\mathbf{h}}F(\mathbf{x})=\sup\limits_{\mathbf{h}\in\overline B_Y(\mathbf{0},1)}
\Delta_{t\mathbf{h}}F(\mathbf{x})
\leqslant Ct^2=C\norm{\mathbf{v}}{X}^2.
\end{aligned}
$$
The estimate also holds when $\mathbf{v}=\mathbf{0}$.
For every $\mathbf{v}\in B_X(\mathbf{0},\min\{r,\rho\})$,
we have $\mathbf{x}\pm\mathbf{v}\in W$, and hence
$$
0\leqslant\Delta_{\mathbf{v}}f(\mathbf{x})
=\Delta_{\mathbf{v}}F(\mathbf{x})\leqslant C\norm{\mathbf{v}}{X}^2.
$$
By \eqref{eq:upper-central-local}, $\mathbf{x}$ is a Lipschitz smooth point of $f$.
Since $\norm{\mathbf{x}-\mathbf{a}}{X}<r<\varepsilon$
and $\mathbf{a}$ and $\varepsilon$ were arbitrary, \textup{(iii)} follows.
Thus $\textup{(iv)}\Longrightarrow\textup{(iii)}$, completing the proof.
\end{proof}

\section*{AI Use Declaration}
\addcontentsline{toc}{section}{AI Use Declaration}
Artificial intelligence tools were used solely for literature searches, language and formatting checks, and checking the manuscript for errors. All mathematical arguments and proofs were independently developed and written by the author.

\phantomsection
\addcontentsline{toc}{section}{References}
\begingroup
\latinfont

\endgroup
\end{document}